\documentclass{acta_2024}
\usepackage{amsfonts,amsmath,color,amssymb,bm}
\usepackage[mathscr]{euscript}

\usepackage{algorithm}
\usepackage{algorithmic} 

\newcommand{\RR}{{\mathbb{R}}}
\newcommand{\NN}{{\mathbb{N}}}
\newcommand{\PP}{{\mathbb{P}}}
\newcommand{\CC}{{\mathbb{C}}}
\newcommand{\vect}{{\rm vec}}
\newcommand{\balpha}{{\bm\alpha}}
\newcommand{\bbeta}{{\bm\beta}}
\newcommand{\bdelta}{{\bm\delta}}
\newcommand{\bgamma}{{\bm\gamma}}
\newcommand{\brho}{{\bm\rho}}
\newcommand{\bP}{{\bm P}}
\newcommand{\bQ}{{\bm Q}}
\newcommand{\bx}{{\bm x}}
\newcommand{\bY}{{\bm Y}}

\newcommand{\bu}{{\bm u}}
\newcommand{\bc}{{\bm c}}

\newcommand{\bV}{{\bm V}}

\newcommand{\bU}{{\bm U}}
\newcommand{\bUl}{{\bm U}^{(l)}}
\newcommand{\bUr}{{\bm U}^{(r)}}
\newcommand{\fA}{{\mathscr{A}}}
\newcommand{\fP}{{\mathscr{P}}}
\newcommand{\fN}{{\mathscr{N}}}
\newcommand{\tp}{{\tt p}}
\newcommand{\tq}{{\tt q}}
\newcommand{\rmax}{{\tt rmax}}
\newcommand{\rtol}{{\tt rtol}}

\usepackage[longnamesfirst]{natbib} \usepackage{har2nat}
\setcitestyle{comma,aysep={}} 
\shortcites{} 

\usepackage{newtxtext} 
\usepackage{newtxmath} 
\DeclareSymbolFont{CMlargesymbols}{OMX}{cmex}{m}{n} 
\DeclareMathDelimiter{(}{\mathopen} {operators}{"28}{CMlargesymbols}{"00}
\DeclareMathDelimiter{)}{\mathclose}{operators}{"29}{CMlargesymbols}{"01}
\DeclareMathAlphabet\mathcal{OMS}{cmsy}{m}{n} 
\SetMathAlphabet\mathcal{bold}{OMS}{cmsy}{b}{n} 
\pagerange{\pageref{firstpage}--\pageref{lastpage}}
\doi{XXXXXXXX}  

\usepackage{amssymb,amsmath}
\numberwithin{figure}{section}
\numberwithin{table}{section}
\usepackage[cmyk]{xcolor}
\usepackage{graphics,graphicx}
\usepackage[hang]{subfigure}
\usepackage[UKenglish]{babel}
\usepackage{enumerate} 
\newcommand{\ignore}[1]{}
\allowdisplaybreaks

\usepackage{citeref}

\newtheorem{theorem}{Theorem}[section]
\newtheorem{lemma}[theorem]{Lemma}
\newtheorem{proposition}[theorem]{Proposition}

\newtheorem{definition}[theorem]{Definition}
\newtheorem{example}[theorem]{Example}

\usepackage[svgnames]{xcolor}
\usepackage{tcolorbox}
\tcbuselibrary{skins}
\tcbuselibrary{skins, breakable}

\newtcolorbox{myblock}[1]{
    colback=LightGreen!15!white,
    colframe=Gray,
    fonttitle=\bfseries,
    title=#1,
    boxrule=0.8pt,
    arc=4pt,
    left=6pt,
    right=6pt,
    top=6pt,
    bottom=6pt,
    breakable
}

\title[Solvers for Linear Matrix Equations]{Efficient Solvers for 
Linear Matrix Equations arising from PDEs}

\author[V. Simoncini]{Valeria Simoncini\\
Dipartimento di Matematica, Alma Mater Studiorum - Universit\`a di Bologna\\ 
Piazza di Porta San Donato, 5, 40127 Bologna (Italy) \\
and CNR-IMATI, Pavia (Italy) \\
E-mail: {valeria.simoncini@unibo.it}}

\begin{document}

\label{firstpage}
\maketitle

\begin{abstract}
Abstract. 
For many decades, the reference algebraic problem for discretized partial 
differential equations (PDEs) has been the linear system ${\fA} \bu = b$. 
More recently, linear multiterm matrix equations 
$A_1 \bU B_1 + \ldots + A_\ell \bU B_\ell = F$
have emerged as a natural 
formulation for a wide range of applications---including space-time and 
parameter-dependent differential equations---as well as for 
general tensor-product discretizations, 
which inherently incorporate this matrix structure. 
We illustrate how these algebraic problems arise in a variety of
PDE contexts, and we analyze their properties 
in relation to the underlying differential problems.
We then discuss both established and recently 
developed methods for solving these linear matrix equations efficiently.

\end{abstract}

\tableofcontents 

\section{Introduction}
The solution of linear algebraic systems is the backbone of a wide 
variety of scientific modeling problems governed by linear and nonlinear
differential equations, regardless of the discretization methodology employed. The 
reference problem is given by the linear system
\begin{equation}\label{eqn:Ax=b}
{\fA} \bu = b ,
\end{equation}
where the real or complex coefficient matrix ${\fA}$ is square and nonsingular, 
ensuring the existence and uniqueness of the solution vector $\bu$.
The entries of ${\fA}$ encode the discretization of the differential 
operators appearing in the problem.

In recent decades, a different algebraic formulation has emerged as an 
alternative to \eqref{eqn:Ax=b} for a wide class of discretization 
techniques and problem settings. 
This formulation relies solely on matrices and, in its general 
form, can be written as
\begin{equation}\label{eqn:main}
A_1 \bU B_1 + \ldots + A_\ell \bU B_\ell = F,
\end{equation}
with $\ell \ge 1$, where $A_i$ and $B_i$ ($i=1,\dots,\ell$) are 
coefficient matrices of size $n_A \times n_A$ and $n_B \times n_B$, 
respectively, and the $n_A \times n_B$ matrix $F$ contains the input data. 
The $n_A \times n_B$ matrix $\bU$ represents the unknown of the problem.
Equation~\eqref{eqn:main} can be recast in the 
form of~\eqref{eqn:Ax=b} by exploiting the properties of the Kronecker product,
see Lemma~\ref{lem:properties}.
A frequently occurring special case is 
obtained from (\ref{eqn:main}) for $\ell=2$,
\begin{equation}\label{eqn:Sylvester}
A_1 \bU B_1 + A_2 \bU B_2 = F,
\end{equation}
which also arises in many applications, including eigenvalue problems and the control of 
dynamical systems. Equation \eqref{eqn:Sylvester} is often referred to as 
the \emph{generalized} Sylvester equation, whereas the term Sylvester 
equation typically denotes
\begin{equation}\label{eqn:Sylvester1}
A \bU  + \bU B = F,
\end{equation}
where two of the coefficient matrices reduce to the identity (note the 
slight change in notation).

Although the matrix equation \eqref{eqn:main} is far less familiar than 
\eqref{eqn:Ax=b}, it was already recognized in the 1960s and 1970s as a 
canonical model problem for the discretization of elliptic partial 
differential equations with separable coefficients on tensor-product 
domains, such as rectangles  \cite{Bickley.McNamee.60,Lynch1964,Wan.73,Wachspress.63}.
Indeed, by taking into account the problem structure, it is possible to 
avoid generating redundant information during the solution process.
As a simple example, consider the Poisson equation
$$
- \Delta u = f ,
$$
defined in the unit square $(0,1)\times (0,1)$, subject to homogeneous 
Dirichlet boundary conditions, with $f$ sufficiently regular for the 
problem to admit a unique solution. Let us discretize the second-order 
operator using 3-point finite differences separately along each coordinate 
direction $x$ and $y$. We thus obtain
\[
A \bU + \bU A = F,
\]
where $A$ is the tridiagonal matrix associated with the stencil 
$h^{-2}(-1,2,-1)$ and $F_{i,j}=f(x_i,y_j)$, with $(x_i, y_j)$ denoting 
the interior grid nodes of the discretized domain. 
More generally, multiterm matrix equations can be derived via finite 
differences for convection--diffusion problems, again assuming separable 
coefficients~\cite{Lynch1964}. This derivation can be extended to matrices 
arising from tensor-product continuous linear finite elements, as well as 
$C^0$ quadratic and $C^1$ cubic finite elements \cite{Bank.78}.

In classical examples such as the diffusion, Helmholtz, or biharmonic 
equations---all leading to \eqref{eqn:Sylvester}---it is possible to 
exploit operator symmetry to diagonalize the involved matrices via the 
fast Fourier transform, whose computational cost scales only 
logarithmically per degree of freedom, giving an overall
cost of $\mathcal{O}(n^2 \log_2 n)$ for matrices of size 
$n \times n$; see~\cite{Averbuchetal.98,Haidvogel.1979,Lynch1964} and their references.
This approach turns out to be a special symmetric case of the general 
Bartels--Stewart method, which has become the workhorse for solving 
\eqref{eqn:Sylvester} with medium-sized matrices. An early, 
particularly successful procedure was introduced in
~\cite{Peaceman.Rachford.55} for parabolic and elliptic problems. 
The method employs an alternating-direction implicit (ADI) strategy along 
the $x$ and $y$ directions, coupled with a linear system solve at each 
alternating sweep. However, it was only later that the matrix equation 
structure was formally identified as the natural setting for this 
methodology~\cite{Wachspress.63}.

The use of tensor-product discretization spaces has grown significantly with the 
systematic treatment of space--time and space--parameter problems, where 
high-order approximations in time can bypass the step-size constraints 
typical of time-marching schemes.  Equations of the type (\ref{eqn:main})
naturally arise from this discretization methodology.
Nonetheless, the resulting algebraic problem is still frequently tackled 
using off-the-shelf iterative solvers for (\ref{eqn:Ax=b}), exploiting the matrix structure 
only to accelerate operations such as matrix--vector products or 
preconditioning. 
%
The linear system approach imposes a severe constraint on the achievable 
accuracy of the numerical model: the spatial approximation often cannot 
be refined to the desired resolution, since its degrees of freedom are 
multiplied by the dimension of the time or parameter approximation space, 
potentially leading to prohibitively large vector dimensions in the 
algebraic problem. This issue is further exacerbated when many parameters 
must be taken into account~\cite{Cohen.DeVore.15}.

A major advantage of carrying the tensorized approach all the way to the 
algebraic level is that this structure can be directly exploited during 
the solution process. Mirroring the discretization step, tensorized vector
subspaces can be constructed to conveniently approximate the actions of 
the left and right operators. Moreover, whenever the solution $\bU$ 
admits a low-rank representation, or a good approximation thereof, 
the tensorized framework naturally 
accommodates approximations directly in the same format.

The discussion above mainly pertains to the case of $\ell=2$ terms in (\ref{eqn:main}). 
For $\ell>2$, 
the problem was classically considered too challenging to treat numerically; 
consequently, save for a few exceptions, practitioners have predominantly 
relied on the more familiar vectorized linear system \eqref{eqn:Ax=b}. 
Within the numerical linear algebra community, the problem attracted 
relatively little attention for a long time, precisely because 
such matrix formulations rarely reached them; 
as a result, \eqref{eqn:main} was 
regarded as being \emph{of mainly theoretical interest}\footnote{As a theoretical 
tool, multiterm matrix equations have indeed been 
studied in the linear operator literature, where $\ell$ is related to 
the minimum number of terms required to obtain a so-called 
\emph{condensed representation} \cite{Kostantinovetal.00}.}
~\cite[Section~15.5]{high:ASNA}. 

In recent decades, however, the situation has changed.

In the following sections, we begin by illustrating how linear matrix 
equations arise across different classes of PDEs and discretization 
frameworks involving spatial, temporal, and parameter variables. We then 
discuss key algebraic properties, such as entrywise and singular value 
decay, which are closely linked to the properties of the underlying 
operators and play a crucial role in designing efficient solution 
techniques. Next, computational methods for Sylvester equations ($\ell=2$) 
are briefly reviewed, distinguishing between small- and large-scale 
coefficient matrices. A more detailed treatment is devoted to numerical 
methods for $\ell>2$, which have seen major advances over the past decades, 
providing significant algorithmic additions to existing surveys on matrix 
equation solvers; see, e.g., \cite{Benner.Saak.survey13,Simoncini.survey.16}. 
We highlight the key role played by preconditioning and randomized 
strategies in this more challenging setting. We then illustrate a few 
computational techniques to tackle a broad range of related systems of 
matrix equations as well as nonlinear matrix equations. Finally, we 
examine the solution of tensor equations, focusing primarily on 
matrix-oriented approaches. 
Throughout the presentation, we identify several open problems 
and future research directions, summarized at the end of the paper.

\vskip 0.1in
We conclude this introductory section by briefly mentioning several 
topics that are only touched upon or omitted altogether. Many of these 
areas have attracted considerable interest in recent years and warrant 
a dedicated treatment:

\begin{description}

\item \emph{Perturbation analysis.} 
Linear matrix equations are significantly more sensitive
to perturbations than standard linear systems,
see~\cite[Chapter 15]{high:ASNA} and~\cite{KGMP.03}. 
For the Sylvester equation, a major role is played by the separation
\[
{\rm sep}(A,B) = \min_{X\ne 0} \frac{\|A X - X B\|_F}{\|X\|_F},
\]
(note the change of sign)
which measures the sensitivity of invariant subspaces. A substantial body of literature has been
devoted to analyzing the stability of Schur-based and iterative methods that must
cope with such sensitivity;

\item \emph{Matrix-oriented nonlinear problems.}
Matrix formulations have become increasingly 
common in the discretization of nonlinear dynamical systems, 
particularly for problems defined on manifolds or involving tensorized discretizations
\cite{Hairer2002,Cerutietal.22,Celledoni2002,Alla.Monti.Sgura.23}. 
Some of these problems may be viewed as generalizations of the linear differential
equation in (\ref{eqn:DiffLyap}).
Though we do discuss space-time discretizations of linear problems 
in section~\ref{sec:spacetime}, and briefly  touch upon nonlinear 
problems in section~\ref{sec:nonlinear}, 
this topic is currently expanding at a rapid pace
and will warrant dedicated coverage in the future;

\item \emph{Singular matrix equations.} Even in the simplest case of the Sylvester equation,
the coefficient matrices may have a non-empty intersection, resulting into a singular
matrix ${\cal A}$.  This setting provides a number of challenging issues to establish
solvability and to compute corresponding solutions. See, e.g., \cite{Stykel.02} for
a discussion in the control framework, and \cite{CHU2024115426} and its
references for a recent account of the problem;

\item \emph{Software.} 
Because software implementations are rather scattered across the 
literature, we include pointers to existing webpages as footnotes 
wherever relevant when describing the methods, to the best of our 
knowledge. High-performance computing aspects are not reviewed here; for 
Sylvester-type equations, a dedicated discussion can be found 
in~\cite[Section~8]{Simoncini.survey.16}, whereas for multiterm equations, 
advances to date remain predominantly at the algorithmic level.

\end{description}

\subsection{Notation and preliminary material}
In the following we use $A^*$ to denote transpose-conjugation of a matrix $A$, 
and $A^\top$ to denote only tranposition of $A$.
For a vector $d$, we denote with
${\rm diag}(d)$ the diagonal matrix having the 
components of $d$ on the diagonal, while we denote with
${\rm blkdiag}(D_1, \ldots, D_k)$ a block diagonal matrix, with square matrix
blocks $D_i$. The set of eigenvalues of a square matrix $A$ is denoted with
spec$(A)$.
Moreover, we denote with $T={\rm Toeplitz}([t_{i-m},\ldots, \underline{t_i}, \ldots, t_{i+k}])$
a Toeplitz matrix with lower (upper) bandwidth $m$ ($k$),
whose entries of the $i$-th row
are given by $\{t_{i-m},\ldots, \underline{t_i}, \ldots, t_{i+k}\}$.

Throughout, given $x\in \CC^n$, $\|x\|$ denotes the 2-norm of $x$, $\|A\|$ or $\|A\|_2$
denotes the matrix norm induced by the vector 2-norm, while $\|A\|_F$ denotes
the Frobenius norm of $A=(a_{i,j})_{i=1, \ldots, n, j=1, \ldots m}$, that is
$\|A\|_F^2 = \sum_{i,j} |a_{i,j}|^2$.
For the matrix 2-norm
the condition number of a square nonsingular matrix is
defined as $\kappa(A){=\|A\|\, \|A^{-1}\|}$, and analogously for the Frobenius norm.
A matrix $A$ is \emph{stable} if all its eigenvalues have negative real part,
and {\it negative definite} if for all unit 2-norm complex vectors $x$, the
quantity $x^* A x$ has negative real part, {namely, the field of values
$W(A) = \{ z\in\CC:\,\, z=x^*Ax, \, x\in\CC^n, \|x\|=1\}$
is all contained in the open left half complex plane.}
The vector $e_i$ denotes the $i$th column of the identity matrix, whose dimension
will be clear from the context; $I_n$ denotes the identity matrix of size $n$, and
the subscript will be omitted when clear from the context.
The notation $[A;B]$ will be often used to express the matrix
obtained by stacking the matrix $B$ below the matrix $A$, both having compatible
dimensions.

Matrix-matrix operations can be transformed into matrix-vector operations
by means of the Kronecker product. 
For given matrices
 $A\in\CC^{n_A\times m_A}$, 
$A=(a_{ij})_{\genfrac{}{}{0pt}{}{i=1, \ldots, n_A}{j=1, \ldots, m_A}}$
and  $B\in \CC^{n_B\times m_B}$,
 the Kronecker product is defined as
\begin{eqnarray}\label{eqn:kron}
 A \otimes B = 
\begin{bmatrix}
a_{11}B & a_{12} B & \cdots & a_{1 m_A} B \\
a_{21}B & a_{22} B & \cdots & a_{2 m_A} B \\
 \vdots &          &        & \vdots      \\
a_{n_A 1}B & a_{n_A 2} B & \cdots & a_{n_A m_A} B \\
\end{bmatrix} \in \CC^{n_An_B \times m_A m_B};
\end{eqnarray}
the vec operator stacks the columns of a 
matrix $X=[x_1, \ldots, x_m] \in \CC^{n\times m}$
one after the other as
$$
{\rm vec}(X) = \begin{bmatrix} x_1 \\ \vdots \\ x_m\end{bmatrix} \in \CC^{nm\times 1} .
$$
We recall some well-known properties of the Kronecker product 
in the next lemma; see, e.g., \cite{Horn.Johnson.91}.

\begin{lemma}\label{lem:properties}
Some properties: 
\begin{enumerate}
\item[(i)]\footnote{{Note the transposition without conjugation 
for $B$. For real matrices
we shall not make this distinction in the following.}} 
vec$(AXB) = (B^\top \otimes A) {\rm vec}(X)$;
\item[(ii)] If $A \in\RR^{n\times n}$ and $B \in\RR^{m\times m}$,
and $\lambda_A\in {\rm spec}(A)$,
$\lambda_B\in {\rm spec}(B)$, then $\lambda_A\lambda_B \in {\rm spec}(A\otimes B)$;
(and every eigenvalue of $A\otimes B$ is the product of eigenvalues of $A$ and $B$)
\item[(iii)] {With the notation of} (ii), $\lambda_A+\lambda_B 
\in {\rm spec}(I_m \otimes A + B^\top \otimes I_n)$;
(and every eigenvalue of $I_m \otimes A + B^\top \otimes I_n$
 is the sum of eigenvalues of $A$ and $B$.)
\end{enumerate}
\end{lemma}

Property (i), transforming the Kronecker operator into a matrix-matrix product
will be called ``unfolding'' in the sequel.

For $X, Y$ real matrices of equal dimensions, the following matrix inner product can be defined,
\begin{equation}\label{eqn:innerprod}
\langle Y, X\rangle = {\rm trace}(Y^\top X) = \vect(Y)^\top \vect(X)
\end{equation}
yielding the Frobenius norm $\|X\|_F^2 = \langle X, X\rangle$.

\begin{definition} \label{def:S}
Let
${\cal L} : \mathbb{R}^{n_A\times n_B}\rightarrow\mathbb{R}^{n_A\times n_B}$,
${\cal L}(X) = \sum_{j=1}^\ell A_j X B_j$
and ${{\mathcal A}} =\sum_{j=1}^\ell B_j^\top \otimes A_j$.
We say that the operator ${\cal L}$ is symmetric positive
definite (SPD) if for any $0 \ne x\in \RR^{n_A n_B}$, 
$x={\rm vec}(X)$, with $X\in\RR^{n_A\times n_B}$,
 it holds that ${{\mathcal A}} = {{\mathcal A}}^\top$ and
$x^\top {{\mathcal A}} x >0$, that is, $\cal A$ is SPD, where
$$
x^\top {{\mathcal A}} x = \langle X, {\cal L}(X)\rangle =
{\rm trace}\left( \sum_{j=1}^\ell X^\top A_j X B_j\right).
$$
The norm induced by this operator will be denoted
by $\|X\|_{\cal L}$.
\end{definition}

\section{Matrix-oriented discretization of differential problems}\label{sec:MatrixDiscr}
In this section, we discuss how certain
features of the setting—whether in the differential operator, the domain, 
or the chosen discretization—can lead to a matrix formulation of the 
discretized problem. A general requirement is that the procedure exploits 
a tensorized discretization space associated with the domain or the 
structure of the problem. 
This tensorization allows us to identify the row and column indices of 
the unknown matrix. 
Assume, for instance, 
that the discrete variables satisfy $(x,y)\in {\cal X}\times {\cal Y}$ 
with ${\cal X}, {\cal Y}\subset \RR$. Then, it may be possible to write 
products of the form $A \bU B$, where the left-hand matrix $A$ acts on 
the $x$ variable, and similarly $B$ acts on the $y$ variable.

This is precisely the setting of steady-state elliptic PDEs 
(Section~\ref{sec:2D_ell}), where a matrix formulation becomes possible 
when the differential operator coefficients are separable in the spatial 
variables; in the 2D case, this is typically associated with rectangular, 
polygonal, or simple domains. Similarly, space-time differential operators 
naturally induce tensorized approximation spaces by separating space and 
time variables (see Section~\ref{sec:spacetime}). Parameter-dependent 
problems also inherently distinguish between independent spatial and 
parameter variables (see Section~\ref{sec:spaceparam}). In both cases, 
the properties of the operator in each component of the tensor product 
space are transferred to the corresponding coefficient matrices.

Finally, we note that variable separability is also a desirable property 
for the right-hand side of the continuous problem, typically a forcing 
function. Indeed, it often leads to an accurate low-rank approximation 
of the corresponding discretized term, thereby enabling the use of 
efficient solvers in the large-scale setting.

\subsection{Elliptic partial differential equations}\label{sec:2D_ell}
For our discussion, we consider two-dimensional
steady-state convection-diffusion equations equipped with
appropriate boundary conditions,
\begin{equation}\label{eqn:convdiff}
\nabla \cdot (\kappa(x,y) \nabla u) + 
\nabla \cdot (\gamma(x,y) u) + 
 \mu(x,y) u = f, \qquad (x,y) \in \Omega. 
\end{equation}
A matrix-oriented algebraic formulation can be derived whenever the 
discretized approximate solution is sought in a discrete tensor product space 
$V^{(r)} \otimes V^{(l)}$; this can be achieved, for instance, by splitting the 
spatial variables into two distinct sets. Upon discretization, the 
algebraic problem is represented in terms of a matrix $\bU$, whose 
entries correspond to the expansion coefficients with respect to the 
bases of $V^{(l)}$ and $V^{(r)}$.
The distinct treatment of the two space
variables is possible assuming that the coefficient matrices
are separable, that is,
$\kappa(x,y)=\kappa_1(x)\kappa_2(y),$ and similarly for $\gamma$ and $\mu$.

The simplest possible setting is that of constant coefficients for the 
two-dimensional Poisson or Helmholtz operators. In this case, remarkably 
successful fast solvers were developed in the 1970s by J.~Adams, 
P.~Swarztrauber, and R.~Sweet\footnote{See the FISHPACK software, \\
\texttt{https://people.math.sc.edu/Burkardt/f77\_src/fishpack/fishpack.html} 
for a variety of geometric domains.}. These approaches combine cyclic 
reduction with the explicit orthogonal spectral decompositions of the 
involved matrices in order to exploit fast transforms; see, e.g., 
\cite{BuGN70,Cooley.Tukey.65,Dorr70,SwarztrauberJuly1977,BuGN70}. Extensions 
of this framework to discretization methods beyond finite differences and 
linear finite elements have also been explored; see, for instance, 
\cite{Bank.78}.

Nonconstant coefficients readily make the solution process far more 
challenging, since explicit spectral factorizations are, in general, no 
longer available. Nonetheless, a classical approach is to still exploit 
fast direct solvers, either through transformations, see, e.g., 
\cite{Bernhardt1984,ConcusDecember1973}, or as a preconditioning strategy 
\cite{Wathen_2015,Benzi.prec.02}. 
Assuming that the coefficients are nonconstant yet separable with respect 
to the variables chosen for tensorization, in the following sections we 
describe in greater detail how linear matrix equations arise across 
different problem settings and discretization methods.

\subsubsection{Finite differences over rectangular domains}\label{sec:FD}
In this section, we assume that $\Omega$ is a rectangle, that is
$\Omega =[\alpha_1, \alpha_2]\times [\beta_1, \beta_2]$.
Following standard procedures,
we discretize each interval and we let 
$\{x_i\}_{i=1,...,n}$, $\{y_i\}_{i=1,...,m}$ be the interior
discretization nodes.
We denote with $\bU_{i,j}$ the approximation 
 of $u(x_i,y_j)$, and we use the
standard three-term stencil finite difference discretization 
$( \kappa_1(x)  u_x)_x|_{x_i,y_j} \approx 
\kappa_1(x_{i-1/2}) u_{i-1,j} + 
(\kappa_1(x_{i-1/2})+ \kappa_1(x_{i+1/2})) u_{i,j} + 
\kappa_1(x_{i+1/2}) u_{i+1,j}$.  
Collecting this expression for all
interior nodes in $x$ gives the usual tridiagonal matrix, multiplied by
the $j$th column of $\bU$, that is
$$
\left ( \kappa_1(x)\kappa_2(y)  u_x)_x|_{x_i,y_j}\right )_{\genfrac{}{}{0pt}{}{i=1, \ldots, n}{}}
 \approx 
T_1 \bU_{1:n,j}\kappa_2(y_j),
$$
where
$T_1 = {\rm Toeplitz}( [\kappa_1(x_{i-1/2}),
\underline{\kappa_1(x_{i-1/2})+ \kappa_1(x_{i+1/2})},
\kappa_1(x_{i+1/2})])$.
Proceeding similarly for the other operators in (\ref{eqn:convdiff}), and
keeping in mind that in $y$ directions
 indexes run by rows in $\bU$, we obtain
\begin{equation}\label{eqn:multiFD}
T_1 \bU D_2 + D_1 \bU T_2^\top + B_1 \bU D_3 + D_4 \bU B_2^\top +  D_5\bU D_6 =
F.
\end{equation}
Here each matrix $D_j$ is diagonal and contains the values of the
coefficient not involved in the derivative, e.g., 
$D_2={\rm diag}(\kappa_2(y_1), \ldots, \kappa_2(y_n))$.
The matrices $B_1, B_2$ account for the first derivative, while
$F_{i,j}=f(x_i,y_j)$.
To complete the derivation, boundary conditions need to be
included. This can be done in a standard manner, by adapting the
entries of the coefficient matrices and the right-hand side.
The procedure has been known for a long time, see, e.g., \cite{Lynch1964}, but we also
refer to \cite{Palitta.Simoncini.16} for implementation details.

The fact that the finite difference 
discretization in the $x-$ or $y-$ directions could be
handled differently was at the basis of the early developments of the ADI 
iteration, which was introduced in 
\cite{Peaceman.Rachford.55}. The idea was originally proposed for
the linear system in the vector form (\ref{eqn:Ax=b})
 and works as follows.
Assume that $\cal A$ can be conveniently split as $
{\cal A}={\cal H}+{\cal V}$, where $H$ includes
finite difference discretization in the $x$-direction, and $V$ that
in the $y$-direction. Then, for a starting vector
$\bu_0$ and properly determined parameters
$\{\omega_j\}_{j>0}$, the following two-step iteration was proposed,
\begin{eqnarray*}
({\cal H}+ \omega_j I) \bu_{j-1/2} &=& - ({\cal V}-\omega_j I) \bu_{j-1} + f \\
({\cal V}+ \omega_j I) \bu_{j} &=& - ({\cal H}-\omega_j I) \bu_{j-1/2} + f .
\end{eqnarray*}
Each iteration requires solving a shifted system with $\cal H$ and $\cal V$.
The case of commuting $\cal H$ and $\cal V$ is classically called the "model problem".
In our context, if $\cal A$ is given by
$I\otimes A + B^\top \otimes I$,
we can use the 
splitting ${\cal H}=I\otimes A$ and ${\cal V}=B^\top\otimes I$
with intrinsically commuting matrices, so that
the iteration can be written in matrix terms,

\begin{equation}\label{eqn:split}
\begin{aligned}
(A+ \omega_j I) \bU_{j-1/2} &= - \bU_{j-1}(B-\omega_j I) + F \\
\bU_{j} (B+ \omega_j I) &= - (A-\omega_j I) \bU_{j-1/2} + F . 
\end{aligned}
\end{equation}

This matrix formulation was first explored in \cite{Smith.68}. 
{The vector and matrix formulations were then
investigated in depth by Wachspress in a series of well-known papers,
aimed at determining optimal parameters under different hypotheses on
the coefficient matrices
\cite{Wachspress.63,Ellner1991}; see section~\ref{sec:lowrank} for 
computational details. 

We notice that in case the discretization leads to a two-term equation
of the type $A_1 \bU B_1 + A_2 \bU B_2 = F$ 
and $A_2, B_1$ are both nonsingular, then
the equation can be formally written as
$A_2^{-1} A_1 \bU  +  \bU B_2 B_1^{-1} = A_2^{-1}FB_1^{-1}$,
which has the desired form to be used for the ADI 
iteration\footnote{When $A_1$ is symmetric and $A_2$ is 
symmetric positive definite, symmetry can be preserved by 
exploiting the Cholesky decomposition of $A_2$, see, e.g., (\ref{eqn:SylvABE1}).}.

\subsubsection{Polygonal and other parameterized domains}
The procedure above can be extended to domains beyond rectangles.
%
As a first well known example,
consider the Poisson equation with zero Dirichlet boundary conditions, 
defined in the annulus sector
$\Omega = \{ (x, y): x=r \cos \theta, y=r \sin \theta, \mbox{and} \ 
r \in [r^{(0)},r^{(1)}], 0\le r^{(0)} < r^{(1)}, \, \theta \in [0, \frac{\pi}{4}] \}$.
Using polar coordinates $(r,\theta)$, 
the differential equation can be rewritten as
$$
-r^2 u_{rr} -  u_{\theta \theta} -  r u_r = r^2 f(r,\theta), \quad (r,\theta) \in [r^{(0)},r^{(1)}]\times[0,\frac{\pi}4].
$$
In the new variables the domain is a rectangle, so that
 this equation can be written in matrix form 
(\ref{eqn:multiFD}), giving the equation
$\Phi T U + UT - \Phi B U = \widetilde F$,
where again
the matrices $B, T \in\RR^{n\times n}$ account for 
the discretization coefficients of the
first and second one-dimensional derivatives, respectively, while
$\Phi={\rm diag}(r_1^2, r_2^2, \ldots, r_n^2)$ and 
the $r_i$'s are the interior discretization nodes of
the interval $[r^{(0)},r^{(1)}]$. 

Other transformations can be considered to arrive at the same algebraic 
framework, provided that the physical domain can be mapped onto a 
rectangular computational domain on which the transformed problem can be 
solved. We refer the reader, for instance, to~\cite{Knupp.Steinberg.92} 
for a broad discussion of mappings associated with grid generation, 
including transfinite interpolation, and to~\cite{FRITTELLI2024286} for 
the case of simple curved domains.

These strategies do not easily extend, for instance, to polygons with 
more than four edges. Moreover, it is crucial to have a computational 
procedure that automatically maps a given two-dimensional domain onto a 
rectangle.
Schwarz-Christoffel conformal mappings elegantly accomplish the goal 
of transforming polygons to rectangular domains,
and their computational realization is available via the Matlab software package
{\sc sc-toolbox}\footnote{Available at: {\tt https://github.com/tobydriscoll/sc-toolbox}}
 \cite{Driscoll1996algorithm,Driscoll2005algorithm}.
The Laplace operator is the most representative
of the strength of Schwarz-Christoffel transformations: 
the operator is invariant under conformal mappings, remaining thus
unchanged in the new variables, 
leading to the algebraic function $\bU \mapsto T_1 \bU + \bU T_1$.
The right-hand side in the resulting matrix equation will 
account for the Jacobian determinant of the transformation.
More general operators, such as reaction-diffusion or diffusion 
with nonconstant coefficients transform via Schwarz-Christoffel mappings into
PDEs with first and second order terms, leading to multiterm matrix equations. 
A peculiarity of the reaction-diffusion equation is the emergence 
of a term containing an element-wise (Hadamard) product.
In this case, an equation of the form
$$
T_1 \bU + \bU T_2 + G \circ \bU = F
$$
arises.  The presence of the Hadamard product
makes solution procedures significantly more challenging.
The same occurs when mapping a convection-diffusion equation; we 
refer to \cite{Hao.Simoncini.21a} for a detailed account.

\subsubsection{General tensor-product approximation spaces and systems} 
Beyond the finite difference setting, matrix formulations 
naturally arise alongside tensor-product approximation spaces, 
driven either by the structure of certain elliptic operators 
or by the choice of a convenient discretization method.
Therefore, the target solution can again be written as a 
combination of elements from distinct spaces. This framework 
applies to spectral methods and isogeometric analysis, 
where global polynomial approximation is paired with the optimality 
properties of the basis functions. As mentioned in 
previous sections, on reference rectangles, finite element 
methods can also be designed to employ tensor-product element spaces.
%
Consider 
$$
- \nabla \cdot (\kappa \nabla u) = f, \quad \mbox{in}\quad \Omega
$$
with $u=0$ on $\partial \Omega$.
For an appropriately defined function space $V$, we consider 
the following variational formulation: find $u \in V$ such that
$$
a(u,v) = (f,v), \quad \forall v \in V,
$$
where $(f,v) = \int_\Omega f(x) v(x)\,\mathrm{d}x$ denotes 
the inner product in $V$ (or $L^2(\Omega)$) and the continuous, 
coercive, symmetric bilinear form is defined as
$$
a(u,v) = \int_\Omega \kappa \nabla u(x) \cdot \nabla v(x)\,\mathrm{d}x.
$$
Assume that $\Omega$ is a rectangle partitioned into regular 
rectangular elements, and let 
$V_h = V_{x,h} \otimes V_{y,h}$ be the finite-dimensional space 
of classical piecewise polynomials in $x$ and $y$. 
Expressing the discrete solution $u_h$ and test function 
$v_h$ in the basis of $V_h$ and substituting them into the weak 
form leads to $\mathcal{A} \bu = b$, where
\begin{equation}\label{eqn:spectralA}
\mathcal{A} = M_y \otimes A_x + A_y \otimes M_x,
\end{equation}
with $M_*$ and $A_*$ denoting the one-dimensional mass 
and stiffness matrices in each direction, 
and $\bu$ the vector of expansion coefficients in $V_h$.
Approximation spaces constructed as tensor products of two simpler 
spaces on a quadrilateral domain—most classically using bilinear 
functions—are standard choices thoroughly discussed in reference 
finite element textbooks, e.g.,~\cite{Strang.Fix.97,Braess.97}. 
However, the matrix-oriented formulation of the resulting linear system 
was less popular in the early days of finite element developments~\cite{Bank.78}.

In spectral methods, given the space $\PP_k$ of 
real-valued polynomials of degree at most $k$, the approximation 
(trial) space is spanned by 
$\{ \phi_{i_1}(x) \phi_{i_2}(y) \}_{0 \le i_1, i_2 \le k}$ with 
$\phi_{i_1}, \phi_{i_2} \in \PP_k$, selected so as to satisfy convenient orthogonality 
properties.
Consequently, an approximate solution can be expanded as
$u^k(x,y) = \sum_{i_1=0}^k \sum_{i_2=0}^k \mathbf{u}_{i_1,i_2} \phi_{i_1}(x) \phi_{i_2}(y)$.
Computing the second-order derivative of the polynomials in each variable,
the operator $\mathcal{A} = I \otimes A_x + A_y \otimes I$ arises, where
$A_*$ contains the coefficients of the differentiation in each 
considered direction; we refer to, e.g.,
\cite[Ch.~7]{Trefethen.00} for a detailed derivation using Chebyshev polynomials,
and to \cite{CHQZ.06} for a general treatment.
Fast Poisson solvers with various boundary conditions, based on the 
ADI method for an operator similar to (\ref{eqn:spectralA}), have recently 
been proposed in \cite{Fortunato.Townsend.20}. Their approach employs spectral methods with
ultraspherical polynomials, which are orthogonal with respect to 
a specific weight function.

A similar discretization technique employing tensor-product spaces 
is Isogeometric Analysis (IGA). This class of approximations relies 
on B-spline functions, which are piecewise polynomials of 
degree \(p\) with \(p - r\) continuous derivatives at each knot 
of multiplicity \(r\). In general, the degree \(p\) is significantly 
higher than that of standard finite element polynomials. 
Within this framework, the approximation procedure begins by 
defining a basis of univariate B-splines via the Cox–de Boor recursion 
formula \cite{DeBo77}. The multivariate trial and test spaces are 
then constructed as the tensor product of these univariate bases. 
Using a Galerkin method to discretize the weak formulation of a 
model problem—such as the Poisson problem—using these spaces again 
yields the coefficient operator (\ref{eqn:spectralA}); 
see, e.g., \cite{Gao.PhDthesis,Sangalli.Tani.16} and references therein.

\vskip 0.1in
Coupled matrix equations often arise when discretizing systems of 
differential equations. As an example, consider the following two-dimensional 
steady-state Navier-Stokes equations with constant viscosity $\nu >0$:
\begin{eqnarray}\label{eqn:ns} 
\begin{array}{rcl}
- \nu \Delta \vec{u} + (\vec{u} \cdot \nabla) \vec{u} + \nabla p = \vec{f},  \qquad
\nabla \cdot \vec{u} = 0 
\end{array} \quad {\rm in} \,\, \Omega ,
\end{eqnarray}
equipped with appropriate boundary conditions on $\partial \Omega$, where $\Omega$ is an open 
bounded domain of $\RR^2$.

 Coordinate-wise with $\vec{u} = (u,v)$ this reads
\begin{eqnarray}\label{eqn:ns_coord}
- \nu \Delta u + u (u_x) + v (u_y)  + \partial_x p &=& f_1 \\
- \nu \Delta v + u (v_x) + v (v_y)  + \partial_y p &=& f_2 \\
\partial_x u + \partial_y v &=& 0 .
\end{eqnarray}
A finite difference discretization of the linearized version of these
equations - the Oseen equations -
on a 2D staggered square grid (MAC scheme, see, e.g., \cite{Elman.99}) leads to the
standard saddle point type linear system
\begin{eqnarray}\label{eqn:saddle}
\begin{bmatrix} 
F_u &  & B_x^\top \\
    & F_v & B_y^\top \\
B_x & B_y &  
\end{bmatrix}
\begin{bmatrix} 
u \\ v \\ p
\end{bmatrix}
=
\begin{bmatrix} 
f_1 \\ f_2 \\ f_3
\end{bmatrix} ,
\end{eqnarray}
where $n^2$ pressure unknown at cell centers are used, and $n(n-1)$ velocity unknowns
at each horizontal/vertical cell side are introduced. The diagonal blocks
discretize the diffusion operators as
$$
F_u = H_1 \otimes I_{n-1} + I_n \otimes H_2, \quad 
F_v = H_2 \otimes I_{n} + I_{n-1} \otimes H_1 .
$$
In the case of constant nonzero wind coefficients, the matrices
$H_1$ and $H_2$ also contain the discretization of the convection operator. 
More generally,
for non-constant but separable wind coefficients, corresponding matrices replace the
identity matrices in $F_u$ and $F_v$. The
discretization of the divergence operator gives
$B_x = I_n \otimes B_u$, $B_y=B_v \otimes I_n$, where
$B \in \RR^{n\times (n-1)}$. 
By unfolding the Kronecker form of these
matrices we obtain the following three matrix equations 
\begin{eqnarray}\label{eqn:main3}
H_2 \bU + \bU H_1^\top + B_u^\top \bP  &=& F_1  \nonumber\\
H_1 \bV + \bV H_2^\top + \bP B_v &=& F_2  \\
B_u \bU  +  \bV B_v^\top  &=& F_3 . \nonumber
\end{eqnarray}
Here {$B_u, B_v\in\RR^{n_1\times n_2}$}, $F_1\in\RR^{n_2\times n_1}$, $F_2\in\RR^{n_1\times n_2}$ and
$F_3\in\RR^{n_1\times n_1}$, so that
 $\bU \in \RR^{n_2\times n_1}$, $\bV \in \RR^{n_1\times n_2}$
and $\bP \in \RR^{n_1\times n_1}$.

Neglecting the nonlinear term in (\ref{eqn:ns_coord}) yields 
the Stokes problem, whose MAC discretization proceeds along the same lines. 
Similarly, discretizing the problem with suitable finite elements, 
as described earlier in this section, leads to an analogous algebraic structure.
The discretization of the biharmonic equation also leads to a similar 
\(3\times 3\) block system; see, e.g., \cite[equation (1.14)]{Silvester.Mihajlovic.04}. 
Here, the first two diagonal blocks correspond to the mass matrices associated 
with the interior and boundary nodes, respectively, while the off-diagonal 
blocks represent stiffness matrices that may exhibit a Kronecker structure.

\subsubsection{Algebraic equations stemming from $d$-dimensional differential problems}
Problems defined on three-dimensional regular domains, such as a 
parallelepiped, naturally follow the same approach as those described 
in the previous sections, except that an additional spatial dimension must 
be accounted for. As an example, consider a 3D self-adjoint elliptic equation 
with constant coefficients. Discretizing this problem via 1D finite differences 
along each coordinate direction yields the following linear system in Kronecker form:
\begin{equation}\label{eqn:3D} 
(I \otimes I \otimes A_1 + 
I \otimes B_2^\top \otimes I +
 C_3^\top \otimes I \otimes I) \bu = f , 
\end{equation}
where each nontrivial matrix factor corresponds to the discretization 
of a 1D second-order operator, incorporating the boundary conditions 
where appropriate. Since this setting can also be handled via fast transforms, 
it does not require a fundamentally new framework.
Instead, finite element discretization will give
$$
\left( \sum_{i=1}^3 C_i^\top \otimes B_i^\top \otimes A_i\right ) \bu = f
$$
where the emerged matrices correspond to mass matrices.
The problem can still be viewed as a matrix equation in case some of the terms
can be ``collected'', that is for instance,
$$
\left( 
(C_1^\top \otimes B_1^\top) \otimes A_1 +
(C_2^\top \otimes B_2^\top) \otimes A_2 +
(C_3^\top \otimes B_3^\top) \otimes A_3
\right ) \bu = f;
$$
this yields the form (\ref{eqn:main}), where the dimensions of the right and left
matrices may differ significantly.
Most discretization methodologies discussed in the previous sections may lead to
these formulations for three-dimensional problems.

A true game changer arises when a problem is posed in more than three 
dimensions or involves multiple parameters with distinct behaviors, 
giving rise to tensor algebraic equations. In particular, within this 
setting, even the classical notion of \emph{low} rank for the right-hand 
side loses its standard meaning.
In these cases, matrix formulations are no longer appropriate, and the 
problem should be addressed in a \emph{truly tensorized} 
format~\cite{Kolda.Bader.09}. More precisely, the discretization of 
multidimensional differential equations can be formulated using various 
tensor approaches, in which the discretized operator is represented or 
accurately approximated in tensor format~\cite{Cohenetal.15,Cohen.DeVore.15}. 
Different representations have been considered for separable or 
quasi-separable PDEs, including the hierarchical Tucker 
format~\cite{Hackbusch.Khoro.Tyrty.05,Hackbusch.Khoromskij.00,BSU.16}, 
the standard Tucker format, the tensor-train 
format~\cite{Dolgov.Khoromskij.Oseledets.13,Khoromskij.Schwab.2011,Khoromskij.18}, and 
other sparse formats~\cite{Bachmayretal.18}, alongside the canonical 
polyadic decomposition, which is more commonly employed in signal 
processing and machine learning.  \cite{DeLathauweretal.04,Hong.Kolda.Duersch.20}.

In Section~\ref{sec:tensor_eqn}, we briefly discuss algorithms for the 
Kronecker formulations introduced above and provide additional pointers 
to solvers developed for various tensor formats.

\subsection{Space-time and space-parameter problems}\label{sec:spacetime}
Tensor-product spaces inherently emerge when dealing with distinct 
types of variables, such as space--time, space--parameter, or 
space--random variables. In classical methods for the time discretization 
of initial-value problems, the unknown depends on temporal and spatial 
variables belonging to a domain $(0,t_{\rm fin}) \times D$, where $D$ denotes the 
spatial domain and $t_{\rm fin}>0$ is the final time.

Time discretization employs ``marching schemes'', in which the solution is
approximated at subsequent time instances; its 
quality can be adjusted by using a pletora of methods from the ODE literature, 
that adaptively improve the accuracy as 
time steps proceed \cite{Gear.81,Ascher.Petzold.98}.
On the other hand, these schemes are inherently sequential, and they require 
data to be sufficiently
regular for the control of the approximation error to have a solid theoretical justification.  

Low regularity in the data, as well as the 
demand for high computational efficiency, has motivated the exploration 
of so-called all-at-once space-time discretizations, aiming to extend 
the versatility of spatial discretization techniques to the temporal variable. 
Two main approaches have been pursued: the first enhances 
classical ODE time-stepping schemes and is deferred to Section~\ref{sec:ParaDiag}, 
whereas the second departs from the ODE framework and treats time 
as an additional spatial-like coordinate. 
More precisely, when the spatial domain is time-independent, 
the discrete solution is sought in a tensor-product approximation 
space ${\cal T}_{h_t}\otimes {\cal S}_{h_s}$.
Examples of this setting include IGA space-time discretizations, 
where multivariate B-splines are applied to both the spatial and 
temporal variables. To illustrate the resulting formulation, 
consider the following heat equation:
$$
u_t = \nabla \cdot (a \nabla u) + f, \quad \mbox{in} \quad (0,t_{\rm fin}) \times \Omega,
$$
equipped with homogeneous spatial boundary conditions and a 
zero initial condition. Applying a space-time Galerkin method 
with suitably defined function spaces yields the following generalized Sylvester equation:
$$
M_s \bU G_t + K_s \bU M_t = F
$$
where $M_*$ ($*=s,t$) denote the mass matrices associated with
 the corresponding spaces, $K_s$ is the spatial
stiffness matrix and $G_t$ corresponds to the inner product involving the
 time derivative; see, e.g., \cite{LOLI20202586} and the references therein.

This approach naturally extends to the discretization of higher-order 
time derivatives within a variational framework based on Galerkin or 
Petrov--Galerkin methods over tensor-product trial and test spaces. 
Such a strategy is employed, for instance, in the numerical treatment of 
the wave equation under low data regularity. The resulting space-time 
discretization directly yields multiterm matrix equations in which, once again, 
the left- and right-hand matrices correspond to the spatial and temporal spaces, 
respectively; see, e.g., 
\cite{Ferrari.Perugia.Zampa.26,Henningetal.22,Loli.Sangalli.25}. 
Tensor-product discretization strategies also arise in a variety of 
variational formulations for parabolic equations utilizing tailored 
approximation spaces; see, e.g., \cite{Perugia.Schwab.Zank.23,XU2025117683}.

\subsubsection{The ParaDiag paradigm}\label{sec:ParaDiag}
Time-marching schemes are inherently sequential, creating a 
significant bottleneck for efficient implementations on high-performance 
architectures. To overcome this limitation, 
matrix-oriented formulations have been widely explored to parallelize 
classical time-stepping strategies, such as Euler 
and Runge--Kutta methods. In this paradigm, all time steps are 
solved simultaneously by assembling the entire space-time 
problem into a single matrix equation. Assuming 
that spatial discretization has already been performed, 
the semi-discrete problem can be written as the following system of ODEs:
$$
M \dot{\bu}(t) + K \bu(t) = f(t), \qquad \bu(0)=\bu_0.
$$
Various multistep discretization strategies transform 
the system above into the following generalized Sylvester equation:
$$
M \bU T_1 + K \bU T_2 = F_1,
$$
where the order of the square matrices
$T_1$, $T_2$ corresponds to the number of time steps
employed. As an elementary example, consider the implicit Euler scheme
over a uniform grid $\{t_i\}_{i=0, \ldots, N}$ with
step size $\Delta t = t_{j+1}-t_j$ and define
$\bU = [\bu_1, \ldots, \bu_N]$ where $\bu_i \approx \bu(t_i)$.
This yields
$$
M \bU T - K \bU = F + \frac 1 {\Delta t} M \bu_0 e_1^\top, \qquad
T = \frac 1 {\Delta t} {\rm Toeplitz}([0, \underline{1}, -1]).
$$
Since \(T_{1}\) and \(T_{2}\) are often much smaller than the 
spatial discretization matrices \(M\) and \(K\), specialized strategies can 
be exploited (see Section~\ref{sec:largesmall_Sylv}). This framework has 
inspired extensive literature focusing on well-conditioned diagonalizations of 
the time-stepping matrices\footnote{See {\tt https://parallel-in-time.org/methods/paradiag.html}.} 
or on efficient iterative solvers. However, the simple example above 
is overly idealized, as this discretization yields a 
Jordan block for \(T\) and thus offers no advantage over 
standard time-marching schemes. 
Viable remedies include using nonuniform time steps—which break the 
constant-diagonal structure—combined with higher-order 
discretizations that produce matrices \(T_{1}\) and \(T_{2}\) with 
more favorable spectral properties; see 
\cite{gander2021paradiagparallelintimealgorithmsbased} for state-of-the-art 
strategies, and for the use of circulant approximations to $T_1$ and $T_2$, to be
employed in fixed-point-like iterations or as preconditioners in Krylov methods.

\subsection{Parameter-dependent problems}\label{sec:spaceparam}
The coefficients of the given differential operator may depend on one 
or more sets of parameters. In this case, the algebraic solution $\bU$ 
also depends on these parameters, inheriting a regularity governed by 
that of the coefficients. Typically, this results in a (generalized) Sylvester equation:
\begin{equation}\label{eqn:Sylv_param}
A(\mu) \bU + \bU B(\eta) = C D^\top,
\end{equation}
where $\mu$ and $\eta$ denote scalar parameters or parameter vectors. 
Consequently, $\bU = \bU(\mu, \eta)$, meaning that the solution varies 
with the parameter values. Depending on the problem setting, the 
right-hand side may also exhibit parameter dependence.
Black-box techniques from model order reduction 
can be used to construct a reduced basis from solution snapshots, 
yielding a surrogate reduced-order matrix equation that can be efficiently 
solved across the entire parameter range.
A similar situation arises in the stability analysis of dynamical systems, 
which often leads to Lyapunov or Riccati 
equations~\cite{Schmidt.Haasdonk.18,Son.Stykel.17}. However, 
generating the snapshots can be computationally demanding, 
especially when it requires simulating the \emph{full} system dynamics 
across a large number of parameter values.

The algebraic formulation can be more affordable
whenever  an explicit expansion or linearization
of the parameters is available. 
As an example, consider the following parameterized diffusion equation,
$$
- \nabla\cdot ({a(x,y,\omega)} \nabla u) = 0\quad {\rm in} \quad(0,1)^2 ,
$$
where $a(x,y,\omega)= \alpha_1 \phi_{1}(x) \psi_{1}(y) + \ldots +
\alpha_{m} \phi_{m}(x) \psi_{m}(y)$, which may stem from the truncation
of a series expansion, see, e.g.,
\cite{Khoromskij.Schwab.2011}.
Tensorised-discretization gives
$$
\sum_{j=1}^{m} 
\alpha_j ( A_{j,x} \bU D_{j,y} + D_{j,y} \bU A_{j,y}) = {F},
$$
which is a linear matrix equation with $2m$ terms.
Note that in this case, all matrices stem from the space variable discretization.

Another example is given by the presence of random inputs.
A common realization in uncertainty quantification consists of representing
the coefficient as a random field, which can be expressed as a
linear function of a finite number of real-valued independent random
variables $\xi_j \, : \, {\bm\Omega} \to \Gamma_j \subset \RR$ of the form
$$
a(\bx,\omega) = a_0(\bx) + \sum_{j=1}^m a_j(\bx)\xi_j(\omega),
$$
where $\bx$ is the space variable in two or higher dimensions.
A popular choice for this representation is the truncated
Karhunen-Lo\`eve expansion. This gives
$$
a(\bx,\omega) = \mu(\bx) + \sigma \sum_{j=1}^m \sqrt{\lambda_j} \phi_j(\bx)\xi_j(\omega),
$$
where $\mu$ and $\sigma$ are respectively the expected value and standard deviation
of the diffusion coefficient, and $\{\lambda_j, \phi_k\}$ are eigenpairs of the
operator associated with the scaled covariance function, with the (real) $\lambda_j$s sorted
in decreasing order.
Under certain assumptions on the random variables and on the coefficients
$a_j(\bx)$, $j=0, \ldots, m$, the problem can be shown to be well posed; we refer
to \cite[Chapter 9]{LordPowellShardlow.14} for a more detailed 
discussion and further literature. Within this framework, stochastic Galerkin methods
aim at approximating the solution $u$ via weak approximations in the finite-dimensional
tensor product approximation spaces $Z_h \otimes S_p$, where
$Z_h$ belongs to a sufficiently regular Sobolev space, while $S_p$ in a subset of weighted
square-integrable functions in $\Gamma = [-1,1]^m$; see, e.g., 
\cite{Babuskaetal.07} for a collocation method in this framework. 
The space $S_p$ is commonly chosen
as a space of multivariate or tensor-product polynomials of total degree not greater than $p$.
As a consequence, ${\rm dim}(S_p) = (m+p)!/( m! p!)$, which grows very quickly with the polynomial degree and the number of expension terms.
The tensor product form of the approximation space leads to a linear matrix equation
of the type (\ref{eqn:main}) with $\ell=m+1$ terms, that is
$$
K_0 \bU G_0 + 
K_1 \bU G_1 + \ldots + 
K_m \bU G_m = f_0 g_0^\top ,
$$
equipped with appropriate boundary conditions.
 For this diffusion problem discretized by finite elements, 
the matrix $K_0$ is the mean diffusion matrix, while
each $K_i$ with $i>0$ is the diffusion matrix associated with the $i$th eigenpair
of the covariance matrix of the random variable.
The right matrices $G_i$s are defined as inner products involving the bases
of the random space and the random variable.
The vector $f_0$ is the right-hand side associated with the deterministic problem,
and $g_0$ is the first column of $G_0$. As for the previous cases where a 
tensor product
approximation space was used, $\bU$ contains the coefficients in the expansion in
the tensor product basis of $Z_h \otimes S_p$.

This formulation can be generalized to other differential operators or systems of
differential equations with random data, 
see, e.g., \cite{Ernstetal.09,Khan.Powell.21,Khanetal.19,Dolgov.Stoll.17}. 
Approaches have recently been devised that combine low-rank and 
sparse representations in a tensorized format, using an 
adaptive Galerkin method such as the one outlined above to compute the solution
\cite{bachmayr2025}.

\section{Differential dynamical systems}\label{sec:dyn}
Matrix equations classically arise in the stability analysis of 
linear or linearized continuous dynamical systems  in
state-space description. Consider the semi-discretized
problem
$$
\left \{ 
\begin{array}{ll}
\dot{x} =& A x + B u \\
y&= C x ,
\end{array}
\right .
$$
where $x$ defines the system state, the matrix
$A$ corresponds to the discretization of a continuous elliptic operator,
$u$ is the input (control) vector, $y$ is the output vector,
 and the constant matrices $B, C$ identify the input and output
control points in the domain, respectively. 
In the following we assume that $A$ and $B$ are time independent.
The system is stable if $A$ is stable, that is it
 has eigenvalues lying in the open left half plane.
We say that the system is reachable under certain hypotheses
if the system state can be deduced from the input vector $u$.
The system is (completely) reachable if and only if the matrix
$K=[B, AB, A^2B, \ldots, A^{n-1}B]$ has (maximum) rank $n$ 
\cite{Antoulas.05}.
A key result involving the Lyapunov equation first states that $K$ is full rank, so that
the system is reachable, if and only if the matrix $\bP(t)$ is positive definite
for some $t>0$, where
\begin{equation}\label{eqn:Pt}
\bP(t) = \int_0^t e^{\tau A} BB^\top e^{\tau A^\top} {\rm d}\tau.
\end{equation}
When $A$ is stable, the integral converges as $t\to \infty$,
 and $\bP$ —known as the infinite reachability Gramian — solves the Lyapunov equation
$$
A \bP + \bP A^\top + BB^\top = 0.
$$
Similarly, reconstructing the state from the observations 
\(y\) leads to the concept of observability and to the infinite observability Gramian
$\bQ$ which solves 
$A^\top \bQ + \bQ A + C^\top C = 0$.


Unlike in elliptic problems, the solution to these matrix equations 
primarily encodes system stability rather than approximating the 
continuous problem. 
It also defines optimal energy functionals for analyzing and designing 
stabilizing feedback controllers \cite[Lemma 4.29]{Antoulas.05}. 
Furthermore, the solutions \(\bP\) and \(\bQ\) are used in model order 
reduction via balanced truncation \cite[Chapter 7]{Antoulas.05}, 
while the Sylvester equation arises when computing the 
cross Gramian \cite[Section 4.3.2]{Antoulas.05}.

To strike a balance between the possible lack of approximation of 
\emph{linear} systems, and the computationally unaffordable nonlinear ones,
\emph{bilinear} dynamical systems have been considered in the control literature.
These take the form
$$ \left \{ 
\begin{array}{ll}
	\dot{x} =& A x + \displaystyle\sum_{i=1}^m N_i u_i x +  B u \\
y&= C x ,
\end{array}
\right .
$$
where $u_i$ are the components of the control vector function $u$.
We refer to \cite{BB.inbook.17} for a discussion of the occurrence 
and relevance of bilinear systems.
To characterize the controllability and observability of the 
bilinear system,
the following {\it generalized} Sylvester equation is employed\footnote{The
terminology ``{\it generalized} Sylvester equation''
is specifically used in the control literature, although it may clash with
the classical use of ``generalized Sylvester equation''  for the
case $\ell = 2$ in (\ref{eqn:main}), with all four non-trivial matrix
coefficients.}
\begin{equation}\label{eqn:Dyn_multi}
A \bU + \bU A + N_1 \bU N_1^\top + \ldots + N_d \bU N_d^\top = F ,
\end{equation}
which is a special case of the linear matrix equation
(\ref{eqn:main}). Note that here the $N_i$s have low rank, 
related to the control functions $u_i$. Similar equations are
obtained by analyzing stochastic linear differential equations
\cite{Benner.Damm.11}.

We mention in passing that, upon a change of variables,
$\bP(t)$ in (\ref{eqn:Pt}) represents the solution to
the differential Lyapunov equation 
\begin{equation}\label{eqn:DiffLyap}
 \dot{\bU}(t) = A \bU(t) + \bU(t)  A^\top + C , \qquad
\bU(0) = 0, 
\end{equation}
which serves as a fundamental tool for stability analysis
and controller design in linear time-varying systems;
the Sylvester counterpart is defined analogously.  
Equilibrium points of the
differential Lyapunov equation, which correspond to solutions of the 
algebraic Lyapunov equation,
are used to construct quadratic Lyapunov functions for 
asymptotically stable linear
time-invariant systems~\cite{Behr.Benner.Heiland.19}.
Finally, Sylvester-type matrix equations also arise in related 
dynamical system problems not further pursued here, such as solving Riccati 
equations \cite{Behr.Benner.Heiland.18,Kleinman_68,Benner.Saak.survey13}, linearizing Riccati 
equations in optimal/robust control and observer design 
\cite{Barlowetal.92,Carvalho.Datta.11}, and, indirectly, Hopf bifurcation analysis for PDEs
\cite{Meerbergen.Spence.10,Elman.Wu.13}.


As a side remark, {\it parameterized} dynamical systems—crucial 
in many engineering frameworks—naturally lead to 
parameter-dependent equations over discrete or continuous parameter 
sets; see \cite{Bauretal.inbook.17} and references therein. 
Furthermore, {\it systems} of coupled multiterm linear equations 
play a key role in analyzing linear jump-parameter systems 
with Markovian transitions \cite{Borno.95}.

\subsection{Other model problems}
Kronecker forms have emerged in a variety of models, yet systematic 
efforts to fully exploit this structure at the algebraic level 
through matrix formulations have only been made over the past decades. 
To illustrate this framework, we next review some of these approaches.

{\it PDE-constrained optimization.}
A major step toward adopting convenient matrix formulations is 
the so-called all-at-once approach for PDE-constrained optimization problems 
associated with dynamical systems. As in the space-time setting, 
the Kronecker product is used to combine spatial discretization with 
the simultaneous approximation of the solution across all time steps of 
a time-marching method. 
Although all-at-once strategies have been explored in several studies, 
taking the additional step of deriving an explicit matrix formulation 
is a more recent development.
In this presentation, we adopt the notation and formalism of \cite{Stoll.Breiten.15}.
Consider the minimization problem
$$
\min_{y,u} 
\frac 1 2 \|y-y_{obs}\|^2_{L_2(\Omega_1)} +
\frac {\beta} 2 \|u\|^2_{L_2(\Omega_2)} ,
$$
where $y_{obs}$ is the desired/observed state on a subset $\Omega_1$ of $\Omega$, 
and $u$ is the control on a subset $\Omega_2$ of $\Omega$,
constrained to the following heat equation, which relates
the state $x$ and the control \cite{Troelzsch.book},
$$
y_t - \nabla^2 y = u, \quad {\rm in} \,\, \Omega, \qquad
y=f , \quad {\rm on} \,\, \partial\Omega .
$$
Taking into account all time steps simultaneously
in the interval $[0, t_{\rm fin}]$, a Lagrangian method leads to the 
following discrete objective function
$$
J(y,u) = \frac \tau 2 (y-y_{obs})^\top {\cal M}_1 (y-y_{obs}) +
\frac{\tau\beta} 2 u^\top {\cal M}_2 u,
$$
where the block diagonal matrices
${\cal M}_i = {\rm blkdiag}(\frac 1 2 M_i, M_i, \ldots M_i, \frac 1 2 M_i)$,
$i=1,2$ collect the mass matrix relative to
 the domain $\Omega_i$ at all timesteps, with a finite element
discretization.
Similarly, $y$ and $u$ now are very long vectors of the state and
control discretized functions at {\it all} time instances.
For the constraint equation, implicit Euler timestepping 
(see section~\ref{sec:ParaDiag}) gives
${\cal K} y - \tau {\cal N} u = d$, where
$$
{\cal K}=I \otimes (M+\tau K) - J \otimes M, \quad
{\cal N} = I \otimes N, \quad d = e_1 \otimes (M_1 y_0)  + {\bm 1} \otimes f ;
$$
here $M$ is the mass matrix on $\Omega$, $J$ has ones on the 
diagonal below the main diagonal and zeros elsewhere, and
$N$ (square or rectangular) represents the control term.
The first order condition when using Lagrange multipliers (in the variable
$p$), gives the Kronecker structured system
$$
\begin{bmatrix}
\tau {\cal M}_1 & 0 & - {\cal K}^\top \\
0 & \beta \tau  {\cal M}_2 & \tau {\cal N}^\top \\
-{\cal K} & \tau {\cal N} & 0 
\end{bmatrix}
\begin{bmatrix}
y \\ u \\ p
\end{bmatrix}
=
\begin{bmatrix}
\tau {\cal M}_1 y_{obs} \\ 0 \\ d
\end{bmatrix} .
$$
By unfolding each Kronecker product into 
the corresponding matrix-matrix
product, we obtain the matrix system
\begin{eqnarray}\label{eqn:all-at-once}
\tau I' \bY M_1 - L^\top \bP + M \bP J &=& \tau Y_{obs} M \nonumber\\
\beta\tau I' \bU M_2 + \tau \bP N^\top &=& 0 \\
- L \bY + M \bY J^\top + \tau \bU N  &=& M_1 y_0 e_1^\top + f {\bm 1}^\top ,\nonumber
\end{eqnarray}
which is reminiscent of the system of matrix equations in
(\ref{eqn:main3}). Here $I'$ is the identity matrix with 
$1/2$ in the first and last diagonal elements.

The matrix formulation may look azardous in this case, for the
presence of a number of different matrices, each playing a specific
role, and the occurrence of three matrix equations. 
It was shown in \cite{Buengeretal.21} that under non-restrictive conditions
this type of problem can be rewritten as a single multiterm matrix 
equations, thus fitting the framework in (\ref{eqn:main}).
A different venue was taken in
\cite{Dolgov.Stoll.17}, where a related all-at-once formulation of
a PDE-constrained optimization problem was solved using an
ad-hoc alterning low-rank method in tensor-train format, see also section~\ref{sec:tensor_eqn}.

{\it Fractional differential equations.} 
Differential equations with fractional derivatives are a key ingredient 
in the modeling of non-local phenomena, as they allow the model to capture 
the time memory and space non-locality of the system \cite{Meerschaertetal.06}. 
Although the study of derivatives of arbitrary order—so-called fractional 
order—is an old topic in mathematics, this field of research has bloomed 
only in recent decades. This growth can be attributed to the increasing use of 
fractional calculus in areas such as biology, physics, 
and engineering, together with the availability of more computationally 
efficient tools that allow for the solution of more realistic problems \cite{Frac.Indam.21}.

Compared with standard finite difference or finite element 
discretizations, the matrices arising from the discretization of 
these operators exhibit quite different properties. For a large class 
of cases, they possess a Toeplitz structure \cite{LEI2013715,PodCSCV09,Novati.14};
see \cite{BurrageHaleKay2012} for an example of a different finite element approach. 
Moreover, for a broad range of problems, a careful derivation leads to an 
algebraic equation in Kronecker form, which can then be transformed into 
a (system of) matrix or tensor equations; 
see, e.g., \cite{Breiten.Simoncini.Stoll.16,DOLGOV2016604,HARKER2015370}.

\section{Algebraic properties of the solution}\label{sec:decay}
We first recall that existence and uniqueness of the solution 
to the Sylvester equation is obtained if and only if the spectrum of
$A$ and $-B$ do not intersect \cite[Th. 4.4.6]{Horn.Johnson.91}. 
Consider $A\bU + \bU B = F$ with all square matrices; the same result
can be ensured by Roth's theorem \cite{Roth.52}, under the hypothesis
that the two matrices
\begin{equation}\label{eqn:Roth}
\begin{bmatrix}
A & F \\ 0 & B
\end{bmatrix}, \qquad
\begin{bmatrix}
A & 0 \\ 0 & B
\end{bmatrix}
\end{equation}
be similar. Other equivalent definitions exist that rely on series expansions, integrals
or spectral decompositions \cite{Simoncini.survey.16}; spectral information will be 
employed to devise explicit
forms of the solution in later sections. 
Roth's result may be more insightful than the nonsingularity
assumption of the Kronecker sum $B^\top \otimes I + I \otimes A$, because
it directly works with the data. 
In the control literature, problem (\ref{eqn:Sylvester})
often appears in the symmetric form $A \bU E^\top + E \bU A^\top = F_1F_1^\top$.
If $E$ is SPD then a ``symmetrized'' version can be considered: setting
$E=LL^\top$, then the equation  becomes
\begin{equation}\label{eqn:SylvABE1}
\widehat A \widehat \bU  +  \widehat \bU {\widehat A}^\top =
{\widehat  F}_1 
{\widehat  F}_1^\top,
\end{equation}
with $\widehat A  = L^{-1} A L^{-\top}$, $\widehat \bU  = L^{\top} \bU L$, and
$\widehat  F_1 = L^{-1} F_1$.

Except for obvious cases, it is hard to say anything useful about
the solvability of the general case in 
(\ref{eqn:main}), or about the spectrum of $\cal A$ in (\ref{eqn:Ax=b}), 
even assuming that spectral information on $A_i$ and $B_i$ is available 
\cite{Lancaster1970}.
Fortunately, 
for problems stemming from the discretization of PDEs, nonsingularity of the
coefficient matrix $\cal A$ is usually inferred by properties of
 the discretized operators, such as continuity and coercivity, which also
transfer to properties of the single coefficient matrices. Such properties often
include ill-conditioning measures and mesh parameter dependencies that enable one to
identify the spectral leading portion of the multiterm algebraic operator. This study
is crucial in the design of various algebraic solvers as well as of effective
preconditioners, see section~\ref{sec:multiterm}.
Note that any linear operator 
$\mathcal{L}:\mathbb{R}^{n_A\times n_B}\rightarrow\mathbb{R}^{n_A\times n_B}$ can 
be written in the form (\ref{eqn:main}) with a uniquely defined minimum 
number of terms $\ell$ called the \emph{Sylvester index}; see \cite{Kostantinovetal.00}.

Given a general linear matrix equation \eqref{eqn:main} written 
in the form $\mathcal{L}(\bU)=F$,
one would like to characterize the 
symmetry and positive definiteness (see Definition~\ref{def:S})
of $\mathcal{L}$ by
looking only at the properties of the matrices $A_j$ and $B_j$ and avoid the construction of
the large matrix ${\mathcal A}$.

 Assuming $\ell$ to be the Sylvester index of $\mathcal{L}$, it 
is easy to show that $\mathcal{L}$ is a symmetric operator if 
and only if the matrices $A_j$ and $B_j$ are
symmetric for all $j=1,\ldots,\ell$. On the other hand, in general, it is not possible to identify
the positive definiteness of $\mathcal{L}$ by examining the spectral 
distributions of $A_j$ and
$B_j$, even when these are completely known; see, e.g., \cite{Lancaster1970}. Note
that for $\mathcal{L}$ to be SPD it is not necessary 
for all the $A_j$'s and $B_j$'s to be positive definite.
Nevertheless, if $A_j$, $B_j$ are positive definite for all
$j=1,\ldots,\ell$, then $\mathcal{L}$ is positive definite; 
see, e.g., \cite[Proposition 3.1]{Vandere_Vandew.10} for $\ell =2$.
In the case of the Lyapunov and Sylvester operators, positive definiteness
can indeed be derived from spectral information of the involved matrices. 

We also notice that estimates of the solution trace may be of interest,
obtained without the computation of the solution itself; see
\cite{Truhar.Veselic.07} for bounds associated with the Lyapunov
equation.

We next turn to analyzing the properties of the discrete problem coefficients.
The algebraic structures of the data, 
such as low rank, sparsity or bandedness, may be inherited in some form
by the solution of the linear equation (\ref{eqn:main}); this is most evident
for the Sylvester equation ($\ell=2$) for which a number of results
have been derived. Knowing this solution structure
in advance may guide the development of effective numerical solution methods 
(see sections~\ref{sec:sparseetal} and \ref{sec:lowrank}).
Moreover, it may support reduction strategies, e.g. lumping, during 
the discretization phase, or 
the construction of thresholding strategies during
sparsity-oriented approximations to associated operators, see, e.g.,
\cite{Bertaccini.Durastante.17,Haber.Verhaegen.16,VOET2026118762,Voet.25,Canutoetal.16}.

\subsection{Pattern decay}
The inverse of a banded matrix is full in general, and in
particular it is not banded. Nonetheless, its entries exponentially 
decay as their location deviates from the main diagonal. Such a decay pattern was 
analyzed in detail in \cite{SDWFMPWS84}.
For $M\in\RR^{n\times n}$ being
a general symmetric positive definite matrix with bandwith $b$ it holds that 
\begin{eqnarray}\label{eqn:demko}
|(M^{-1})_{ij} | \le \gamma q^{\frac{|i-j|}{b}}
\end{eqnarray}
where $\kappa$ is the condition number of $M$,
$q=(\sqrt{\kappa}-1)/(\sqrt{\kappa}+1)$,
$\gamma = \max\{\lambda_{\rm min}(M)^{-1}, \hat \gamma\}$, and
$\hat\gamma = (1+\sqrt{\kappa})^2/(2\lambda_{\max}(M))$; in this
bound the diagonal elements of $M$ are assumed not to be
greater than one. It is thus natural to expect that the decay
may appear, in some form, also in Kronecker sums, that is
\begin{eqnarray}\label{eqn:kronsum}
S = M \otimes I_n + I_n \otimes M .
\end{eqnarray}
In our setting, $S^{-1}$ is the inverse of the Lyapunov operator.
A large amount of
literature has focused on the inverse entries of (irreducible) tridiagonal matrices
for which explicit formulas and recurrence relations
are now available; see, e.g., \cite{Vandebriletalbook1.08} 
and their references. As a sample, we report in Figure~\ref{fig:poisson_decay}(Left) a
typical pattern for the inverse of the tridiagonal matrix corresponding to
the 1D second order derivative.
Some of these results can be generalized to {\it block} tridiagonal cases, of which
(\ref{eqn:kronsum}) is a particular case for $M$ tridiagonal, however 
accurate estimates for the entries
have only been obtained under more restrictive assumptions \cite{Nabben.99}.
In \cite{MeurantJul.1992}, for instance, the case of the discretization of 
the two-dimensional
Poisson operator was considered, which corresponds to (\ref{eqn:main}) 
with $M$ SPD, tridiagonal and with constant coefficients. In the same reference,
non-monotically decaying pattern  has been observed,
and  explained in detail for the case of the discrete Laplacian, for which
precise estimates are also available \cite{Bramble.Thomee.69}, \cite{McAllister.Sabotka.73},
\cite{Vejchodsky.Solin.07}; such pattern  is clearly
related to the behavior of Green's function for the continuous 
problem, see below.
The situation is more involved when $M$ is any tridiagonal SPD
matrix, or more generally any banded SPD matrix. Clearly, classical bounds such
as the one in (\ref{eqn:demko}) cannot accurately catch a possible non-monotonic pattern,
although its detection can be crucial in sparsity-based approximation procedures.

\begin{figure}[htb]
\centering
\includegraphics[width=2.4in,height=2.4in]{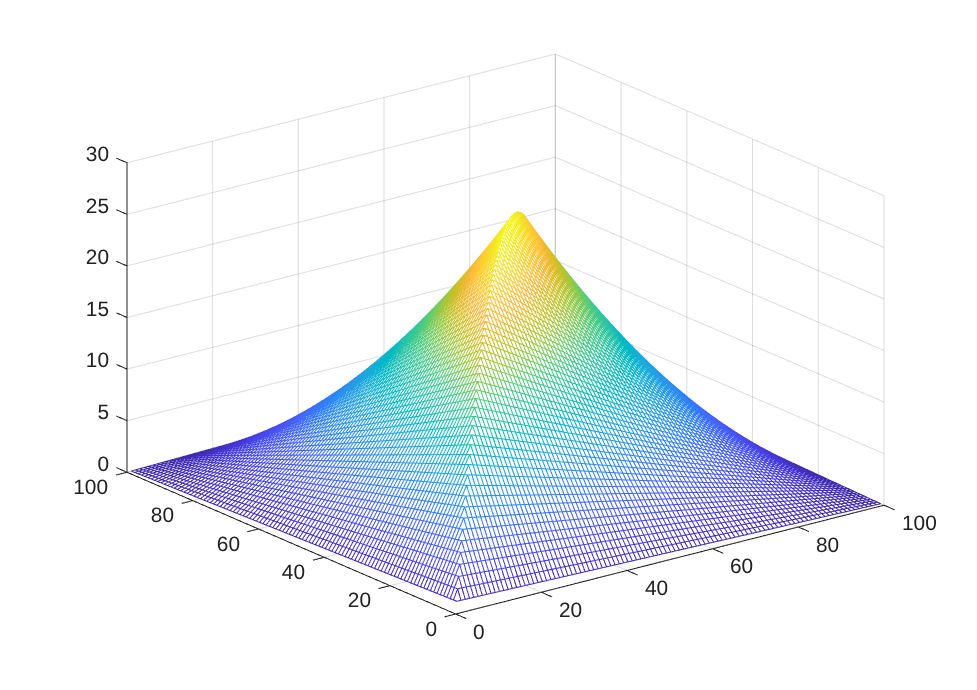}
\includegraphics[width=2.4in,height=2.4in]{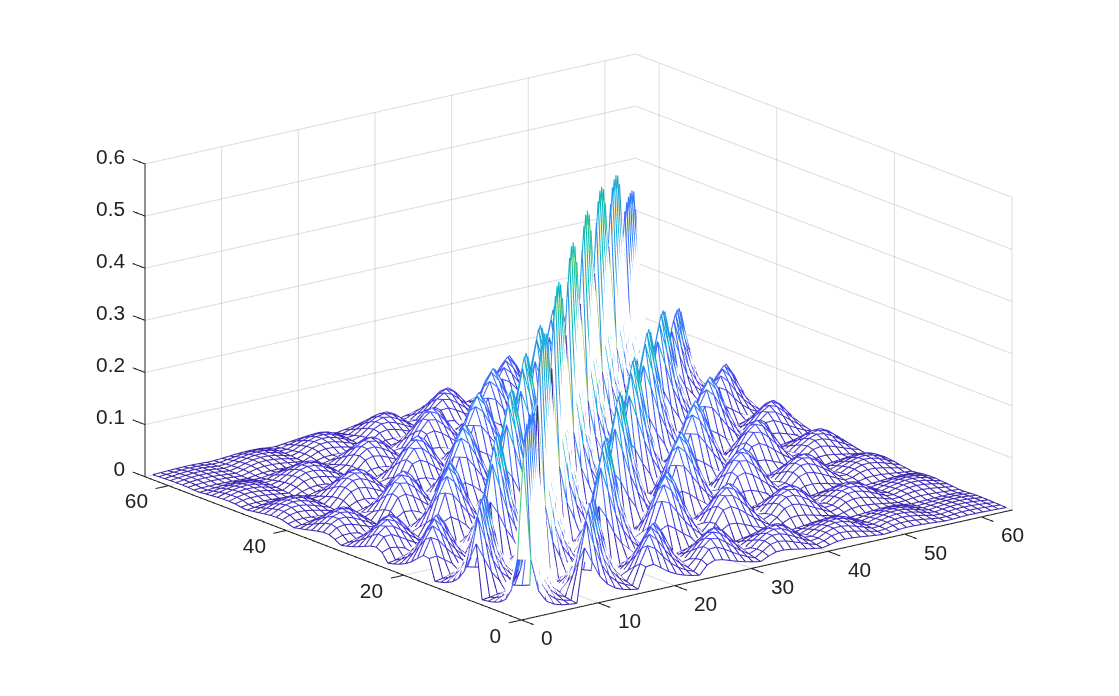}
\caption{Pattern of the
scaled inverse of the 1D Laplace $100\times 100$ matrix in $[0,1]$ (Left)
and 2D Laplace $64\times 64$ matrix in the unit square (Right).\label{fig:poisson_decay}}
\end{figure}

Concerning the Kronecker sum $S$ in (\ref{eqn:kronsum}),
the decaying oscillation observed in practice 
in $|(S^{-1})_{i,j}|$ for
$i,j=1, \ldots, n^2$, see Figure~\ref{fig:poisson_decay}(Right),
strongly depends on, and can be bounded by,
 the ``mesh'' distance between the two indices $i, j$ when each of them is
represented in a natural $n\times n$ grid.  
To grasp this idea, we note that the $t$th column of the inverse, 
$\bu_t=S^{-1}e_t$,  corresponds to the solution of the Lyapunov equation
$$
M {\bU} + {\bU} M^\top = E_t, \qquad \bu_t={\rm vec}({\bU}), \quad E_t=e_i e_j^\top,
$$
where $j=\lfloor (t-1)/n\rfloor +1$, $i=t-n\lfloor (t-1)/n\rfloor $,
$i,j\in \{1, \ldots, n\}$. This connection makes 
 the integral form of the solution ${\bU}$ available, from which 
 the entries of $\bU$ can be bounded.  

For the sake of the presentation in the following we assume that $M$ is
SPD and tridiagonal. The case of $M$ banded can also be treated.

 For $k, t\in \{1, \ldots, n^2\}$,
let
$j=\lfloor (t-1)/n\rfloor+1,\quad i=t-n \lfloor (t-1)/n\rfloor$,
 and 
$m=\lfloor (k-1)/n\rfloor+1, \quad \ell=k-n \lfloor (k-1)/n\rfloor$, so that
$(S^{-1})_{k,t} = 
(S^{-1})_{\ell+n(m-1),t} = 
e_\ell^\top {\bU} e_m,  \quad \ell, m\in \{1, \ldots, n\}$.
By varying $m, \ell \in \{1, \ldots, n\}$ all the elements of the $t$-th
column, $(S^{-1})_{:,t}$ are obtained.
The results in terms of integrals can be manipulated to
provide, for each $t$, more explicit estimates on the
entries of $(S^{-1})_{:,t}$; more precisely, they are expressed in terms of the
`` index distance'' $|\ell - i| + |m-j|$.

\begin{proposition}\cite{CanutoSimonciniVeraniLAA.14}\label{prop:step1}
Let $\lambda_{\min}, \lambda_{\max}$ be the extreme eigenvalues of $M$, and
$S$ be defined in (\ref{eqn:kronsum}).
With the notation above, the following holds

\begin{enumerate}
\item[i)] Let ${\mathfrak n}_2:=|\ell - i| + |m-j|-2>0$. If $\ell\ne i$, $m\ne j$ then  
\begin{equation}\label{aux:1}
|(S^{-1})_{k,t}|
\le
\frac{1}{2\sqrt{2}}
\frac{(\lambda_{\max} - \lambda_{\min})^{{\mathfrak n}_2+2}}{(\lambda_{\max}^2 +\lambda_{\min}^2)^{{\mathfrak n}_2/2}}
\frac {\sqrt{\lambda_{\max}^2+\lambda_{\min}^2}} {(\lambda_{\max}\lambda_{\min})^2}
\frac 1 {\sqrt{{\mathfrak n}_2}} \sqrt{\frac{2{\mathfrak n}_2}{{\mathfrak n}_2+4}}.
\end{equation}

\item[ii)] Let ${\mathfrak n}_1:=|\ell - i| + |m-j|-1>0$. If either $\ell = i$ or $m=j$ and
${\mathfrak n}_1>0$ then
\begin{equation}\label{aux:2}
|(S^{-1})_{k,t}|
\le
\frac{1}{2\sqrt{2}}
\frac{(\lambda_{\max} - \lambda_{\min})^{{\mathfrak n}_1+1}}{(\lambda_{\max}^2 +\lambda_{\min}^2)^{{\mathfrak n}_1/2}}
\frac {\sqrt{\lambda_{\max}^2+\lambda_{\min}^2}} {\lambda_{\max}\lambda_{\min}^2}
\frac 1 {\sqrt{{\mathfrak n}_1}} \sqrt{\frac{2{\mathfrak n}_1}{{\mathfrak n}_1+2}}.
\end{equation}
\end{enumerate}
\end{proposition}

Other qualitative bounds can be found in the same reference.
In these bounds the asymptotic term does not depend on the actual
entries of $S^{-1}$, but only on the position in the underlying grid.
This property reflects similar considerations obtained
for point-wise estimates of the discrete Laplacian.
Indeed, for the discrete Green's function $G_h$ on the discrete $N$-dimensional grid $R_h$,
it was shown in \cite{Bramble.Thomee.69} that there exist constants $h_0$ and $C$ such
that for $h\le h_0$, $x,y\in R_h$,
\begin{eqnarray}\label{eqn:bramble}
G_h(x,y) \le 
\left \{ \begin{array}{ll} 
C \log \frac{C}{|x-y|+h} & {\rm if }\,\, N=2 \\
 \frac{C}{(|x-y|+h)^{N-2}} & {\rm if }\,\, N\ge 3 .
\end{array} \right .
\end{eqnarray}
The intuition that
the familiar form of the solution $\bU$ written in terms of a  spectral decomposition
is related to the associated Green's function for the given problem, can also
be found in \cite{Lynch1964}.
Proposition~\ref{prop:step1} shows that the entries depend on the
inverse square root of the distance, 
whereas in (\ref{eqn:bramble}) an asymptotic
(slower) logarithmic dependence on the 
distance is reported for the two-dimensional case.

The bounds above can be
employed directly whenever the right-hand side matrix 
corresponds to a single-point forcing term. 
Indeed, the solution is obtained as $(S^{-1})_{:,t}$, with $t$ as above.
The same derivation
can be used to derive decay bounds whenever 
the right-hand side is, e.g., diagonal,
or it has a very sparse pattern. 
The previous results can also be generalized to determine decay 
bounds for the
entries of the solution matrix to a Sylvester equation. Decay bounds
have also been derived for non-Hermitian matrices, although 
they lead to less explicit and
intuitive estimates than that in (\ref{eqn:demko}), due
to the presence of field-of-value information; see
\cite{PozzaSimoncini2019} and its references. 

From these quantitative bounds, qualitative estimates
 can also be derived, which can be employed in practice. For instance,
they can guide adaptive refinements in FE methods
\cite{CanutoSimonciniVeraniLAA.14}, inverse-based
preconditioning strategies \cite{Benzi.Golub.99},
 or approximation methods for Sylvester-type equations
 relaying on the sparsity pattern, see section~\ref{sec:sparseetal}.

We also notice that other bounds are available that use different 
distance concepts; for instance,
in \cite[Theorem 3.4]{Benzi2007} the decay pattern of certain matrix functions is
described from a graph theory perspective, 
in terms of distance\footnote{Defined as the
length of the shortest directed path connecting the two nodes.} between nodes of a digraph,
where the nodes are the entry indices in the matrix inverse.

\subsection{Singular value decay}

If the right-hand side in (\ref{eqn:Sylvester}) has low rank, 
the solution matrix
may be viewed as a matrix with displacement rank \cite{KailathApr.1979}.
In this case, and if the coefficient matrices are normal,
 decay properties can be inferred by means of a comprehensive 
theory recently developed in \cite{Beckermann.Townsand.17}.

\begin{theorem}\label{th:decay}
Let $A\in \CC^{m\times m}$,
 $B\in \CC^{n\times n}$ be normal matrices with $m\ge n$, and let
${\cal E}, {\cal F}$ be complex sets such that the spectrum of $A$ (of $B$)
is contained in ${\cal E}$ (in ${\cal F}$). Assume that $\bU$ is the solution
to $A \bU - \bU B = F^{(l)} (F^{(r)})^*$, with $F^{(l)}\in\CC^{m\times \ell}$ and
$F^{(r)} \in\CC^{n\times \ell}$. Then
for $j\ge 1$, 
$$
\sigma_{j+\ell k}(\bU) \le \zeta_k({\cal E}, {\cal F}) \sigma_j(\bU) ,
$$
where $\zeta_k({\cal E}, {\cal F})$ is the Zolotarev number 
$$
\zeta_k({\cal E}, {\cal F}) = \inf_{r\in {\cal R}_{k,k}}
\frac{ \sup_{z\in {\cal E}} |r(z)|}{\inf_{z\in {\cal F}}|r(z)|}.
$$
\end{theorem}

Here ${\cal R}_{k,k}$ is the space of rational functions, defined by
polynomials of degree $k$ in the numerator and denominator.
Note that Zolotarev's number satisfies
$\zeta_k({\cal E}, {\cal F}) \ge \exp(-k/{\rm cap}({\cal E}, {\cal F}))$,
where {\rm cap} is the logarithmic capacity associated with the two sets
\cite{Ransford.11}. We refer to \cite{Beckermann.Townsand.17} for a
rich discussion on upper bounds of $\zeta_k({\cal E}, {\cal F})$ for several
classes of matrices. In particular, their Corollary 3.2 shows that
for ${\rm cap}({\cal E}, {\cal F}) = {\rm cap}([-b,-a],[a,b])$ it holds
that
\begin{equation}\label{eqn:zetak}
\zeta_k \le 4 \rho^{-2k}, \qquad \rho = \exp(\frac{\pi^2}{2\mu(a/b)})>1,
\end{equation}
where $\mu(k) = \frac{\pi}{2} K'(k)/K(k)$ and $K, K'$ are the principal and 
complementary elliptic integrals of modulus $k$. The gives
the simplified but more accessible bound
\begin{equation}\label{eqn:decaynormal}
\zeta_k \le 4 \exp\left ( \frac{\pi^2}{2\log(4b/a)}\right)^{-2k};
\end{equation}
This bound corresponds to the case of the Lyapunov equation
with normal matrix $A$, see earlier derivations in
 \cite{Penzl2000,Sabino.PhD.06}.

The proofs of these results strongly rely on techniques employed
to bound the error $\|\bU -\bU_k \|_2$ where $\bU_k$ is obtained
by Krylov-type approaches, including
ADI, see section~\ref{sec:lowrank}. Indeed, thanks to the
Eckart–Young–Mirsky theorem, for any matrix $\bU_k$ of rank $k$
it holds that
\begin{equation}\label{eqn:EYbound}
\sigma_{k+1} = \min_{{\rm rank}(Y)=k} \|\bU-Y\|_2 \le
\|\bU-\bU_k\|_2.
\end{equation}
Hence, any upper bound can be obtained by first estimating
the error for some selected approximation $\bU_k$.
In particular, for the Lyapunov equation 
the ADI recurrence provides an explicit expression
for the error,  
\begin{equation}\label{eqn:ADIbound}
\bU - \bU_k = \phi_k(A) \bU \phi_k(A)^*,
\end{equation}
where $\phi_k$ is the rational function generated by the recurrence,
see section~\ref{sec:lowrank}. 
Hence, the rich theory involving the Zolotarev 
number—classically used to determine the best rational functions 
in ADI and other rational Krylov methods—can be employed 
to provide the sharpest estimate described above. This connection 
also highlights an important consideration regarding the 
quality of these bounds, which is well known in the 
context of Krylov subspace system solvers: the singular value decay 
does not depend on the values of \(a\) and \(b\) alone, 
but also on the distribution of the eigenvalues within the 
spectral interval. A favorable distribution may lead 
to superlinear convergence of the method, also known as 
spectral adaptation, which is typically observed and analyzed 
in other Krylov subspace and ADI methods ; see, e.g.,  
\cite{Beckermann2001,Beckermann.Gryson.10,Knizhnerman.02}
and references therein. This superlinearity clearly influences the
true singular value decay.
Moreover, if the spectral interval depends on some parameter, such
as the mesh size in the discretization of a given elliptic operator,
then the decay will also reflect such dependence.
We illustrate these facts with two symmetric positive definite
problems and the bound in (\ref{eqn:decaynormal}).

\begin{figure}[htb]
\centering
\includegraphics[width=2.3in,height=2.1in]{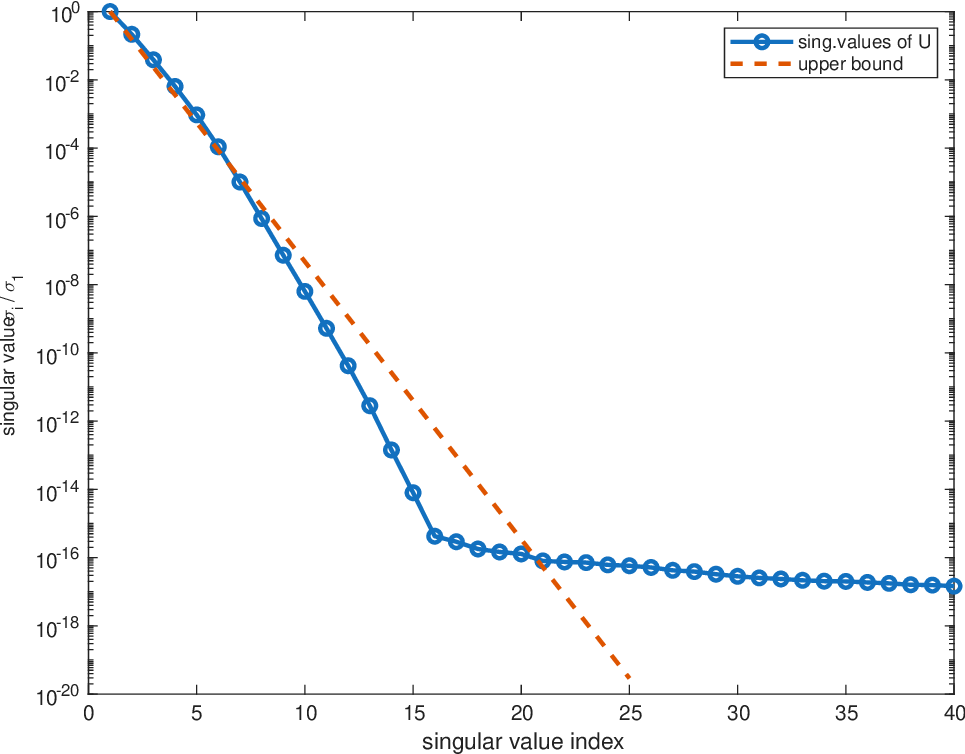}
\includegraphics[width=2.3in,height=2.1in]{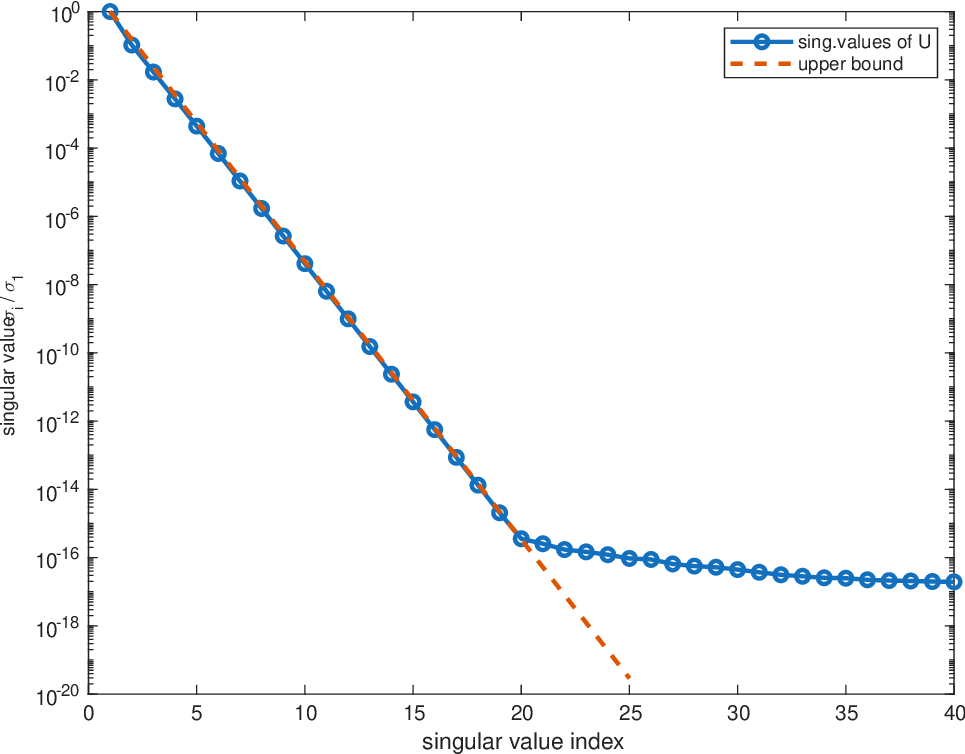}
\caption{Example~\ref{ex:singval_decay1}.
Singular value decay of solution $\bU$ and
$\widetilde \bU$, depending on the eigenvalue distribution.
\label{fig:decay1}}
\end{figure}

\begin{example}\label{ex:singval_decay1}
Consider the discretization of the
Poisson operator on the square $[0,1]^2$ with zero
Dirichlet conditions on the border. For given dimensions $n_x, n_y$,
the eigenvalues of the discretized operator
are $\lambda_{k+(j-1)n} = (2-2 \cos(k\pi/(n_x+1)) + (2-2 \cos(j\pi/(n_y+1))$, for
$k, j =1, \ldots, n$. For a given $n$,
we define the Lyapunov equation $A \bU + \bU A = f f^\top$ with
$$
A = {\rm diag}(\lambda_1, \ldots, \lambda_{n^2}), \quad f = {\bm 1} . 
$$
Figure~\ref{fig:decay1}(left) shows the first few
singular values $\sigma_i / \sigma_1$
of $\bU$ (solid curve), together with the bound in (\ref{eqn:decaynormal})
for $n:=n_x=n_y=10$ (dashed curve). We then set 
$\widetilde A={\rm diag}(\theta_1, \ldots, \theta_{n^2})$, where
$\theta_1$ are uniformly logarithmically distributed values in $[a, b]$.
Figure~\ref{fig:decay1}(right) reports the singular values $\sigma_i / \sigma_1$
of the solution $\widetilde \bU$ of the Lyapunov equation with
coefficient matrix $\widetilde A$, and the same bound.
For the case of the discretized operator,
the singular value decay of $\bU$ is faster 
(superlinear, in logarithmic scale) than
that predicted by the bound, while it overimposes that of the bound for
the synthetic case. Note that in both plots the smallest singular values
remain at the level of the machine precision, whereas in exact arithmetic they would
continue to decrease.
\end{example}

For nonsymmetric matrices, fast singular value decay for 
{Lyapunov} solutions is harder to establish.
Assuming that $A$ has spectrum on the left half complex plane
and is diagonalizable, that is $A=X \Lambda X^{-1}$,
in \cite{Sorensen2002} the following bound was investigated,
$$
\frac{\sigma_{k s + 1} }{\sigma_1} \le \kappa(X)^2 \max_{\lambda_i}
|\phi_k(\lambda)|
$$
where $\kappa(\cdot)$ is the condition number of the argument matrix,
$\phi_k$ is the rational function in (\ref{eqn:ADIbound}) and
$s$ is the rank of the right-hand side of the Lyapunov equation.
The bound can be improved by using recent estimates involving
the field of values, see \cite{BakerEmbreeSabino2015},
where an analysis of the decay associated with the
size of the numerical abscissa is proposed.
Yet another bound, derived in \cite{ASZ.02},
 is obtained using different tools, leading
to the estimate, here for $s=1$,
$$
\frac{\sigma_{k + 1}}{\sigma_1} \le 2 (n-k)^2
\|A\|\, \kappa(X)^2 \delta_{k+1}
$$
where $\delta_{k+1} = -(2\Re\lambda_k)^{-1} \prod_{j=1}^{k-1}
|\lambda_k - \lambda_j|^2/|\lambda_k + {\bar \lambda}_j|^2$.
Despite these efforts, these bounds often fail to 
accurately capture the actual decay; the problem deserves further study.

The bounds above, established for the solution to the Lyapunov
equation, can be generalized to the Sylvester equation by
taking into account corresponding error bounds available for ADI or
other rational Krylov methods, see section~\ref{sec:lowrank}.

Singular value decay can also be established for operator Lyapunov
equations, with bounded operators $\cal L(\bU)=T \bU + \bU T^*$ 
having bounded inverse, and 
finite-rank  right-hand side. 
Under certain conditions on the self-adjoint operator $A$,
in \cite{Grubisic.Kressner.14} an approximability result of the solution
by a low-rank linear operator is established, together with a bound
on the corresponding error.
The result is then generalized to non-self-adjoint
operators with eigenvalues contained in the complex plane strip 
$[-\infty, \delta) \times [-\theta, \theta]$, with $\delta>0$, and
$\theta\ge 0$.
These error bounds provide estimates for the
singular value decay; see also
\cite{OPMEER2010635} for earlier results on the fast decay of
Hankel singular values under certain hypotheses on the considered
operators.

Analyzing the spectral decay of the solution to the 
multiterm problem (\ref{eqn:main}) for \(\ell>2\) is 
significantly more challenging, partly due to the limited 
number of available methods until very recently.
A very valuable estimate has been established in \cite{Benner.Breiten.13}
for a special case of (\ref{eqn:main}), where the operator 
${\cal L}(\bU)=\sum_{i=1}^\ell A_i \bU B_i$ is assumed to consist
of a leading
Sylvester part and a secondary portion characterized by very low-rank 
terms; the right-hand side should also have low rank. 
The error bound reported in Proposition~\ref{prop:BB} can lead
to the desired singular value decay
bound using the general Eckart-Young-Mirsky property
in (\ref{eqn:EYbound}). 
As already mentioned, by using such property
any error bound obtained by any approximate
solution of rank $k$ can be employed to 
estimate the singular value decay. Hence, the problem can be recast
as finding descriptive error bounds for the most effective 
available solution methods, which is an open area of research.


\subsection{Dependence on the meshsize}
We briefly comment on the dependence of the singular 
value decay — and thus of the numerical rank of the solution $\bU$ —on the 
mesh parameter $h$. The bound (\ref{eqn:decaynormal}), which 
leads to the decay estimate in Theorem~\ref{th:decay} for normal 
matrices, directly depends on the condition number $b/a$.
It thus provides an explicit dependence on the mesh parameter 
whenever estimates of the condition number in terms of 
$h$ are known.  For instance, mass matrices
have condition number ${\cal O}(1)$, while
second-order operators scale as ${\cal O}(1/h^2)$.

\begin{figure}[htb]
\centering
\includegraphics[width=2.5in,height=2.3in]{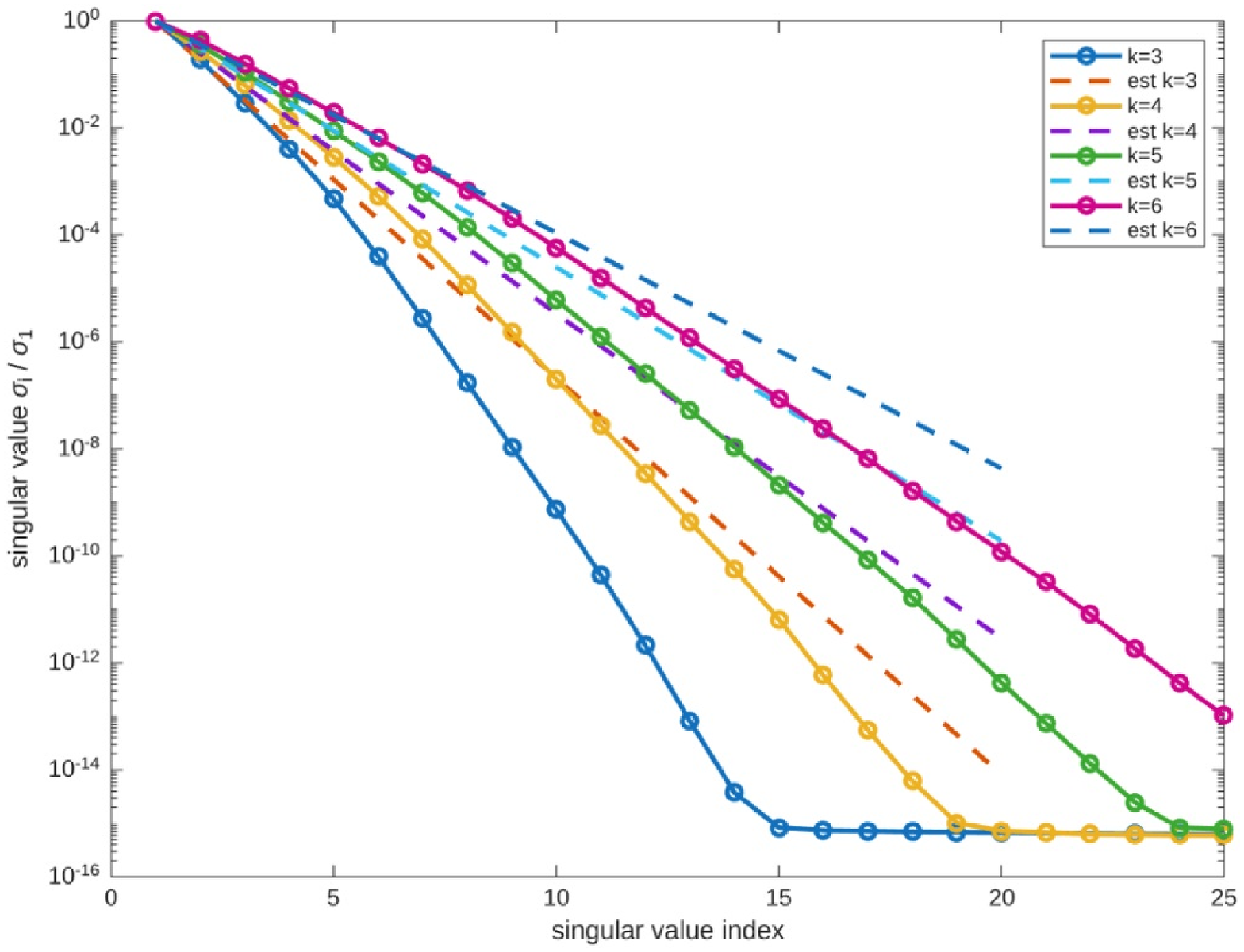}
\caption{Example~\ref{ex:singval_decay_h}.
Singular value decay of solution $\bU$ as the problem dimension
increases.
\label{fig:decay_h}}
\end{figure}

\begin{example}\label{ex:singval_decay_h}
We consider the same class of  problems as in Example~\ref{ex:singval_decay1}.
The matrix corresponds to a finite difference discretization of the
1D Laplacian in the reference interval $[0,1]$, whose 
condition number is ${\cal O}(1/h^2)$. 
 Figure~\ref{fig:decay_h} shows the first few singular values of
the solution $\bU$ as the problem dimension $n_x$ varies,
that is $n_x=2^k$, with $k=2,\ldots, 6$.  The corresponding upper bound is
also reported. The decay steepness depends on $h=1/(n_x+1)$ as
well predicted by the bound in (\ref{eqn:decaynormal}).
\end{example}

\section{Computational methods - Lyapunov and Sylvester equations}\label{sec:Sylv}
The numerical treatment of Sylvester equations, usually stated as
\begin{equation}\label{eqn:SylvAB}
A \bU + \bU B = F
\end{equation}
has classically attracted considerable attention due 
to the wide range of applicability of this
algebraic equation in different settings beyond numerical PDEs, such
as building blocks of eigensolvers, control theory, and, more recently,
image processing and inverse/ill-posed problems.
In the control literature, the closed form of the solution is often of interest;
see section~\ref{sec:dyn}. Suppose the spectra of $A$ and $B$
are separated by a vertical line in the complex plane; then $\bU$ can be
written as
\begin{equation}\label{eqn:integral}
\bU = -\int_0^{\infty} \exp({tA}) F \exp({tB}) dt,
\end{equation}
where $\exp(\cdot)$ denotes the matrix exponential of the given argument; the
separation line can be taken to be the imaginary axis for $A$ stable and $B=A^\top$.
From a computational viewpoint,
the expression in (\ref{eqn:integral}) looks hardly accessible, however it has been
used, for instance, to approximate $\bU$ when $A$ and $B$ have banded structure,
see section~\ref{sec:sparseetal}.

The choice among available numerical solution strategies largely depends
on the size and structural properties of the matrices $A, B$ and $F$.
Spectral decomposition methods are feasible 
for small- to medium-sized matrices, and can
be adopted to simplify at least one side of the algebraic equation.
Most strategies developed in the current literature for large-scale $A$, $B$ 
(of size ${\cal O}(10^p)$ with $p\gg 3$) rely on $F$ being of low rank. 
On the other hand, a banded matrix $F$ can be handled if the large matrices
$A, B$ also possess a banded structure. Without any of these structural
features, the problem of efficiently solving (\ref{eqn:SylvAB}) remains largely open.
In the following sections, we recall some of the most widely used numerical
methods, keeping these problem properties in mind.
%
We shall mainly work with what in the control
literature goes under the name of {\it continuous-time}
Sylvester equations in (\ref{eqn:SylvAB}), in which
$B_1$ and $A_2$ in (\ref{eqn:Sylvester}) are the identity matrices.
As mentioned earlier, the case where either of them is nonsingular without being
the identity could be handled by transforming the general case to
the continuous-time equation
$A_2^{-1}A_1 \bU + \bU B_2 B_1^{-1} = A_2^{-1} F B_1^{-1}$.
Depending on the problem size, more refined strategies can be
considered to avoid the explicit inversions. 
%
In certain applications the following {\it discrete-time}
Sylvester (or Stein) equation can be found
\begin{equation}\label{eqn:discrete-time}
\bU + A \bU B = F.
\end{equation}
Although for nonsingular $A$ this equation can be easily brought to the
continuous-time form, it may be more efficient to implement methods that
directly deal with (\ref{eqn:discrete-time}).
The form and solution strategies associated with (\ref{eqn:discrete-time}) have 
also been applied to (\ref{eqn:main}) whenever one or more terms 
in $\bU$ can be decoupled from their coefficients, see section~\ref{sec:fixed-point}.

\subsection{Small dimensions}\label{sec:small}
Consider equation (\ref{eqn:SylvAB}) with $A, B$ having small or moderate size.
Depending on the available computational environment, 
``moderate'' may be up to ${\cal O}(10^3)$.
The state-of-the-art method for computing $\bU$ under these assumptions was 
first introduced in \cite{Bartels.Stewart.72} and has since been extended 
through several variants.
The method relies on the Schur decomposition of the given matrices, yielding
a robust and efficient performance for dense matrices.
The procedure first determines the Schur forms of the coefficient
matrices, $A=QRQ^*$ and $B=VSV^*$, with $R$ and $S$ upper triangular. 
Substitution  into the equation yields
$$
QRQ^* \bU + \bU VSV^* = F.
$$
By  multiplying from the left by $Q^*$ and
from the right by $V$ (both being unitary), one gets
$$
R \bY + \bY S = Q^* F V.
$$
The entries of each column of $\bY$, starting from the first column,
can then be computed sequentially by exploiting the triangular structure
of $R$ and $S$. The solution $\bU$ is finally recovered as
$\bU=Q\bY V^*$. The overall computational cost is ${\cal O}(n_A^3+n_B^3)$ instead of
${\cal O}(n_A^3n_B^3)$ for the Kronecker form, and,
thanks to the backward stability of the Schur decomposition, see
e.g.,  \cite[section 7.5.6]{Golub.VLoan.13},
the Frobenius norm of the residual can be bounded by a modest
multiple of the roundoff unit. On the
other hand, the method is not backward stable \cite[sections 15.1-2]{high:ASNA}.
For real matrices, it may be convenient to avoid complex arithmetic
and instead rely on the real Schur decomposition of $A$ and $B$, which gives
rise to quasi-triangular matrices $R$ and $S$, with $1\times 1$ or
$2\times 2$ diagonal blocks. Algorithm~\ref{alg:BS} summarizes all
steps required to obtain $\bU$. 

In case $A$ and $B$ are real symmetric, the Schur decomposition of these
two matrices conveniently becomes the corresponding spectral decomposition.
In this case, $R$ and $S$ become diagonal, so that the entries of
the solution $\bY$ can be obtained explictly as
$$
\bY_{i,j} = \frac{( Q^* F V)_{i,j}}{R_{i,i}+S_{j,j}},
$$
thus significantly simplifying the second step of Algorithm~\ref{alg:BS}.

Enhancements over the Bartels-Stewart approach
include  the factorization into 
Hessenberg form instead of a triangular one, and directly computing
the Cholesky {\it factor}
of the symmetric non-negative solution $\bU$ to the Lyapunov equation, 
in the case when $A$ is stable and $F$ is non-negative definite
\cite{Gardiner:1992:SSM,Hammarling1982,Kaagstrom1996}. Codes can be found
in LAPACK\footnote{Available at {\tt https://netlib.org/}} and in computational 
environments such as Matlab and Python.

\begin{algorithm}
Given $A, B, F$ solve $A\bU + \bU B = F$.

\begin{description}
\item[\hskip 0.2in -] Compute Schur decompositions: $A=QRQ^*$, $B=VSV^*$
\item[\hskip 0.2in -] Solve $R \bY + \bY S = Q^* F V$ by back substitution
\item[\hskip 0.2in -] Compute $\bU=Q\bY V^*$
\end{description}
\caption{Bartels-Stewart  \label{alg:BS}}
\end{algorithm}
Although the Bartels-Stewart method and its variants are by far
the most widely used approaches for small-scale problems, other strategies
can be considered. The similarity result associated with (\ref{eqn:Roth}) 
provides what is called the {\it Invariant subspace method} for the Sylvester
equation in (\ref{eqn:SylvAB}).
More precisely, assume that there exists $V=[V_1;V_2]$ and $R$ such that
$$
{\cal M} V = V R \qquad \Leftrightarrow \qquad
\begin{bmatrix} A & -F \\ 0 & B \end{bmatrix}
\begin{bmatrix} V_1 \\ V_2 \end{bmatrix} =
\begin{bmatrix} V_1 \\ V_2 \end{bmatrix} R ,
$$
where range($V$) is the eigenspace of ${\cal M}$ corresponding to the eigenvalues of $-B$.
Then the solution to the Sylvester equation is given by $\bU = V_1 V_2^{-1}$, see, 
e.g., \cite[section~6.1.5]{Antoulas.05}.
Other methods, such as the one based on the matrix sign function,
 will be discussed in the large-scale case.

\subsection{Small-large problem dimensions}\label{sec:largesmall_Sylv}
If either $A$ or $B$ has small dimensions, it may be convenient to
proceed in a slightly different way to 
solve (\ref{eqn:SylvAB}), so that only the spectral decomposition
of the small matrix is performed.
This situation occurs, for instance, when the Sylvester equation
originates from a space-time discretization. In this case, $B$ may 
correspond to a (one-dimensional) time discretization, whereas $A$ encodes
the discretization of a two- or three-dimensional differential operator;
see some examples in section~\ref{sec:spacetime}. 

Assume that $B$ is a small $n_B\times n_B$ diagonalizable matrix, 
with dimensions significantly smaller than
those of $A$, and let $B= X \Lambda X^{-1}$ be its eigendecomposition,
with $\Lambda = {\rm diag}(\lambda_1, \ldots, \lambda_{n_B})$.
Then substituting, (\ref{eqn:SylvAB}) becomes
$A \bU + \bU X \Lambda X^{-1} = F$, and after right multiplication by $X$,
we obtain
$$
A \widetilde \bU  + \widetilde \bU \Lambda = F X, \qquad \widetilde \bU = \bU X. 
$$
Let $F X = [\tilde f_1, \ldots, \tilde f_{n_B}]$. Equating the matrix
relation column-wise, the ${n_B}$ independent
shifted linear systems $(A + \lambda_i I) \widetilde \bu_i  = \tilde f_i$, $i=1, \ldots, {n_B}$,
are obtained, which can be solved independently for all $i$s.
Each $i$th column of $\bU = [\bu_1, \ldots, \bu_{n_B}]$
can then be recovered as $\bu_i = \widetilde \bu_i X^{-1}$.
This procedure is particularly appealing whenever the independent
shifted systems can be solved efficiently and
simultaneously in a high-performance computing environment. In this setting,
${n_B}$ can exceed a few tens while the procedure remains
advantageous.
Any sparsity in the large matrix $A$ can be exploited, using
either direct or iterative solvers. In particular, if Krylov subspace-based
iterative methods are used, the shifted systems can be solved simultaneously
thanks to the shift-invariance property of Krylov 
subspaces. 

The numerical accuracy of the entire procedure strongly depends on the 
conditioning of the eigendecomposition of $B$. An ill-conditioned
eigenvector matrix $X$ may lead to inaccurate computations
both with the right-hand side of the
shifted linear systems, and, later, with the
recovery of the $\bu_i$, $i=1, \ldots, n_B$.
See, for instance, \cite{doi:10.1137/17M1148347} for an analysis of
the ill-conditioning in the ParaDiag context.
The procedure is completely
safe if $B$ is real symmetric (or complex Hermitian), since
in this case $X$ is orthogonal/unitary and thus optimally conditioned.

Within the same framework, a more stable procedure for nonsymmetric $B$
uses the Schur decomposition for $B$, $B=V S V^*$. 
However, the $n_B$ systems are no longer independent; using the same
notation as before, for $i=1, \ldots, n_B$, 
these systems need to be solved sequentially as
$$
(A + S_{ii} I) \widetilde \bu_i = \tilde f_i - [\widetilde \bu_1, \ldots,
\widetilde \bu_{i-1}] S_{1:i-1,i} ,
$$
with $\widetilde \bU = \bU V$.
To bypass instabilities arising from the non-normality of $B$ one can try to exploit
its structure. For instance, assume that $B$ can be written as
the sum of two matrices, where the first admits
a stable eigendecomposition, and the second has low rank.
Let $B = B_0 + E$ denote this splitting. Then (\ref{eqn:SylvAB}) can be 
rewritten as
$$
A \bU + \bU B_0 + \bU E = F.
$$
The left-hand side operator consists of a Sylvester operator with coefficient
matrices $A$ and $B_0$, and of a low-rank term with coefficient matrix $E$. 
Hence, methods such as those described in 
section~\ref{sec:fixed-point} can be employed,
which use the Sherman-Morrison-Woodbury formula to explicitly deal with 
the term $\bU E$;
see section~\ref{sec:fixed-point} for details on this formula.
We refer to \cite{Gander.Palitta.24} for one such specific implementation
in the context of ParaDiag discretizations.

\subsection{Large dimensions}\label{sec:largedim}
Problems where both dimensions $n_A$ and $n_B$ are large require careful
algorithmic design.
Even though the coefficient matrices and the right-hand side
may be sparse, the solution matrix $\bU$ is dense in general.
In this setting, the properties of the matrices $A$, $B$, and $F$
play a fundamental role in obtaining an accurate approximation of $\bU$.
The structural properties of the solution discussed in Section~\ref{sec:decay}, such
as entrywise decay and low numerical rank,
can be exploited to devise effective methods that also allow the
approximate solution to be stored in a memory-efficient manner.
To this end, one typically constructs a sequence of approximations $\{\bU_k\}_{k\ge 0}$ that
converges to the exact solution as $k \to \infty$.
In the following, we present various classes of strategies
aimed at addressing different computational and structural challenges. 
Our algorithmic derivations
focus on the standard Sylvester equation (\ref{eqn:Sylvester1}),
whereas the more general form of Sylvester equation (\ref{eqn:Sylvester}) will be treated
explicitly whenever special care is required.

\subsubsection{Large-scale Kronecker formulation}\label{sec:Kron}
Problem (\ref{eqn:Sylvester}) can be transformed into the (vector)
linear system (\ref{eqn:Ax=b}) via the Kronecker product.
Then, any standard linear system solver can be employed for its solution;
Typically, Krylov subspace methods are used,
see, e.g., \cite{Simoncini2007}. 
If the columns of ${\mathbb V}_k\in\RR^{n^2\times k}$ span the considered 
Krylov space, then
$\bu^{(k)} = {\mathbb V}_k y^{(k)}$ for some $y^{(k)}$ to be determined.
The structure should be exploited to make the computation more
affordable. In 
particular, the matrix-vector operation
$v \mapsto w={\cal A} v = (I\otimes A)v + (B^\top\otimes I) v$
can be replaced with
$V \mapsto W=AV + VB$ where $v=\vect(V)$ and $w=\vect(W)$, so that the
(possibly dense!) coefficient matrix $\cal A$ is never formed.

Similarly, the preconditioner can be constructed to take into
account the matrix structure. For instance, the preconditioning
operation $w = {\cal P}^{-1} v$ could involve 
${\cal P}: W \mapsto \tilde A W + W \tilde B$ where $\tilde A$ and
$\tilde B$ are approximations to the original operator, and ${\cal P}^{-1}$
is cheap to apply. 
%
This structured approach to constructing a preconditioner is not new to the
PDE community. Indeed, since $A$ and $B$ stem from the discretization of
differential operators, $\tilde{A}$ and $\tilde{B}$ are often defined
as the discretizations of corresponding approximate differential operators;
see Section~\ref{sec:solvers_as_prec} for further details. 

A major drawback of the Kronecker formulation
is that all involved vectors have
length $n_A n_B$, leading to memory requirements that may become prohibitively
high. Typical
Krylov subspace-based iterative solvers for linear systems require a number
of work vectors, in addition to the approximate solution, ranging
from $3$ vectors for preconditioned CG (when $\mathcal{A}$ is symmetric
positive definite) to $m+1$ vectors for GMRES($m$), where $m$ is the
restart parameter.
Hence, the Kronecker formulation
quickly becomes infeasible for sufficiently fine discretizations.

The Kronecker formulation may still be appealing if one can split the
Sylvester operator so that linear solves with its constituent parts become 
more affordable; this approach is adopted, for instance, in Hermitian and 
skew-Hermitian splitting (HSS) methods, as discussed in~\cite{ZZBai.11}.

\subsubsection{Low-rank methods}\label{sec:lowrank}
A large portion of the current literature on computational methods 
focuses on the case where \(F\) has low rank or can be well 
approximated by a low-rank matrix. Under this assumption, 
\(F\) can be expressed as
 \(F^{(l)}(F^{(r)})^{\top }\), where 
\(F^{(l)}\) and \(F^{(r)}\) are tall matrices with full column rank
$p\ll \min\{n_A, n_B\}$. 
While this requirement may appear overly restrictive, 
the computational advantages are substantial whenever \(F\) admits 
such an approximation—for instance, when it arises directly at the 
continuous level through separable functions. Indeed, in this setting, 
the results in Section~\ref{sec:decay} ensure that the solution 
$\bU$ can also be accurately approximated in low-rank form as
$\bU \approx \bU^{(l)} (\bU^{(r)})^\top$, with a rank depending on the prescribed accuracy. 
This key property allows the two factors to be stored independently without 
ever explicitly forming their product. The resulting memory savings make it 
possible to tackle very large-scale problems, such 
as those arising from fine mesh discretizations.

Under the low-rank approximability $\bU \approx \bU^{(l)} (\bU^{(r)})^\top$,
 it is thus natural to seek a sequence of approximations
$$
\{\bU_k\}_{k\ge 0}
$$
where each iterate is maintained in factored form as
$\bU_k=\bU_k^{(l)}(\bU_k^{(r)})^\top$  of rank $r_k$.
These methods aim to update the low-rank factors
$\bU_k^{(l)}, \bU_k^{(r)}$ and their rank $r_k$ directly.
Specific entries or portions of $\bU_k$ can then be accessed via 
matrix-vector products.
For instance, the $j$th column of $\bU_k$  can be extracted as
$\bU_k e_j = \bU_k^{(l)}(\bU_k^{(r)})^\top e_j)$ where the parentheses
indicate the order of evaluation.

\vskip 0.1in
{\sc Fixed-point iterations.}
A simple approach is a fixed-point \(\textit{matrix}\) iteration, which 
also serves as a theoretical tool to establish convergence results 
for other methods. 
Starting from an initial guess $\bU_0$, a contraction function
\(\Phi \) is defined to generate the recurrence
$$
\bU_{k+1} = \Phi(\bU_{k}), \quad k \ge 0.
$$
Maintaining a low-rank representation of each 
iterate keeps the scheme memory-efficient. 
An appropriate choice of \(\Phi \) yields a 
practical solver, as exemplified by the ADI method discussed below.
In fact, the  Stein equation in (\ref{eqn:discrete-time})
naturally leads to fixed-point strategies 
\cite{BQQ.99,Zhou.Lam.Duan.09,Jbilou.Messaoudi.11}.
This framework is most commonly used to compute approximate
solutions to linear multiterm and nonlinear (e.g., Riccati) matrix equations.

\vskip 0.1in
{\sc ADI iteration.}
Since the Lyapunov equation serves as a model problem for the 
splitting methods described in Section~\ref{sec:FD}, the 
ADI iteration has long been the corresponding state-of-the-art approach, 
backed by an elegant theoretical framework that guarantees 
its effectiveness under reasonable assumptions on the data.

Since its first appearance, a significant number of computational 
improvements have been proposed, evolved in what is nowadays called
the ADI iteration for Sylvester equations.
Wachspress extended the two-step iteration by introducing 
different sets of parameters, 
$\{\tp_j\}_{j=1,\ldots, J}, \{\tq_j\}_{j=1,\ldots, J}$
for the first and second equations, yielding
\begin{eqnarray}\label{eqn:Smith}
(A+ \tp_j I) \bU_{j-1/2} &=& - \bU_{j-1}(B-\tp_j I) + F \\
(B+ \tq_j I) \bU_{j} &=& - \bU_{j-1/2}(A-\tq_j I) + F .
\end{eqnarray}
For symmetric matrices $A$ and $B$ with spectral intervals 
$[\alpha_A, \beta_A]$ and $[\alpha_B, \beta_B]$ satisfying 
$\alpha_A+\alpha_B>0$, the optimal parameters can be 
obtained by solving the so-called ADI minimax problem:
$$
\min_{\tq_j, \tp_j} \max_{\genfrac{}{}{0pt}{}{s\in [\alpha_A, \beta_A]}{t \in [\alpha_B, \beta_B]}}
\left |\prod_{j=1}^J \frac{ (\tq_j - s)(\tp_j - t)}{(\tp_j + s)(\tq_j + t)}\right|.
$$
In the Lyapunov case ($B=A^\top$), the minimax problem reads
$$
\min_{\tq_j} \max_{s\in [\alpha_A, \beta_A]}
\left | \prod_{j=1}^J \frac{ \tq_j - s}{\tq_j + t}\right | .
$$
Several connections to the literature regarding these early 
developments can be found in~\cite{Ellner1986}, where the optimal
parameters for the Lyapunov equation are also recalled from 
\cite{Wachspress1966}; they are given by
\begin{equation}\label{eqn:shifts}
\tq_j = {\rm dn}\left [ \frac{ (2 j -1) K}{2J}, k\right ], \quad j=1, \ldots, J,
\end{equation}
where ${\rm dn}[Ky,k]$ is the dn elliptic function with argument $Ky$, where
$K$ is the complete elliptic integral of the first kind of modulus $k$, and $y \in [0,1]$.

To make the iteration appealing for large-scale problems, several adjustments have
been proposed throughout the years.
Except in special cases where full spectral information is available, 
the ideal shifts $\{\tq_j\}$ are difficult to compute. Approximating these shifts 
to achieve near-optimal convergence rates has been the subject of ongoing research 
for a long time. Since this challenge is shared by rational Krylov subspace methods, 
we postpone this discussion to the next paragraph.

A factorized formulation of ADI for the Lyapunov equation
was first proposed in \cite{Li2002}, making
the algorithm much more suitable for the large-scale setting.
The resulting algorithm is called Cholesky factor - Alternating 
direction implicit (CF-ADI) method.  
The factored recurrence can also be extended to the Sylvester equation, by
expressing the approximate solution as
 $\bU_k^{(l)}D_k (\bU_k^{(r)})^\top$, from which the
left and right iterations naturally follow,
see, e.g., \cite{ADI_Sylv2009}. More precisely, setting
$\bU_1^{(l)} = (A-{\tq}_1 I)^{-1} F^{(l)}$,
and $\bU_1^{(r)} = (B^*-{\tp}_1 I)^{-1} F^{(r)}$, 
the factors are updated as\footnote{The Matlab/Octave toolbox M.E.S.S. 
(Matrix Equation Sparse Solver) contains
several algorithms 
related to ADI and projection methods: {\tt https://www.mpi-magdeburg.mpg.de/projects/mess}. A
version in C and bindings with python are also available, }

\begin{eqnarray}
\bU_{k+1}^{(l)} &=&
\bU_{k}^{(l)} + ({\tq}_{k+1} -{\tp}_k ) (A-\bar {\tq}_{k+1} I)^{-1} \bU_{k}^{(l)}\\
\bU_{k+1}^{(r)} &=&
\bU_{k}^{(r)} + (\bar{\tp}_{k+1} -\bar{\tq}_k ) (B^*-\bar {\tp}_{k+1} I)^{-1} \bU_{k}^{(r)}.
\end{eqnarray}
and $D_k = {\rm diag}( ({\tq}_{1} -{\tp}_1 ) I, \ldots, ({\tq}_{k} -{\tp}_k )I)$,
for $k\ge 1$.
In the same reference, various generalizations are discussed.

\vskip 0.1in
{\sc Projection methods.}
Approximation strategies based on projection are the natural 
algebraic counterpart of continuous and discrete Ritz methods for
elliptic problems. With the proper choice of projection space, these
are among the most effective solvers for Sylvester equations.

Given two approximation spaces ${\cal K}_m^{(l)}$ and ${\cal K}_m^{(r)}$ 
we seek $Y_m$ such
that $\bU \approx \bU_m = V_m^{(l)} Y_m (V_m^{(r)})^\top$, where the 
columns of $V_m^{(*)}$ form a basis for ${\cal K}_m^{(*)}$, with $*=l, r$. 
Observe that this expression inherently provides a low-rank representation.
In vector terms,
$$
\vect(\bU_m) = (V_m^{(r)}\otimes V_m^{(l)}) \vect(Y_m).
$$
Here $m$ is related to the dimension of the spaces, but not necessarily equal
to it, see below.
This expression for the approximate solution
should be compared with the approximation obtained
by the Kronecker formulation $\bu^{(m)}={\mathbb V}_k y^{(m)}$ in
section~\ref{sec:Kron}. In particular, the approximation space 
$V_m^{(r)}\otimes V_m^{(l)}$ takes into account the tensorial structure of the problem,
readily suggesting lower computational costs and memory allocations.

To determine $Y_m$, a Galerkin or Petrov-Galerkin can be considered.
More precisely, letting $R_m = F^{(l)} (F^{(r)})^\top - (A \bU_m + \bU_m B)$,
a particularly common strategy is to impose the condition 
\begin{equation}\label{eqn:galerkin}
(V_m^{(l)})^\top R_m V_m^{(r)} = 0,
\end{equation}
which corresponds to the standard (vector) Galerkin condition
$$
(V_m^{(r)}\otimes V_m^{(l)})^\top \vect(R_m) = 0.
$$
Inserting the residual in (\ref{eqn:galerkin}) and
assuming next that the two $V_m$s have been chosen to have orthonormal columns,
 we obtain the following {\it reduced} Sylvester equation
$$
A_m Y_m + Y_m B_m = C_{1,m} C_{2,m}^\top,
$$
to be solved for $Y_m$, 
with $A_m := (V_m^{(l)})^\top A (V_m^{(l)})$, 
 $B_m := (V_m^{(r)})^\top B (V_m^{(r)})$, $C_{1,m}=(V_m^{(l)})^\top F^{(l)}$
and $C_{2,m}=(V_m^{(r)})^\top F^{(r)}$.
When the reduced problem dimensions are sufficiently small, the 
methods in Section~\ref{sec:small} can be used to determine $Y_m$.
Moreover, $Y_m$  may itself have low rank, which yields an even 
lower-rank representation of $\bU_m$. In addition, since
$Y_m$ is the solution to a Sylvester equation, it may exhibit 
sparsity and singular value decay patterns.

Assume that the basis $V_m^{(l)}$ satisfies the following {\it Krylov} decomposition,
$$
A V_m^{(l)} = V_m^{(l)} A_m + w_m^{(l)} (d_m^{(r)})^\top,
$$
with $[V_m^{(l)}, w_m^{(l)}]$ linearly independent and $F^{(l)}=V_m^{(l)} C_{1,m}$; 
assume a simmilar relation holds for $V_m^{(r)}$.
Then the quality of the approximation
can be cheaply monitored by computing the residual norm without explicitly
accessing the residual matrix. Indeed, 
\begin{eqnarray*}
R_m &:=&
F^{(l)} (F^{(r)})^\top- (A \bU_m + \bU_m B ) \\
&=& 
[V_m^{(l)}, w_m^{(l)}] 
\begin{bmatrix}
A_m Y_m + Y_m B_m - C_{1,m} C_{2,m}^\top & Y_m (d_m^{(r)})^\top \\
(d_m^{(l)})^\top Y_m & 0 
\end{bmatrix}
\begin{bmatrix}
(V_m^{(r)})^\top \\
(w_m^{(r)})^\top
\end{bmatrix} \\
&=& 
[V_m^{(l)}, w_m^{(l)}] 
\begin{bmatrix}
0 & Y_m d_m^{(r)} \\
(d_m^{(l)})^\top Y_m & 0 
\end{bmatrix}
[V_m^{(r)}, w_m^{(r)}]^\top  \\
&=:& 
[V_m^{(l)}, w_m^{(l)}] 
M_m 
[V_m^{(r)}, w_m^{(r)}]^\top ,
\end{eqnarray*}
where in the second equality the Krylov decomposition has been applied to
$A \bU_m = A V_m^{(l)} Y_m (V_m^{(r)})^\top$, and analogously for $B$.
With this low-rank formulation, the Frobenious norm of $R_m$ can be computed using
the cyclic properties of the trace. In case
the two matrices $[V_m^{(l)}, w_m^{(l)}]$, $[V_m^{(r)}, w_m^{(r)}]$
  have orthonormal columns, then $\|R_m\|_* = \|M_m\|_*$, with $*=2, F$,
 where the norm of $M_m$ is cheap to compute, in both cases.
In the case the residual norm is not sufficiently small, the space can be
{\em expanded} and the projection updated. The fact that the space keeps growing,
that is ${\cal K}_m \subseteq {\cal K}_{m+1}$, is fundamental to ensure low computational
costs and convergence guarantees.

Projection methods represent a very general methodology, and their success depends on the
quality of the approximation space.  Common choices are polynomial and rational Krylov 
subspaces:

\begin{itemize}
\item Polynomial Krylov space: 
$$
{\cal K}_m(A, F^{(l)})= {\rm range}([F^{(l)}, AF^{(l)}, \ldots, A^{m-1}F^{(l)}]);
$$
\item Rational Krylov space: 
$$
{\cal R \cal K}_m(A, F^{(l)}, {\bm \sigma})=
{\rm range}([F^{(l)}, (A+\sigma_1 I)^{-1}F^{(l)}, \ldots, \prod_{i=1}^{m-1}(A+\sigma_i I)^{-1}F^{(l)}]);
$$
\item Extended Krylov space: 
$$
{\cal E\cal K}_m(A, F^{(l)})=
{\rm range}([F^{(l)}, AF^{(l)}, \ldots, A^{m-1}F^{(l)}, A^{-1}F^{(l)}, \ldots,  A^{-m}F^{(l)}]).
$$
\end{itemize}
For $F^{(l)} \in\RR^{n\times p}$, the dimension of each of the first two spaces 
is at most $mp$, while that of the Extended Krylov space is at most $2mp$.
The spaces could be smaller in case redundant vectors occur. A typical example is the
case when $F^{(l)}=[f, Af]$, so that range$([F^{(l)}, AF^{(l)}])$ will have dimension 3 instead of 4.

Polynomial spaces are cheap to generate, especially whenever the coefficient matrix $A$
is sparse, and they are well-known as workhorses of iterative methods for linear systems. 
The idea of using standard Krylov subspaces for Lyapunov-type equation goes back
to the work in \cite{Saad1990a}, and includes a rich literature stretched through the
years, see
\cite{JaimoukhaKasenally1994,Bouhamidietal.11,Agouiletal.14,Bouhamidi.Jbilou.08,%
Jbilou.06,Jbilou2006,Guennounietal.02,Lin.Simoncini.13a}.
On the other hand, large dimensions may be needed to ensure sufficiently accurate 
solutions. 
To overcome this shortcoming, preconditioning is typically employed 
in the linear system setting. In the context of matrix equations, 
however, standard preconditioning cannot be directly applied, as left or 
right multiplication would irreversibly alter the problem by introducing a
nonsymmetric dependence.
Rational Krylov methods completely bypass this problem by generating a richer 
subspace, at the cost of solving a sequence of linear systems with different shifts. 
As long as these solves remain affordable, this choice of subspace yields the most 
effective strategy for projection methods. 
The occurring systems can be solved using either direct or iterative methods, 
provided proper precautions are taken\footnote{Adaptive versions of the
Rational Krylov subspace method for the Lyapunov and Sylvester
equations are available at
{\tt http://www.dm.unibo.it/\,\,\mbox{$\tilde{ }$}\,simoncin/software.html}.}  
\cite{Druskin.Simoncini.11}. 
We observe that if the problem (\ref{eqn:Sylvester}) is
solved, then  the operation $(A_2^{-1} A_1+\sigma I)^{-1} F$ corresponds 
to $(A_1 + \sigma A_2)^{-1} A_2 F$, which does not require the access to
$A_2^{-1} A_1$; if $A_2$ is SPD, a symmetrized version can also be implemented.

The Extended Krylov subspace \cite{Druskin.Knizhnerman.98,Simoncini2007b}
is a special case of a rational Krylov subspace 
in which the shifts \(\sigma _{i}\) are fixed to zero and \(\infty \). This 
choice allows one to always solve systems with the same matrix; therefore, 
the computational cost can be better controlled, for instance by computing a 
factorization of the matrix once and for all prior to constructing the subspace. 
Since Extended Krylov methods may require larger subspaces than general rational 
Krylov methods, their overall effectiveness strongly depends on the 
computational cost of the linear solves and on the spectral properties of 
the coefficient matrices\footnote{KPIK, an Extended Krylov subspace solver for
Lyapunov equations is 
available at: {\tt http://www.dm.unibo.it/\,\,\mbox{$\tilde{ }$}\,simoncin/software.html}},
see section~\ref{sec:conv}.

It is important to note that when dealing with the 
Sylvester equation, different types of subspaces may be 
used for the left and right approximations, taking into account, 
for instance, the cost of solving linear systems with the 
coefficient matrices \(A\) and \(B\), respectively. 
Therefore, a standard Krylov subspace could be appropriate for 
the matrix \(A\) stemming from the discretization of 
a 3D problem, whereas a rational Krylov subspace could 
be adopted for the possibly smaller or sparser 
matrix \(B\) arising from time discretization.

The shift selection in the rational spaces has been analyzed in detail. Though
the optimal choice for the simplest case of the Lyapunov problem with $A$ symmetric is given
by (\ref{eqn:shifts}), this computation is complex and hard to generalize. First, the spectral
interval may be difficult to assess, although an accurate computation is usually unnecessary.
Most importantly, in a projection-based approach
the number of shifts is not known before-hand, and its ideal distribution 
also depends on the right-hand side factor $F^{(l)}$. Therefore, approximations
have been investigated.
Early approaches use ideas from ADI iterations, by computing a-priori sets of quasi-optimal shifts,
applied cyclically to expand the space
\cite{MR1742324}. 
More recently, dynamically computing quasi-optimal shifts via a greedy strategy 
has demonstrated significant advantages, most notably that 
no a-priori knowledge of the \emph{number} of shifts is 
required \cite{DKZ09,Druskin.Simoncini.11}; the procedure
has been further explored in different directions.
Indeed, a rich literature on shift selection can be found in the use of rational Krylov subspaces
for the evaluation of functions of matrices applied to a vector, see, e.g.,
\cite{Guettel.Knizhnerman.11,Guettel.survey.13}; see also section~\ref{sec:recent}.

It is good to keep in mind that if Ritz values-based shifts 
are used\footnote{These shifts correspond to the Ritz values of the projected
coefficient matrices in the generated rational Krylov subspaces.}, 
ADI and the Galerkin projection onto
rational Krylov spaces are equivalent in solving the Sylvester or Lyapunov
equation \cite{Beckermann.11,Flagg.Gugercin.13,Druskin.Simoncini.11}. 
The following bound shows that even with
optimal shifts, ADI cannot give significantly smaller residual norms than
the Galerkin approach.

\begin{proposition} {\rm \cite[Cor.2.2]{Beckermann.11}}
Consider the problem $A \bU + \bU B = F$. Assume that the intersection
between the field of values of
$A$ and $B$, $W(A), W(B)$ resp., is empty, and define
$\gamma_0 = 2\, {\rm diag}(W(A),W(B))/{\rm dist}(W(A),W(B))$. Let
$\bU_{rat}$ ($\bU_{adi}$) be the approximate solution obtained after $k$ iterations
of the Galerkin method using rational Krylov subspaces (of ADI). Then  it holds
$$
\|A \bU_{rat} + \bU_{rat} B - F\|_F \le \gamma 
\|A \bU_{adi} + \bU_{adi} B - F\|_F 
$$
with a constant $\gamma\le 3 + 2 \gamma_0$ that is independent of the shifts used in
the generated rational approximation spaces.
\end{proposition}

The number of adaptive strategies used
for shifts selections is expanded by refining the expression of the
residual matrix in factored form \cite{Casulli.Robol.24},
or by exploiting the connection with the solution of systems of linear ODEs
and Alternating Least Squares (ALS) \cite{Kolesnikov.Oseledets.15}.

The main approach followed in the literature for the Lyapunov equation
is based on the (Galerkin) condition 
(\ref{eqn:galerkin}) for the residual with respect to the approximation space
$\cal K$. A Petrov-Galerkin condition with test space $A{\cal K}$ leads
to the minimization of the matrix residual in the Frobenius norm. 
As opposed to the vector case, solving this matrix least square problem 
at each iteration may become expensive, and different strategies have
been explored \cite{Hu.Reichel.92,Lin.Simoncini.13a,Agouiletal.14},
however these costs remain very high, and the gain with respect to the
Galerkin-based approach thinner. A similar discussion holds for the
Sylvester equation.

Another sensitive issue is the rank $p$ of the right-hand side $F$. If $p$ is larger than
a few tens, then the cost per iteration of Krylov-based iterations may become significant,
due to the orthogonalization process, and in the case of rational and extended spaces, 
also due to the number of systems to be solved. This problem has been addressed in the
literature by using so-called ``tangential'' approaches (see \cite{GVVd.04} for a
general description of these approaches), and more recently also
by randomization procedures, see section~\ref{sec:recent} and section~\ref{sec:RandNLA}.

\vskip 0.1in
\emph{Solution via the sign function.}
A different approach for solving (\ref{eqn:SylvAB}) 
is given by matrix iterations associated with a
key property of the sign function. More precisely, for
$$
Z := \begin{bmatrix} A & -F \\ 0 & - B\end{bmatrix}
$$
it can be shown that 
$$
{\rm sign}(Z) = 
 \begin{bmatrix} -I_{n_A} & 2 \bU \\ 0 & I_{n_B}\end{bmatrix}.
$$
An accelerated
 Newton iteration starting with $Z_0=Z$ can be written
as \cite{Higham.86}
\begin{equation}\label{eqn:sign_fun}
Z_{k+1} = \frac 1 2 (c_k Z_k + (c_k Z_k)^{-1}), \qquad
\mbox{with}\quad
c_k = \sqrt{ \frac{\|(Z_k)^{-1}\|}{\|Z_k\|}}.
\end{equation}
In case $F$ is low-rank, $F=F^{(l)} (F^{(r)})^\top$, then the iteration
can proceed in a factorized form as follows:
set $A_0=A$, $B_0=B$, 
$F_0^{(l)}=F^{(l)}$, $F_0^{(r)}=F^{(r)}$, and proceed with
\begin{eqnarray}
A_{k+1} &=& \frac 1 2 (A_{k} + (A_{k})^{-1}), \quad
B_{k+1} = \frac 1 2 (B_{k} + (B_{k})^{-1}), \\
F_{k+1}^{(l)} &=& \frac{1}{ \sqrt{2}} (F_{k}^{(l)},  (A_{k})^{-1}F_k^{(l)}), \quad
F_{k+1}^{(r)} = \frac{1}{ \sqrt{2}} (F_k^{(r)},  (B_{k})^{-\top}F_k^{(r)}), 
\end{eqnarray}
giving $\bU^{(l)} = \frac{1}{\sqrt{2}} F_{\infty}^{(l)}$
and $\bU^{(r)} =\frac{1}{\sqrt{2}}  F_{\infty}^{(r)}$ as solution 
factors at convergence.
Several implementation details need to be addressed to prevent the
rank of the factors from growing excessively \cite{Baur.08}.
To make the whole procedure feasible for large scale problems, 
a hierarchical data-sparse matrix format is investigated in
 the same reference and in \cite{Baur.Benner.2006} for the
Lyapunov equation; the approach 
is inspired by \cite{Grasedyck.Hackbusch.Khoromskij.03},
 where the same idea was used for the
algebraic Riccati equation. In this approach,
the original matrices are partitioned into submatrices
that admit low-rank approximations, and this format is
maintained throughout the iteration via approximation.

\subsubsection{Recent enhancement procedures}\label{sec:recent}
For the previously analyzed methods,
memory requirements can become significant, either because of the approximation 
space, or of the filling up of direct solvers with the coefficient matrices.
In the past few years several procedures have been proposed to 
enhance the performance of these methods.

For the ADI methods, the main improvements have addressed the computation
in real arithmetic when complex shifts are employed, explicit residual factors
computation,  and the use of
projection-type techniques within the ADI recurrence, to
make their applicability in control problems more effective 
\cite{Benner.Kuerschner.Saak.12,Benner.Kurschner.Saak.PAMM.13,BENNER_SylvADI2014}.

Thanks to their performance,
projection methods have been used in a larger variety of applications, 
so that different improvement directions have been investigated, often driven
by the properties of the data.
Nonetheless, rational Krylov subspaces can be expensive whenever solving with a different 
shifted system at each iteration requires significant CPU time and unaffordable
memory requirements. This is the case, for instance, if the coefficient
matrices stem from finite element or finite difference discretizations of
three-dimensional PDEs, or from spectral (dense) discretization schemes.
Note that this issue is shared by ADI strategies, which also need to solve
distinct linear systems.
Approaches to make polynomial Krylov subspaces more current have thus 
been considered, under the assumption that matrix products with the
coefficient matrices can be cheaply performed. 
Since a large subspace dimension may be required, and
standard preconditioning is unapplicable, the main ideas have
focused on ways to avoid storing a large basis by restarting or by
a so-called two-pass strategy, originally proposed in the symmetric
case \cite{Kressner2008,KressnerLundMasseiPalitta2021}.
More precisely, in the second reference
the standard Lanczos procedure is carried out
for building the projected coefficient matrices $A_m, B_m$ without
keeping the basis vector. Once $Y_m$ is sufficiently accurate, 
the possibly low-rank factorization
 $Y_m=Y_m^{(l)} (Y_m^{(r)})^\top$ is computed, 
and a second run of the Lanczos recurrence is performed to 
determine $V_m^{(l)} Y_m^{(l)}$ and $V_m^{(r)} Y_m^{(r)}$, yielding
the approximation $\bU_m = 
(V_m^{(l)} Y_m^{(l)}) (V_m^{(r)} Y_m^{(r)})^\top$. 
The fact that $Y_m$ is of very low-rank testifies to the fact that a much smaller
approximation
space would be sufficient to determine an equally good approximation, and
this space is recovered via the low-rank factorization of $Y_m$.
Different restarting strategies had been previously  proposed 
in \cite{Jaimouetal.10}.

Given the effectiveness of current low-rank methods for solving large-scale Sylvester equations,
it is now possible to use these procedures as core method for more demanding computations,
such as the solution of problems whose data undergo low-rank updates or that satisfy
rank-structured properties \cite{Kressner.Massei.Zhu.23,KresMasRob2019,Masseietal.18}.

Due to the strong connection between Sylvester equations and 
matrix functions -- primarily via the integral representation of the solution of the
former using matrix exponentials -- many results for matrix function evaluations 
readily extend to matrix equations with minor modifications. 
In particular, theoretical and algorithmic advances for polynomial and rational 
Krylov subspaces (such as shift selection, restarting, randomized sketching, error
bounds and superlinear convergence) 
 are well represented in the literature on approximating 
$f(A)v$ where $f$ is a sufficiently
regular function, see, for example, 
\cite{Beckermann.Guettel.12,Chenetal.23,Druskin.Knizhnerman.98,FrommerGuettelSchweitzer.14,Guettel.13,Guettel.Schweitzer.21}.

\subsubsection{Methods for sparse or parameterized data}\label{sec:sparseetal}
The previous section has focused on large-scale
equations whose right-hand
side has low rank or it can be well approximated by a low-rank matrix;
this 
is the class of problems that have mostly
been examined in the past decades. While large scale 
equations with right-hand side 
of not necessarily low rank are common in applications, few methods 
for their numerical solution are available.
In the PDE context, high-rank data typically arise whenever
the forcing term cannot be well approximated by a function of separable 
variables. In this setting, methods have been devised by
trying to exploit other existing structures.
As already discussed, these
methods for sparse data with hierarchical formats
have been proposed in the past, however they still require some truncation
to maintain the format and the low rank.

Multigrid methods associated with hierarchical formats have
been studied in \cite{Grasedyck.Hackbusch.07} for the Sylvester
equation. The general approach requires a 
hierarchy of discretizations, and it is thus naturally tailored
to the discretization of elliptic PDEs\footnote{A software library for Hierarchical
matrices is available at {\tt https://www.hlibpro.com/}.}; the 
usual smoothing-restriction
and correction-postsmoothing cycle is designed taking into account
the structure, and rank truncation is performed whenever possible.

A method that handles structured sparse data without relying 
on a low-rank assumption was developed in \cite{Palitta.Simoncini.18b} 
for the Lyapunov equation, where both the coefficient matrix and 
the right-hand side are symmetric banded matrices. For 
ill-conditioned coefficient matrices, this approach splits the sought-after 
solution—expressed in integral form—into two terms: one 
whose entries exhibit fast decay, and another of low rank. 
This technique can also be generalized to the Sylvester equation with 
data sharing the same structural properties, and it is naturally applicable 
to PDE problems whose discretization yields a banded structure.

Parameter-dependent Sylvester equations, such as 
(\ref{eqn:Sylv_param}), remain largely unexplored from a 
computational perspective.
For ease of exposition, consider
the Lyapunov equation $A(\mu) \bU + \bU A(\mu)^\top=C(\mu)$.
In \cite{Kressner.Plesinger.Tobler.14} a method that solves the
equation for a fixed number of values of $\mu$ is proposed.
 The solution $\bU$ is
represented in a tensor format by sampling $m$ values of
the parameter $\mu$ and treating them as the 
third {\it mode} of the approximate tensor $\bU\in\RR^{n\times n\times m}$. 
A tensorized variant of the truncated matrix-oriented CG 
method (described in Algorithm~\ref{alg:tcg}), based on the 
Tucker format, is then employed.
Several implementation details for truncating the tensor representation 
are also presented. A key assumption for the effectiveness of this 
approach appears to be that the data depend smoothly on $\mu$,
as in the case of an affine dependence such as
$A(\mu)=A_0 + \mu A_1$.

A more general approach to handling parameters arising from 
data uncertainty models $\mu$ as a random variable in 
a given space, allowing $\mu$
to be expanded in terms of a basis for that space; 
see Section~\ref{sec:spaceparam}. Upon discretization,
this formulation leads to multiterm matrix equations, 
whose numerical solution is discussed in Section~\ref{sec:multiterm}

We also note that when the parameters appear as a 
low-rank update, strategies such as the one 
in \cite{KresMasRob2019} can be employed.

\subsection{Convergence analysis of iterative procedures}\label{sec:conv}

In the following we report general error or residual bounds,  
that provide asymptotic convergence bounds.
The type of bounds is similar to those in the linear system setting. Indeed,
we should recall that in exact arithmetic,
projection methods such as Galerkin and Petrov-Galerkin
determine the exact solution in at most $n$ iterations, 
where $n = \max\{n_A, n_B\}$.

Once again, the results and their proofs
 are closely related to those for matrix functions, thanks to the expression of
the solution via the integral of 
exponentials \cite{Beckermann.Reichel.09,Guettel.survey.13}.

The following result holds for Galerkin projection 
onto the polynomial Krylov subspace ${\cal K}_m(A,b)$ for
solving the Lyapunov equation. 

\begin{proposition}\cite[Prop. 3.1]{Simoncini.Druskin.09}\label{prop:sym}
Let $A$ be SPD, and
let $\lambda_{\min}$ be the smallest eigenvalue of $A$. Let
 $\hat \lambda_{\min}$, $\hat \lambda_{\max}$
 be the extreme eigenvalues of $A+\lambda_{\min} I$ and
$\hat\kappa = \hat \lambda_{\max}/\hat \lambda_{\min}$.
Then
\begin{eqnarray}
\|\bU- \bU_m\| & \le &
 \frac {  \sqrt{\hat\kappa}+1 } 
 {\hat \lambda_{\min}\sqrt{\hat\kappa}} 
\left ( \frac{\sqrt{\hat \kappa} -1}{\sqrt{\hat\kappa}+1}\right )^m .
\label{eqn:bound1} 
\end{eqnarray}
\end{proposition}
The result can be generalized to the standard Sylvester equation
\cite{Kressner.Tobler.10,Beckermann.Kressner.Tobler.13}, and can be easily
adapted to the tensorized case in (\ref{eqn:3D}), discussed in later sections.
The case of nonsymmetric coefficient matrices with field of values contained
in ellipses is treated in a similar manner in the cited references.

For the Extended Krylov subspace,  we obtain the following bound
$$
\|\bU - \bU_m\| \lesssim m \rho^m
$$
where $m$ is the number of iterations, so that the approximation
space dimension is $2m$ in the generic case.
For $A$ symmetric positive definite 
with spectral interval  $[\lambda_{\min}, \lambda_{\max}]$,
 the convergence rate factor $\rho$ takes the
following form
\begin{eqnarray}\label{eqn:rho}
\rho = \left (\frac{\kappa^{1/4}-1}{\kappa^{1/4}+1}\right )^2 ,
\end{eqnarray}
where $\kappa = \lambda_{\max}/\lambda_{\min}$ 
\cite[Prop. 4.1]{Knizhnerman.Simoncini.11}.
Similar results can be obtained for the Sylvester, tensorized case
\cite{Kressner.Tobler.10}.

For the rational Krylov subspace, the result is less clean, as
asymptotic bounds depend on the optimality of the chosen shifts.
As already mentioned, if the same shifts are used, the bounds 
practically also hold for ADI.
The following result holds for matrices whose field of values is
a real closed interval in $\RR^+$, and thus includes real
symmetric positive definite matrices.

\begin{theorem}\cite[Th. 4.9]{Druskin.Knizhnerman.Simoncini.11} \label{T2}
Let $W=[\delta,1]$ with $0<\delta<1$ and let $E$ be such that
$W\subset E$. 
Let $\Psi$ and $\Phi=\Psi^{-1}$ be the direct and inverse Riemann
mappings between the closed unit disk and $E$. 
Assume that the shifts $\sigma_i$  can be chosen so that the 
coefficients $a_i=\bar \Phi(\sigma_i)^{-1}\in \partial E$ are 
uniformly distributed with respect to the equilibrium measure for
$E$ relative to the open unit disk.
Then the following estimate holds:
\begin{equation} \label{resT2}
\limsup_{m\to\infty} \|\bU - \bU_m\|^{\frac 1 m} \le
\exp\left(-\frac{\pi}{2}\frac{ K(k)}{K^\prime(k)}\right),
\end{equation}
where $K$ and $K^\prime$ are the principal and complementary elliptic integrals
of modulus $k$,
\begin{eqnarray}
\!\!\!\!\!\!k&=&\sqrt{\frac{(d-a)(c-b)}{(d-b)(c-a)}},
\qquad c=\frac{1}{b}, \qquad d=\frac{1}{a}, 
\label{defk} \\
\!\!\!\!\!\!a&=&-\frac{3+\delta}{1-\delta}-
\sqrt{\left(\frac{3+\delta}{1-\delta}\right)^2-1}, \quad
b=-\frac{1+3\delta}{1-\delta}-
\sqrt{\left(\frac{1+3\delta}{1-\delta}\right)^2-1}. \label{defab} 
\end{eqnarray}
\end{theorem}

The upper bound can be further bounded by a universal constant times 
$\rho_R=( e^{\frac{\pi^2}{2 \ln(4 \kappa(A))}})^{-2}$, where $\kappa(A)$
is the condition number of $A$, see, e.g., \cite{Beckermann.Townsand.17}; 
note that this is the same
quantity derived in section~\ref{sec:decay}, when analyzing the singular value
decay of the problem solution. 

Sharper bounds, albeit requiring a more advanced technical framework, 
can be found in~\cite{Beckermann.11}, where the analysis is also 
developed for the Sylvester equation. 
Extended Krylov subspaces offer a simpler functional setting 
for convergence analysis, as discussed in~\cite{Knizhnerman.Simoncini.11}.

\subsection{Dependence on the discretization parameter}

The convergence rate of projection methods depends on the spectral properties
of the coefficient matrices, which in general may involve field of values information. 
In the simpler case of symmetric positive definite matrices, the bounds
depend on the condition number, which in turn may depend on the mesh size used
for discretizing the operator. 

To give an idea of the different behavior of the above projection methods, let us
consider again the Laplace operator discretized using finite differences in each direction,
and an equation defined on the unit square with
zero Dirichlet boundary conditions and a forcing term resulting into a right-hand 
side matrix of the form $cc^\top$, with 
normally distributed random values, $c$ scaled to unit Euclidean norm. 
This gives the equation $A \bU + \bU A = c c^\top$ 
where $A=-h^{-2} {\rm Toeplitz}([1,\underline{-2},1])$.
A sequence of grids 
is considered, corresponding to a matrix $A$ of dimension $n=2^k$, for $k=10,\ldots, 14$.
The first columns of Table~\ref{tab:asympt_iter} report the actual number
of iterations needed for the standard, Extended and Rational Krylov subspace methods
to achieve convergence (corresponding to a relative residual norm less than $10^{-8}$).
A maximum of 3000 iterations was considered. The last three columns report the
predicted number of iterations to achieve that tolerance, according to the
obtained asymptotic rate. More precisely, we report the first value of $\bar k$ such
that\footnote{The value is obtained as ${\bar k} = \ln({\rm tol})/\ln(\rho)$.}
$$
\|\bU - \bU_{\bar k} \| \le \rho^{\bar k} < {\rm tol}.
$$

\begin{table}
{\footnotesize
\centering
\begin{tabular}{|c|r|r|r|r|r|r|}
    & $\#$ iter's & $\#$ iter's & $\#$ iter's &  exp'd $(\rho_K)$ &  exp'd $(\rho_E)$  &exp'd $(\rho_R)$\\ 
$n$ &     Krylov & Ext.Krylov & Rat.Krylov & Krylov & Ext.Krylov & Rat.Krylov  \\
\hline
$2^{10}$  &  1024 &    86 &    27 & 6672    &   124   &   28 \\
$2^{11}$  &  3001 &   110 &    30 & 13316   &   176   &   30 \\
$2^{12}$  &  3001 &   150 &    32 & 26453   &   248   &   33 \\
$2^{13}$  &  3001 &   208 &    35 & 51583   &   351   &   35 \\
$2^{14}$  &  3001 &   282 &    39 & 94266   &   496   &   38 \\
\hline
\end{tabular}
\caption{Solution of Poisson equation. Actual and expected number of iterations to achieve a relative
residual norm below $10^{-8}$.\label{tab:asympt_iter}}
}
\end{table}

Two main considerations are in order here.
The first is about the role of the condition number. As the mesh is refined,
the number of iterations of the Extended Krylov subspace method
grows sublinearly as $n$ grows (the asymptotic rate 
depends on $\sqrt{h}$), while that of the Rational Krylov subspace method
shows a very mild increase (the asymptotic rate depends logarithmically on $h$).
Secondly we observe that for this simple problem the expected number of
iterations is particularly
accurate, and exceptionally so for the Rational space.

\section{Computational methods - Multiterm linear equations}\label{sec:multiterm}
In this section we consider the presence of more than two addends 
in the coefficient term, that is
\begin{equation}\label{eqn:main_comp}
A_1 \bU B_1 + \ldots + A_\ell \bU B_\ell = F,
\end{equation}
with $\ell>2$ and $F\in \RR^{n_A\times n_B}$. We assume in the following that 
$\{A_i\}_{i=1,\ldots, \ell}$, $\{B_i\}_{i=1,\ldots, \ell}$  are such 
that the solution to (\ref{eqn:main_comp}) exists and is unique.
Necessary and sufficient conditions for a unique solution can be obtained
by writing the problem in the Kronecker form (\ref{eqn:Ax=b}), with
\begin{equation}\label{eqn:fA}
{\fA} = B_1^\top \otimes A_1 + \ldots + B_\ell^\top \otimes A_\ell.
\end{equation}
There exists a unique $\bu = \vect({\bU})$  if and only if $\fA$ is nonsingular.
Unfortunately, nonsingularity of $\fA$ can be rarely read  from properties of the
single matrices. Hence, it should be deduced from properties of the terms in
the original model problem.

In the following, we first review classical strategies that rely on the Kronecker 
structure in one way or another. We then describe in greater detail very 
recent techniques that effectively exploit the underlying problem structure.
As already stressed in Section~\ref{sec:Sylv}, the Kronecker structure has 
limited applicability, especially in the large-scale setting. 
Nonetheless, the Kronecker form has served as the main reference 
approach for solving (\ref{eqn:main_comp}) until very recently. 
When \(n_{A}\) and \(n_{B}\) are small, it may be feasible to solve the 
linear system with the \(n_A n_B \times n_A n_B\) coefficient matrix 
$\fA$ using standard linear solvers. We also reinforce 
two crucial considerations when choosing a solver, that were already discussed
for $\ell=2$: i) even if the 
matrices \(A_{i}\) and \(B_{i}\) are sparse, their Kronecker 
sum is dense in general; and ii) 
even when \(n_{A}\) and \(n_{B}\) are of modest size, 
their product can become prohibitively large for direct 
methods, and sometimes even for iterative ones.

With these premises, if $n_A$ and $n_B$ are very small, the 
Kronecker-based system (\ref{eqn:Ax=b}) can be solved by an LU-type factorization.
Otherwise, an iterative solver, typically Krylov subspace methods, can be considered.
To make this approach feasible, the explicit construction of $\fA$ should be avoided.
Instead, matrix-vector operations such as $w={\fA} x$ with $x=\vect(X)$ are performed as
$$
w = \vect ( A_1 X B_1 + \ldots + A_\ell X B_\ell), 
$$
thus taking full account of the dimensions and sparsity of the coefficient matrices.
Preconditioning strategies are also affected by the two considerations above. 
When $\fA$ is not explicitly available, incomplete LU factorizations are 
difficult to derive unless an algorithm can access portions of $\fA$ at a time.

For problems stemming from the discretization of a differential equation,
operator preconditioning strategies such as those in 
\cite{Joubertetal.92,Faber.Manteuffel.Parter.90,AG90,Manteuffel.Otto.93}
are still applicable and can naturally exploit the structure. Moreover, they can be
applied in a way that preserves the matrix structure;
see section~\ref{sec:Multi_Precond} for more details.

For modest to large dimensions of the $A_i$s, $B_i$s, different venues must be taken;
the solution $\bU$ will in
general be a dense matrix, hence it may be impossible to store on commodity computers.
In the past decade a number of strategies have been developed that aim to address the
solution of the equation in its matrix form (\ref{eqn:main_comp}).
To be able to store $\bU$, or an approximation thereof, structure should be taken into 
account whenever present. Similarly to the case of the Sylvester equation,
the most prominent type of structure that has been explored so
far is the case when the right-hand side is low-rank. 
%
In this case, we would welcome an algebraic solution
that can be well approximated by a low-rank matrix 
$\bU \approx \bUl (\bUr)^\top$, with
$\bUl\in\RR^{n_A\times r}$,  $\bUr \in \RR^{n_B\times r}$ and $r\ll n_A, n_B$.
 We stress that information on the solution
approximability via low-rank matrices is of crucial importance if one is
aimed at designing low-rank methods. Proposition~\ref{prop:BB} shows that for
a class of multiterm equations low-rank approximation can be deduced.
However, general results on the singular value decay are hard to obtain for the multiterm
equation.  For algebraic equations stemming from PDEs, fast singular
value decay may still be inferred by properties of the continuous solution. 
This is the case, for instance, for diffusion equations with random inputs, see 
section~\ref{sec:spaceparam}.

To simplify the notation when multiplying with all left or right coefficient matrices,
For $R\in\RR^{n_A\times r}$ in the following we use the abbreviation
$$
A_\star \bullet R =[A_1 R, \ldots, A_\ell R], 
$$
and analogously for $B_\star^\top \bullet  R$ with $R\in\RR^{n_B\times r}$.
If $X$ is a matrix with low-rank structure, namely $X=X^{(l)} \bgamma (X^{(r)})^\top$, 
then applying the operator $\cal L$ can we written as
$$
{\cal L}(X) = (A_\star \bullet X^{(l)}) (I_\ell \otimes \bgamma) ((B_\star \bullet X^{(r)})^\top,
$$
thus readily giving a low-rank factorization.
The ``bullet'' notation can be generalized to rational functions $\phi_{k}^{(l)}, \phi_{k}^{(r)}$ as
$$
\phi_{k}^{(l)}(A_\star) \bullet R =[\phi_{k}^{(l)}(A_1) R, \ldots, \phi_{k}^{(l)}(A_\ell) R],
$$
and similarly for $\phi_{k}^{(r)}$ and $B_\star$. 
For instance, defining
$\phi_{k}^{(l)}(A_i)=(A_i + \sigma_k I)^{-1}$, we can write
$\phi_{k}^{(l)}(A_\star) \bullet R =[(A_1 + \sigma_k I)^{-1}R, \ldots, (A_\ell + \sigma_k I)^{-1}R]$.

\subsection{Low-rank approximations}
Given an initial approximation $\bU_0$, usually taken to be the zero matrix,
iterative procedures aim to generate a sequence of low-rank approximate solutions,
$\{\bU_k\}_{k\ge 0}$, which are computed and kept in low-rank format, that is,
$\bU_k=: \bUl_k (\bUr_k)^\top$.
Note that this definition
may require a rank truncation, and thus one further step of approximation
in the designed recurrence.

The limited literature available so far has identified three major directions for 
generating this sequence of approximations: projection methods, fixed-point 
iterations, and matrix-oriented short recurrences. Among these approaches, 
we believe that short recurrences offer greater versatility than the 
alternatives, and their effectiveness is supported by experimental 
results across various classes of problems.

\subsubsection{Projection methods}
Ideally, the strategy proceeds as for the Sylvester equation. Given  the initial residual matrix
already in factored form, $R_0=R_0^{(l)} (R_0^{(r)})^\top$, left and right approximation
spaces ${\cal V}_k^{(l)}$, ${\cal V}_k^{(r)}$ are generated, such that
$$
{\rm range}(R_0^{(l)})\subseteq {\cal V}_k^{(l)}, \quad
{\rm range}(R_0^{(r)})\subseteq {\cal V}_k^{(r)}, \quad
{\rm and}
\quad
{\cal V}_k^{(l)}\subset {\cal V}_{k+1}^{(l)}, \quad
{\cal V}_k^{(r)}\subset {\cal V}_{k+1}^{(r)}. 
$$
The last two set inclusions ensure that the approximation spaces keep expanding, so that
progress can be made in the approximation.
While for the Sylvester equation the ingredients used for building the two spaces are
natural - polynomial or rational functions of the left or right coefficient 
matrices, here the abundance
of coefficient matrices may make the selection cumbersome and ineffectual in practice.
A general projection procedure was
first proposed in \cite{Powell.Silvester.Simoncini.17} for Galerkin methods
for parametric diffusion problems\footnote{The Matlab implementation
of the corresponding method MultiRB is available at
{\tt http://www.dm.unibo.it/\,\,\mbox{$\tilde{ }$}\,simoncin/software.html}.} and then further explored in the
discretization of PDE-constrained optimization. It consists of defining an orthogonal basis
for the growing space as follows. 

Let $V_1^{(l)}=R_0^{(l)}$ and
$V_1^{(r)}=R_0^{(r)}$ of rank $r_1$. Then for $k\ge 1$,
\begin{eqnarray*}
{V}_{k+1}^{(l)}=\phi_k^{(l)}(A_\star)\bullet V_k^{(l)}, \quad {\cal V}_{k+1}^{(l)} = 
{\cal V}_{k}^{(l)} + {\rm range}({V}_{k+1}^{(l)}) \\
{V}_{k+1}^{(r)}=\phi_k^{(r)}(B_\star^\top)\bullet V_k^{(r)}, \quad {\cal V}_{k+1}^{(r)} = 
{\cal V}_{k}^{(r)} + {\rm range}({V}_{k+1}^{(r)}) . 
\end{eqnarray*}
In words, at each iteration $k$ a new {\it block} of at most $\ell\cdot r_k$ columns 
is added to the left space, where $r_k$ is the dimension of range$(V_k^{(l)})$;
analogously for the right space.
Given the possibly large number $\ell$ of terms, the dimension of the two spaces
${\cal V}_{k+1}^{(l)}$, ${\cal V}_{k+1}^{(r)}$ may grow very quickly, 
unless redundancy given by linear dependence of
 the newly added columns occurs, in which case a lower number of
vectors is added. 
At step $k$ an approximate solution 
in the form $\bU_k = {\cal V}_{k}^{(l)} \bu_k ({\cal V}_{k}^{(r)})^\top$ is sought.  
The small dimensional matrix $\bu_k$ can be determined by
imposing a Galerkin condition to the residual matrix, $R_k = F^{(l)}(F^{(r)})^\top- {\cal L}(\bU_k)$, that is
$$
({\cal V}_{k}^{(l)})^\top R_k {\cal V}_{k}^{(r)} = 0.
$$
In turn, this yields again a multiterm linear equation, but of significantly smaller dimensions,
\begin{eqnarray}\label{eqn:reduced_multiterm}
\widehat A_1 \bu_k \widehat B_1 + \ldots + 
\widehat A_\ell \bu_k \widehat B_\ell = E_1 \rho_0 E_1^\top
\end{eqnarray}
where $\widehat A_i=({\cal V}_{k}^{(l)})^\top A_i {\cal V}_{k}^{(l)}$,
$\widehat B_i=({\cal V}_{k}^{(r)})^\top B_i {\cal V}_{k}^{(r)}$, $i=1, \ldots, \ell$.
Here $E_1$ denotes the block of the first $r_1$ columns of the identity matrix.
For manageable dimensions, the reduced problem can be solved using the Kronecker formulation. 
Otherwise, one can employ an inner solver that once again exploits the 
problem structure, but at a significantly smaller scale than $n_A\times n_B$.

Hybrid algorithms that combine linear system solvers with the new setting can be
assimilated to projection techniques, see, e.g., \cite{Bouhamidi.Jbilou.08}.
A convenient formulation can be obtained in case some of the matrices have
quasi-commutation properties; we refer to \cite{Jarlebringetal.18} for one particular such
setting.

We conclude with an optimality result for Galerkin methods.
The result is very general and it also applies to
Lyapunov and Sylvester equations, under the stated hypotheses.
We recall that the definition of a symmetric positive definite operator ${\cal L}$
was given in Definition~\ref{def:S}.

\begin{proposition}\cite{Palitta.Simoncini.20}\label{th_errormin}
Let ${\cal L}(\bU) = F$ where the operator ${\cal L}: \bU \mapsto \sum_j A_j \bU B_j$ is 
symmetric positive definite,
and let $\text{range}({\cal V}_k^{(l)})$, $\text{range}({\cal V}_k^{(r)})$ be 
the constructed
approximation spaces of dimension $k$, so that 
$\bU_k = {\cal V}_k^{(l)} \bu_k ({\cal V}_k^{(r)})^\top$ 
is the Galerkin approximate
solution. 
Then
$$
\|\bU-\bU_k\|_{\cal L} = \min_{Z={\cal V}_k^{(l)}  \bu ({\cal V}_k^{(r)})^\top
\atop \bu\in\RR^{k\times k}} \|\bU-Z\|_{\cal L} .
$$
\end{proposition}

\subsubsection{Fixed-point iterations}\label{sec:fixed-point}
Similarly to the Sylvester setting, if problem~\eqref{eqn:main} can be recast in the form
$$
\bU - \sum_{i=1}^t M_i \bU N_i = C \qquad
\Leftrightarrow \qquad
(I - \mathcal{M}) \bu = \bc,
$$
a classical fixed-point iteration can be derived. 
In particular, when the spectral radius of 
$\mathcal{M} = \sum_{i=1}^t N_i^\top \otimes M_i$ is less than one, 
the Neumann series expansion $\bu = \bc + \mathcal{M}\bc + \mathcal{M}^2\bc + \ldots$ 
converges. Rewriting this series in matrix form then yields the desired 
iteration; see \cite[Section~5]{Lancaster1970} for further details.

Classical fixed-point methods for linear systems naturally extend 
to this setting whenever a ``leading'' part of the operator can 
be identified, allowing for an additive splitting. Specifically, the 
matrix equation $\mathcal{L}(\bU) = F$ is rewritten as
\begin{equation}\label{eq:fixedpoint}
\mathcal{P}(\bU) - \mathcal{N}(\bU) = F,
\end{equation}
where $\mathcal{P}$ is an invertible operator.
Then starting with some $\bU_0$ and the associated residual $R_0$, 
the recurrence is defined as follows,
\begin{eqnarray}\label{eq:fixedpoint_it}
\bU_{k+1} = {\cal P}^{-1}({\cal N}(\bU_k)) + {\cal P}^{-1}(F) = \bU_k + {\cal P}^{-1}(R_k).
\end{eqnarray}

As is typically the case, convergence is guaranteed if the spectral radius of 
$\mathcal{P}^{-1}\mathcal{N}$ (in Kronecker form) is strictly less than one. 
However, this condition is notoriously difficult to verify unless information 
is available from the underlying continuous problem. In practice, one often 
bounds the spectral radius using a suitable matrix norm; while this still involves applying
$\mathcal{P}^{-1}$, properties of the continuous problem can frequently yield 
useful estimates. 
Indeed—as is typical of splitting methods in the vector case as well—the 
choice of the ``leading'' term ${\cal P}$ should also be driven by computational 
considerations, since solving with ${\cal P}$
 must be significantly cheaper than solving with the full operator $\cal L$.
A setting where the choice of the splitting is somewhat natural
is given by the problem in (\ref{eqn:Dyn_multi}), where ${\cal P}(Y)=AY+YA^\top$
and ${\cal N}(Y)=-N_1 Y N_1^\top - \ldots - N_d Y N_d^\top$. 
Hence, at each iteration (\ref{eq:fixedpoint_it})
a Lyapunov equation needs to be solved. If such a solution is only performed approximately, via one
of the methods described in section~\ref{sec:Sylv}, then an {\it inexact} iteration is performed. 
An analysis of convergence guarantees in the inexact case is performed in \cite{Shanketal.16},
where several implementation details are also covered to
make the overall procedure computationally efficient.

The case when the operator ${\cal N}$ has very low rank deserves particular attention. 
Indeed, in this case the operator splitting leads to a closed form of the solution that only requires two
applications of the operator ${\cal P}^{-1}$. This is performed by appropriately using the 
Sherman-Morrison-Woodbury formula of the Kronecker form. Let us write the problem ${\fA}\bu = f$ as
$(\fP + \fN) \bu = f$. If $\fN = \fN_1 \fN_2^\top$, then formally,

\begin{equation}\label{eqn:u_SMW}
\bu = \fP^{-1} f - \fP^{-1} \fN_1 (I + \fN_2^\top \fP^{-1} \fN_1)^{-1} \fN_2^\top \fP^{-1} f.
\end{equation}
Operations like $w=\fP^{-1} f$ correspond to solving the Lyapunov equation $A W + W A^\top =F$, where
$f=\vect(F)$. Hence,
assuming $\fN_1$ has rank $s$, the formula above requires the solution of $s+1$ Lyapunov equations,
plus a linear system of size $s^2\times s^2$ and some more products with $n\times s$ matrices.
An accurate implementation makes the overall computation particularly efficient; see 
\cite{Damm.08,Hao.Simoncini.21b} for a more detailed discussion. See
also \cite{Kuzmanovic.Truhar.13} for further generalizations.

A general approximation result for (\ref{eq:fixedpoint}) 
by truncated expansion was proposed in \cite{Benner.Breiten.13} and is reported
next, assuming that the terms $N_j$ have low rank.

\begin{proposition}\label{prop:BB}
Let $A \bU + \bU A^\top + N_1 \bU N_1^\top + \ldots + N_m \bU N_m^\top=F$,
and let ${\cal A} \bu = f$ be its Kronecker formulation.
Let also ${\fP}=I\otimes A + A\otimes I$.
Assume that the spectrum of $\cal A$ is contained in the region 
$\Omega = [\lambda_{\min}, \lambda_{\max}] \times [-\mu,\mu] 
\subset \CC$. Let further $N_j=U_j V_j^\top$ with
$U_j, V_j \in \RR^{n\times r_j}$, with $r=\sum_{j=1}^m r_j$, and
$U=[U_1\otimes U_1, \ldots, U_m \otimes U_m]$,
$V=[V_1\otimes V_1, \ldots, V_m \otimes V_m]$.
Then for a fixed $k\in\NN$,
 the solution $\bu$ can be approximated by the vector of tensor rank $(2k+1)(m+r)$
\begin{equation}\label{eqn:tildeu}
\tilde \bu :=
\sum_{\ell = -k}^k \frac{2 \omega_\ell}{\lambda_{\max}}
\left ( \exp( \frac{2 t_\ell}{\lambda_{\max}} A) \otimes
\exp( \frac{2 t_\ell}{\lambda_{\max}} A) \right ) [f, -U {\cal Y}],
\end{equation}
where $\cal Y$ is the solution of
$(I_{r^2} + V^\top {\fP}^{-1}U) {\cal Y} = V^\top {\fP}^{-1} f$
and $h = \pi/\sqrt{k}$, $\omega_j = h/\sqrt{1+\exp(-2 j h)}$ and
 $t_j = \log(\exp(j h) + \sqrt{1+\exp(2 j h)})$.
\end{proposition}

The result is an application of the approximation result for
the solution of the Lyapunov equation developed
 in \cite{Grasedyck.2004b}, together with the
Sherman-Morrison-Woodbury formula (\ref{eqn:u_SMW}).
The error bound associated with the approximation (\ref{eqn:tildeu})
 is given by
$$
\|\bu - \tilde \bu \|_2 \le 
\eta \exp\left ( \frac {2\mu \lambda_{\max}^{-1}}{\pi} - \pi \sqrt{k}\right ), 
$$
where for the sake of readability we include in the factor $\eta$
all dependences, that is $\eta=\eta(A,\lambda_{\max}, f, U, {\cal Y})$,
while $\eta$ does not depend on $k$.
The bound is not sharp; however,
according to the discussion around the bound (\ref{eqn:EYbound}),
the result provides information on the singular value decay of the
solution matrix, which to the best of our knowledge is
the first available decay result for the solution of multiterm equations
in the literature. The result is tailored towards the special problem
(\ref{eq:fixedpoint}) where the terms in ${\cal N}(\bU)$ have low rank.
In \cite{Benner.Onwunta.Stoll.15} this bound was generalized to the
case of unsteady diffusion equations with stochastic coefficients.

\subsubsection{Optimization methods}
The already mentioned fixed-point iterations embed the multiterm linear problem into
the more general setting of finding zeros of nonlinear matrix equations.
 Recalling the notation ${\cal L}(\bU) = \sum_{i=1}^\ell A_i \bU B_i$, the
matrix equation can be defined as
\begin{equation}\label{eqn:Phi}
\Phi(\bU)=0, \qquad \Phi(\bU):= F - {\cal L}(\bU).
\end{equation}
From a general (nonlinear) perspective,
a short recurrence can be written as $\bU_{k+1} = \bU_k \pm \lambda_k \Phi(\bU_k)$,
where $\lambda_k>0$ is the step-length and $\pm \Phi(\bU_k)$ is the search 
direction. In \cite{DBLP:journals/amc/ChehabR11} the choice
$$
\lambda_k = \frac{\|S_{k-1}\|_F^2}{{\rm trace}(S_{k-1}^\top Y_{k-1})}
$$
is considered, where $S_{k-1}=\bU_k-\bU_{k-1}$ and 
 $Y_{k-1}=\Phi(\bU_k)-\Phi(\bU_{k-1})$ which is cheap and injects first order
information into the search direction. Preconditioning can be included using
the Frechet derivative of $\Phi$, in a Newton-like fashion. A refined version
of the algorithm is introduced in the article, and it
 is shown to converge to the exact solution of (\ref{eqn:Phi}).
The method compares well for a selection of problems with $\ell=2$
with respect to full GMRES applied to the matrix-oriented
version of the problem. We notice the similarity with the scalar version of
Subspace - Generalized Conjugate Residual, described in the next subsection.

Assuming that ${\cal L}$ 
is symmetric positive definite, in \cite{Biolietal2024}
a different functional is considered, which is minimized over the
space of rank-$r$ matrices, a submanifold of $\RR^{m\times n}$ denoted
${\cal M}_r$, where the rank $r$ is fixed a-priori.
More precisely, the following Riemannian optimization problem is
formulated,
$$
\min_{\bU \in {\cal M}_r} f(\bU), \quad \mbox{with} \quad f(\bU) = 
\frac 1 2 \langle {\cal L}(\bU), \bU\rangle - \langle \bU, F\rangle.
$$
The idea stems from the Lyapunov case ($\ell=2$) studied in \cite{Vandere_Vandew.10},
and was already generalized to the tensorized case in \cite{Kressneretalsisc.16}.
Like for the previous first-order line-search method, preconditioning is mandatory if
the (Riemannian) Hessian at the solution is ill-conditioned. To remain on
the manifold, the symmetric positive definite preconditioner should act on the tangent
space, and this is mimicked here through a projection. Different strategies are
explored in \cite{Biolietal2024}, which are in fact more general and
can be used as preconditioners without
imposing the Riemannian constraint, see section~\ref{sec:Multi_Precond}. 
The algorithm\footnote{The Matlab code is available  
at\\ {\tt https://github.com/IvanBioli/riemannian-spdmatrixeq.git}.}
shows promising results, although the use of memory is somewhat critical; see the
related discussion in \cite{Palittaetal2025}.

Under the same assumptions on $\cal L$,
in \cite{Kressner2015}
a short recurrence with
greedy rank-one updates is devised: 
$$
\bU_{k+1} = \bU_k + u_{k+1} v_{k+1}^\top,
$$
where the rank-one correction $u_{k+1} v_{k+1}^\top$ is obtained
by minimizing the error with respect to the solution $\bU^{\star}$, that is
$$
\min_{u,v} \|\bU^{\star} - (\bU_k + u v^\top)\|_{\cal L}^2.
$$
Explicitly writing down the norm and omitting the constant term
one is led to the following equivalent minimization problem
$$
\min_{u,v} \,\,
\langle uv^\top, {\cal L}(uv^\top) \rangle - 2 \,  \langle uv^\top, (F-
{\cal L}(\bU_k) \rangle  .
$$
Since this functional is convex only in each of the two vectors $u, v$, a strategy
such as alternating least squares is appropriate \cite{Ortega.Rheinboldt.2000}.
The method seems to be effective for problems where $F$ does not have a very
low rank, although to gain on convergence speed the greedy strategy should be
combined with projection or preconditioning techniques, which instead are 
appropriate for low-rank problems. The idea was generalized in \cite{Breiten.Ringh.19}
to the multiterm equation in the form
$A\bU + \bU A^\top + \sum_i N_i \bU N_i^\top = F$; see also section~\ref{sec:fixed-point}.

\subsubsection{Short recurrences from matrix-oriented iterations}\label{sec:multi_shorterm}
The development of short recurrences has attracted significant interest 
and seen substantial advances in recent years, yielding promising solution 
methods applicable to a broad class of problems in the 
form (\ref{eqn:main}). A natural idea for iterative methods is 
to reformulate vector recurrences derived from the Kronecker form 
into more appealing matrix-oriented procedures. For instance, 
vector operations arising in the Kronecker formulation, such as
$\bu_{k+1} = \bu_k + \alpha_k p_k$, are rewritten as
$\bU_{k+1} = \bU_k + \alpha_k P_k$, where $\bu_k=\vect(\bU_k)$
and similarly for the remaining quantities. Such an implementation enables 
the use of BLAS2 operations and, more importantly, can exploit any 
low-rank structure and symmetry present in the iteration matrices.

A particularly convenient setting arises when the matrix
$\fA$ in (\ref{eqn:fA}) is symmetric positive definite,
allowing the use of the preconditioned conjugate gradient 
(PCG) method. Following the vector-to-matrix reformulation just 
introduced, the algorithm can be written as shown\footnote{A version
of this algorithm is publicly available at
{\tt http://www.dm.unibo.it/\,\,\mbox{$\tilde{ }$}\,simoncin/software.html}.} in 
Algorithm~\ref{alg:tcg}, where
${\cal L}(X)=A_1 X B_1 + \ldots + A_\ell X B_\ell$, and
$\langle X, Y\rangle$ is defined in (\ref{eqn:innerprod}).
Aside from the capitalized notation, the classical CG structure 
is easily recognizable. The algorithm also incorporates 
a rank-truncation step, which is discussed below. 
We recall from the standard CG derivation that the  
coefficient $\alpha_k$ is
chosen to minimize a quadratic functional along the search direction 
\vect$(P_k^{(l)} (P_k^{(r)})^\top)$.

\begin{algorithm}
\caption{TCG: Matrix-oriented CG algorithm with truncation for (\ref{eqn:main_comp})}
\label{alg:tcg}
\begin{algorithmic}[1]
\REQUIRE{Matrix function 
$\mathcal{L}$: $\mathbb{R}^{n_A \times n_B} \rightarrow \mathbb{R}^{n_A \times n_B}$, 
right-hand side $F \in \mathbb{R}^{n_A \times n_B}$ in low-rank format. 
Truncation operator $\mathcal{T}$.}
\ENSURE{Matrix $\bU \in \mathbb{R}^{n_A \times n_B}$ approximating exact $\bU^{\star}$.}
\STATE{$\bU_{0} = 0$, $R_{0}=F$, $P_{0}=R_{0}$, ${J}_{0}=\mathcal{L}(P_{0})$}
\STATE{$\xi_0 = \langle P_{0}, \textcolor{black}{J}_{0} \rangle$, $k=0$}
\WHILE{$|| R_{{k}} ||_F > tol$}
\STATE{$\alpha_k = \langle R_{k}, P_{k}\rangle / \xi_k$}
\STATE{$\bU_{k+1} = \bU_{k} + \alpha_k P_{k}$, \qquad \qquad \quad $\bU_{k+1} 
\leftarrow \mathcal{T}(\bU_{k+1},\rmax,\rtol)$}
\STATE{$R_{k+)} = F - \mathcal{L}(\bU_{k+1})$,  \qquad \qquad  
\text{Optionally}: \, $R_{k+1} \leftarrow \mathcal{T}(R_{k+1},\rmax,\rtol)$}
\STATE{$\beta_{k}= - \langle R_{k+1}, {J}_{k}\rangle / \xi_k$}
\STATE{$P_{k+1} = R_{k+1} + \beta_k P_{k}$,
\qquad \quad \quad $P_{k+1} \leftarrow \mathcal{T}(P_{k+1},\rmax,\rtol)$}
\STATE{$\textcolor{black}{J}_{k+1} = \mathcal{L}(P_{k+1})$,  \qquad \qquad \qquad 
\text{Optionally}: \, ${J}_{k+1} \leftarrow \mathcal{T}(\textcolor{black}{J}_{k+1},\rmax,\rtol)$}
\STATE{$\xi_{k+1} = \langle P_{k+1}, \textcolor{black}{J}_{k+1}\rangle$}
\STATE{$k=k+1$}
\ENDWHILE
\STATE{$\bU=\bU_{k}$}
\end{algorithmic}
\end{algorithm}

To make the algorithm computationally appealing, 
the iterates are maintained in low-rank format, 
and rank truncation is performed whenever their rank exceeds a 
prescribed maximum threshold. More precisely, assuming that at step $k$
both the approximate solution and the search-direction matrices 
admit a low-rank representation, namely
 $\bU_k = \bU_k^{(l)} \bgamma_k ({\bU_k^{(r)}})^\top$,
 $P_k = P_k^{(l)} \bdelta_k ({P_k^{(r)}})^\top$, then
$$
\bU_{k+1} = \bU_k + \alpha_k P_k = [\bU_k^{(l)}, P_k^{(l)}] 
\begin{bmatrix} \bgamma_k & \\ & \alpha_k \bdelta_k \end{bmatrix} 
[\bU_k^{(r)}, P_k^{(r)}]^\top =:
\bU_{k+1}^{(l)} \bgamma_{k+1} ({\bU_{k+1}^{(r)}})^\top.
$$
We proceed similarly for the update of $P_k$. For the residual update, we get
\begin{eqnarray}
R_{k+1} = F - \mathcal{L}(\bU_{k+1}) 
&=&
F^{(l)} (F^{(r)})^\top - (A_\star \bullet \bU_{k+1}^{(l)}) (I_\ell \otimes \bgamma_{k+1}) 
(B_\star^\top \bullet \bU_{k+1}^{(r)})^\top\nonumber \\
&=& [F^{(l)}, A_\star \bullet \bU_{k+1}^{(l)}] \brho_{k+1} 
[F^{(r)}, B_\star^\top \bullet \bU_{k+1}^{(r)}]^\top . \label{eqn:res_full} 
\end{eqnarray}

Since $[F^{(l)}, A_\star \bullet \bU_{k+1}^{(l)}]$ and 
$[F^{(r)}, B_\star^\top \bullet \bU_{k+1}^{(r)}]$ may contain many dense columns, 
the procedure becomes impractical even when $\bU_{k+1}$ has low rank. 
As an enhancement of the basic algoritum above,
novel randomization strategies address this bottleneck by 
estimating \(\Vert{}R_{k+1}\Vert{}_F\) and computing a 
low-rank approximation of \(R_{k+1}\) without 
forming the factors of the residual matrix explicitly; see section~\ref{sec:sketch_res}.

Unfortunately, these safeguard strategies may not be sufficient: 
the rank still grows with the number of iterations, resulting 
in matrices that are no longer genuinely low-rank. 
On the positive side, 
the numerical rank of the iterates can be 
smaller than the number of columns in the 
newly formed factorization.
 Indeed, near dependence among the columns of, e.g., 
$[\bU_k^{(l)}, P_k^{(l)}]$ or $[F^{(l)}, A_\star \bullet \bU_{k+1}^{(l)}]$ often occurs.
Thus, a truncated singular value decomposition enables
 the computation of a skinnier low-rank factorization.
For given $X=X^{(l)} \tau (X^{(r)})^\top$ of rank $k$,
 this procedure is identified in Algorithm~\ref{alg:tcg} with the function 
${\cal T}(X,\rmax,\rtol)$, which
operates as follows
\vskip 0.1in

\hskip 0.2in - Compute tall QR of 
$X^{(l)}$, $X^{(r)}$: $[Q_l,R_l]=${\sc qr}$(X^{(l)})$, $[Q_r,R_r]=${\sc qr}$(X^{(r)})$

\hskip 0.2in - Compute SVD of $R_l \tau R_r^\top$: $[U,S,V]=${\sc svd}$(R_l \tau R_r^\top)$, with 
$S={\rm diag}(\sigma_1, \ldots, \sigma_k)$

\hskip 0.2in - Truncate  SVD: $r=\min\{{\tt rmax}, \# (\sigma_i > {\tt rtol}\sigma_1)\}$.

\hskip 0.2in - Replace $X^{(l)}=Q_l U(:,1:r)$, $X^{(r)}=Q_r V(:,1:r)$, 
$\tau={\rm diag}(\sigma_1, \ldots, \sigma_r)$.
\vskip 0.1in

In this procedure, {\rmax} is the maximum allowed rank, while {\rtol} is the
numerical rank threshold. The value of the first parameter is dictated by the memory constraints
of the computer used for the overall solver, while {\tt rtol} is more related to the 
problem properties. However, the choice of these two quantities evolves synergically.
More precisely, if the solution is expected to have a fast singular value 
decay towards very small values, then {\tt rtol} can be set to a small value while {\tt rmax} is
also kept small. In case the decay is not very slow, one needs to be content with a significantly
larger value of {\tt rtol} to maintain an acceptably small value of {\tt rmax}. 

We notice that the numerical rank of the iterates may increase 
significantly before appeasing to a rank closer to that of the final 
attainable approximation. A typical example is shown for the rank of $\bU_k$ in
Figure~\ref{fig:rankX} from \cite{Hao.Simoncini.21b}; similar plots can be found in earlier
papers, see, e.g., \cite{Kressner.Tobler.10, Kressner.Plesinger.Tobler.14}.
The intuition of this phenomenon is that the left and right approximation bases
 generated during the iteration
contain redundant information, which is discarded at later stages of the process.
More recent methods aim at constructing more informative spaces at an earlier phase of the
iteration, see below.

\begin{figure}[htbp]
 \centering
\includegraphics[height=.40\textwidth,width=0.60\textwidth]{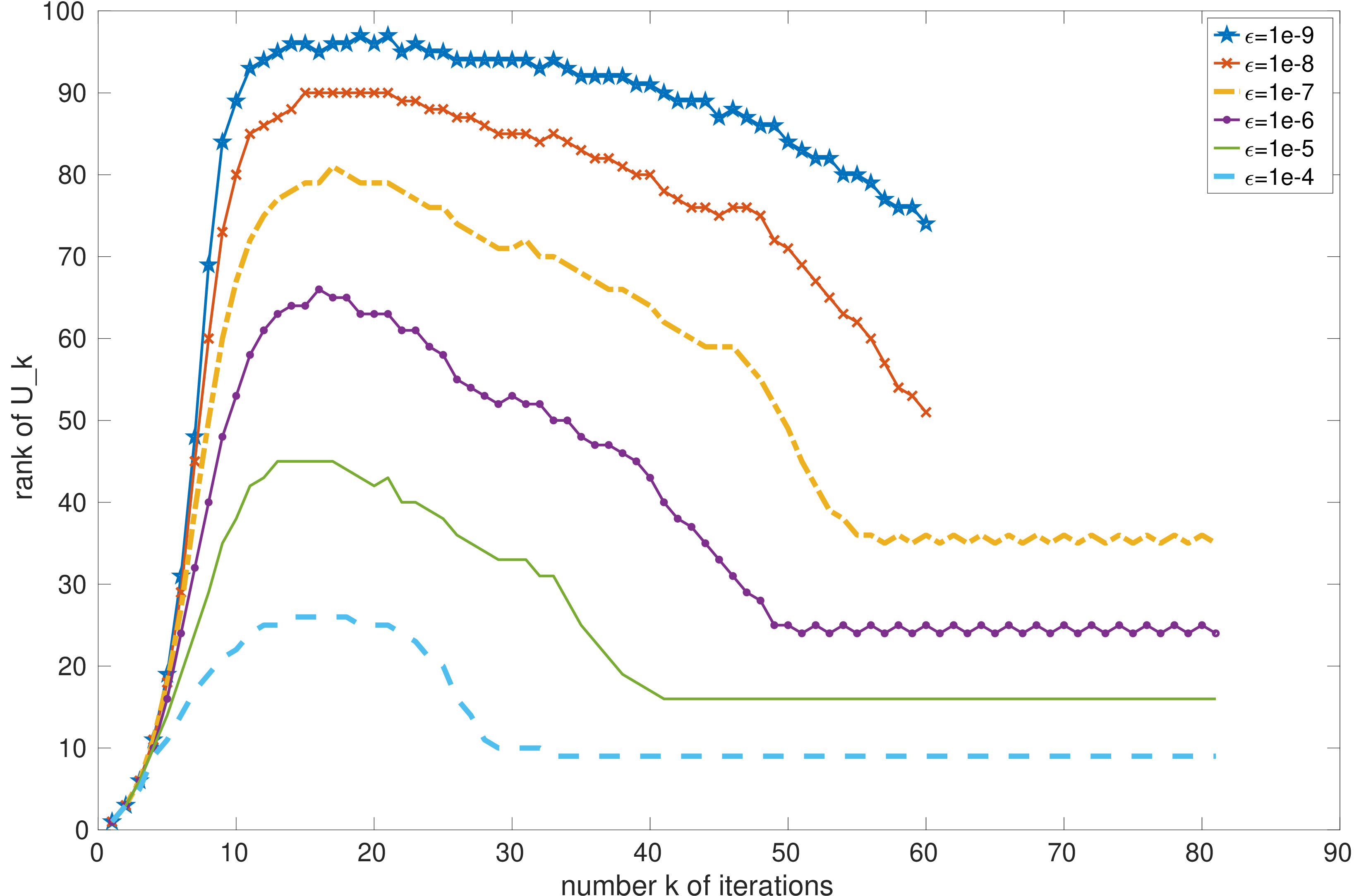}
  \caption{Typical rank of approximate solution $\bU_k=\bU_k^{(l)}(\bU_k^{(r)})^\top$
as the iterations proceed, for different values of the truncation parameter {\tt rtol}.
\label{fig:rankX}}
\end{figure}

Preconditioning can be implemented as in the standard vector case, 
keeping in mind that rank truncation must be performed to prevent 
rank growth of the preconditioned matrix; we 
refer to Section~\ref{sec:Multi_Precond} for further details.

The TCG algorithm performs quite well when prior knowledge 
of the target solution rank is available from the problem, 
allowing {\rmax} and {\rtol} to be jointly tuned. 
When this is not the case, the residual norm typically stagnates at 
the attainable accuracy level associated with the chosen threshold. Consequently, both 
the residual norm and the norm of the variation in the approximate solution can 
serve as stopping criteria. It is worth noting that, due to the truncation steps, 
classical properties of the vector method — such as the orthogonality of the 
residual vectors and the $\fA$-orthogonality of the direction vectors — no longer hold. 
Nonetheless, the method continues to progress as long as some linear 
independence is preserved among the vectors
\cite{Hao.Simoncini.21b}.

Although the discussion above focuses on the conjugate gradients, other vector Krylov 
methods can be reformulated in a matrix-oriented fashion with rank truncation. 
This is the case, for instance, for MINRES \cite{Stoll.Breiten.15} and 
BiCGStab \cite{Benner.Breiten.13}—both sharing an implementation similar to 
that of CG—as well as for GMRES 
\cite{Palitta.Kuerschner.21}, where the setting is far more involved due 
to the lack of a short recurrence.

\vskip 0.05in
{\it Subspace-based short recurrences.}
Driven by the need to construct more informative left and right bases, 
recent studies have developed short recurrences that take the form
\begin{equation}\label{eqn:mat_short}
\bU_{k+1} = \bU_k + V_k^{(l)} \balpha_k (V_k^{(r)})^\top,
\end{equation}
for some selected recurrence matrices $V_k^{(l)}, V_k^{(r)}$ having at most ${\rmax}$ 
columns, which are kept linearly independent. 
Here $\balpha_k$ is now a {\it matrix} of conforming dimensions,
thus replacing the scalar $\alpha_k$ used in TCG, 
$\bU_{k+1} = \bU_k + \alpha_k V_k^{(l)} (V_k^{(r)})^\top$.
The aim is to exploit more fully the information in $V_k^{(l)}, V_k^{(r)}$:
the matrix $\balpha_k$ is obtained by minimizing some specified functional 
with respect to range($V_k^{(r)}\otimes V_k^{(l)}$); this is a much larger space
than the one-dimensional space range(\vect($V_k^{(l)}(V_k^{(r)})^\top)$)
used in TCG.

The idea was first developed in \cite{Palittaetal2025}
for $\fA$ SPD, with the functional being 
$\Psi(\bU) = \frac 1 2 \langle \bU, {\cal L}(\bU)\rangle - \langle F, \bU\rangle$.
In this case, given $R_0=R_0^{(l)} (R_0^{(r)})^\top$, and $P_0=R_0$, the iteration
reads as follows
$$
\bU_{k+1} = \bU_k + P_k^{(l)} \balpha_k (P_k^{(r)})^\top,
$$
with $P_k^{(l)}$ and $P_k^{(r)}$ both of rank $r_k$, where $\balpha_k$ satisfies
$$
\balpha_k = 
\displaystyle{{\rm arg}\min_{\balpha\in \RR^{r_k\times r_k}}} 
\Psi(\bU_k + P_k^{(l)} \balpha (P_k^{(r)})^\top).
$$
This minimization problem is equivalent to solving the following reduced matrix equation,
corresponding to the equation
\begin{equation}\label{eqn:alpha}
(P_k^{(l)})^\top {\cal L}(  P_k^{(l)} \balpha (P_k^{(r)})^\top ) P_k^{(r)} = 
(P_k^{(l)})^\top R_k P_k^{(r)}, \quad {\rm where} \quad R_k = R_k^{(l)} (R_k^{(r)})^\top.
\end{equation}
This problem is again a multiterm linear equation, but with coefficient matrices
of dimension $r_k\times r_k$: expanding the terms we have
$$
 (P_k^{(l)})^\top A_1 P_k^{(l)} \balpha (P_k^{(r)})^\top B_1 P_k^{(r)} + \ldots +
 (P_k^{(l)})^\top A_\ell P_k^{(l)} \balpha (P_k^{(r)})^\top B_\ell P_k^{(r)}   =
(P_k^{(l)})^\top R_k P_k^{(r)}.
$$

If the ``direction'' matrix is chosen as $P_k=R_k$, then a steepest descent-type method
is obtained.  On the other hand, to complete a conjugate gradient 
algorithm, a recurrence for the direction matrices $P_k^{(l)}$ and $P_k^{(r)}$ is required.
Following once again the idea of developing a ``subspace'' counterpart of TCG,
the update is performed as
$P_{k+1} = R_{k+1} + P_k^{(l)} \bbeta_k (P_k^{(r)})^\top$, 
where the matrix
$\bbeta_k$ is selected so that $P_{k+1}$ is ${\cal L}$-orthogonal to $P_k$, that is,
$\bbeta_k$ solves the linear matrix equation
$$
(P_k^{(l)})^\top {\cal L}( P_k^{(l)} \bbeta (P_k^{(r)})^\top ) P_k^{(r)} = 
-(P_k^{(l)})^\top R_{k+1} P_k^{(r)}. 
$$
Note that the coefficient matrix is the same as the one used to determine $\balpha_k$.
All
 iterates are again kept in factored form, with rank reduction in case the resulting rank exceeds
{\rmax} or the relative singular values are below \rtol. 
%
As long as no truncation is performed, the iterates satisfy matrix counterparts 
of orthogonality relations known for the vector conjugate gradient method.
The obtained recurrence $\{\bU_k\}_{k\ge 0}$ may be viewed as a subspace-enrichment
 of the
original TCG method, and it is indeed denoted Subspace-CG ({\sc ss-cg})\footnote{The Matlab code of the algorithm {\sc ss-cg} is 
available at {\tt https://github.com/palittaUniBO/sscg/tree/main}.}.

The following simple example illustrates the advantage of working directly 
within a richer subspace via a matrix $\balpha_k$, rather than using a scalar
$\alpha_k$ as in TCG (Algorithm~\ref{alg:tcg}). 
A variant of \textsc{ss-cg} that also incorporates randomized strategies 
to reduce memory allocation and computational cost is 
presented in~\cite{Palittaetal2025}; see also Section~\ref{sec:RandNLA}.

\begin{example}\label{ex:sscg}
We consider the 
discretization by finite differences of the reaction-diffusion equation
$$
( (\delta e^x u_x)_x 
+ ( (\delta e^y u_y)_y 
+ e^{\pi (x+y)} u = 1, \qquad (x,y)\in (0,1)\times (0,1),
$$
with Dirichlet zero boundary conditions; we consider $\delta=-1, -0.1, -0.01$.
The discretized matrix equation is
$$
A \bU + \bU A + M \bU M = F,
$$
with $A$ of dimensions $5000\times 5000$, which is taken to be very
large for illustrative purposes.
Table~\ref{tab:sscg} reports the number of iterations and CPU time
for TCG and {\tt ss-sg}  (deterministic
and randomized versions), for different values of
 {\tt rmax}.  The stopping criterion is 
$\|\bU_{k+1}-\bU_k\|_F/\|\bU_k\|_F < 10^{-7}$.
Two-term preconditioning with 8 ADI iterations applied to the
operator ${\cal P}(X) = A X + X A$ is employed, see
section~\ref{sec:Multi_Precond}. This approximation to an operator
preconditioning ensures mesh independence for
both methods, at least experimentally. As opposed to {\sc ss-cg},
TCG does not converge
if {\tt rmax} is not sufficiently large. For larger {\tt rmax},
 extra iterations are performed, compared with {\sc ss-cg}. 
\end{example}

\begin{table}
\centering
\begin{tabular}{|r|c|rc|rc|}
   &  & \multicolumn{2}{c|}{TCG} & \multicolumn{2}{c|}{{\sc ss-cg}} \\
 $\delta$ & {\tt rmax} &  $\#$ iter & CPU &  $\#$ iter & CPU \\ 
\hline
    -1 & 20 & 100 & - & 4 & 0.51 \\ 
           & 30 & 11 & 1.49 & 4 & 0.63\\ 
\hline
       -0.1    & 20 & 100 & - & 22 & 2.04\\ 
           & 30 & 23 & 3.14 & 6 & 0.90 \\ 
\hline
       -0.01    & 20 & 100 & - & 52 & 4.95\\ 
           & 30 & 51 & 7.12 & 19 & 2.83 \\ 
           & 40 & 46 & 9.19 & 8 & 1.95 \\ 
\hline
\end{tabular}
\caption{Example~\ref{ex:sscg}. Comparison of TCG (Algorithm~\ref{alg:tcg}) and
{\tt ss-cg}. Problem dimension
$n=5000$; maximum number of iterations: 100; '-' means no convergence. 
Stopping criterion:
$\|\bU_{k+1}-\bU_k\|_F/\|\bU_k\|_F< 10^{-7}$.\label{tab:sscg}}
\end{table}

The procedure underlying {\sc ss-cg} can be
extended to generalize a complete realm of short recurrence methods developed
in the 1980s for (vector) linear systems with {\it nonsymmetric} $\fA$, 
such as Minimal residual iterations\footnote{The Matlab codes for {\sc{ss-mr}} and {\sc{ss-gcr}} can be
found at {\tt https://github.com/palittaUniBO/ssgcr}.} ({\sc ss-mr}) and
generalized conjugate residual methods ({\sc ss-gcr}) \cite[section 6.9]{Saad2003}. 
%
The simplest algorithm carries out a local residual norm minimization 
similar to the vector case \cite[section 5.3.2]{Saad2003}: 
the approximate solution is updated as 
$\bU_{k+1} = \bU_k + R_k^{(l)}\bm{\alpha}_k(R_k^{(r)})^\top$ where
the matrix $\balpha_k$ is
obtained by minimizing the residual Frobenius norm, that is
 \begin{equation}\label{eqn:MR_matrix}
 \min_{\bm{\alpha}\in\RR^{r_k\times r_k}}
 \|F^{(l)} (F^{(r)})^\top-\mathcal{L}({\bU}_k + R_k^{(l)} {\balpha} (R_k^{(r)})^\top)\|_F^2.
 \end{equation}
or, equivalently,
\begin{equation}\label{eqn:MR_matrixL}
\min_{\bm{\alpha}\in\RR^{r_k\times r_k}}\left\|{R}_k-\mathcal{L}\left(R_k^{(l)}\bm{\alpha}(R_k^{(r)})^\top\right)\right\|_F^2.
 \end{equation}
We refer to \cite{Powelletal.26} for a detailed discussion and for 
implementation details leading to {\sc ss-mr}. The {\sc ss-gcr} method can be obtained
by including a recurrence for the direction iterates, similarly to {\sc ss-cg}.
Once they are equipped with an appropriate preconditioning strategy,
these approaches appear to be particularly competitive with respect 
to the few methods 
available for the nonsymmetric case. 
We illustrate the potential of the subspace Conjugate
residual method in Example~\ref{ex:convdiff}, where a
discretized convection-diffusion equation is solved.

The following result on the residual norm
generalizes to the subspace case a classical result for 
minimal residual methods for linear systems.

\begin{proposition}\cite{Powelletal.26}\label{Prop6point1}
Assume that the symmetric part of $\mathcal A$ is positive definite and 
let ${\bm R}_k=R_k^{(l)} (R_k^{(r)})^\top$ with ${\bm R}_k\ne 0$ be the residual 
matrix of {\sc ss-mr} at step $k$.
Let $\mu({\cal A}) = \lambda_{\min}( \frac 1 2 ({\cal A}+{\cal A}^\top))$ 
{ and ${\cal M}_{Q_k}= Q_k^\top {\cal A}^\top  {\cal A}Q_k$, where the orthonormal 
columns of $Q_k$ span the range of $R_k^{(r)}\otimes R_k^{(l)}$.}
Then after one  more iteration of {\sc ss-mr} it holds
\begin{equation}\label{eqn:elman_bound}
\|{\bm R}_{k+1}\|_F  \le
	\left( 1 -  \frac{\mu({\cal A})^2}{{\|{\cal M}_{Q_k}\|}}\right)^{\frac 1 2}
\|{\bm R}_{k}\|_F .
\end{equation}
{Since $\|{\cal A}\|^2 \ge  \|{\cal M}_{Q_{k}}\|$, it also follows
that $\|{\bm R}_{k+1}\|_F  \le
	\left( 1 -  \frac{\mu({\cal A})^2}{\|{\cal A}\|^2}\right)^{\frac 1 2}
\|{\bm R}_{k}\|_F$.}
\end{proposition}

The second bound shows that if no truncation of the iterates is enforced, the residual norm
converges to zero as $k$ goes to infinity.

\subsection{Preconditioning strategies}\label{sec:Multi_Precond}
Similarly to the vector case, acceleration procedures can be adopted for multiterm 
matrix equation solvers.
As with the Sylvester equation, this represents either a space enrichment 
or a coefficient operator modification.
By applying rational functions to a selected operator, projection methods
adopt this space-enrichment strategy to solve 
discretized problems whose spectral properties are well captured 
by rational functions \cite{Buengeretal.21, Powell.Silvester.Simoncini.17}.


Under the latter viewpoint lie short recurrences, which use
 operator modifications much like in standard linear systems. 
Fixed-point iterations in (\ref{sec:fixed-point})
inherently set this acceleration strategy by 
defining the splitting $\fP-\fN$, making performance heavily dependent 
on the cost of applying $\fP$. Because approximating 
the spectral information of $\fP^{-1}(\fN(\cdot))$ is generally difficult, 
accurate knowledge of the original multiterm operator is required.


Short recurrences can leverage the literature on preconditioned iterative methods. 
Natural 
preconditioners arise by identifying a `leading' part $\fP$ of \(\mathcal{L}\), 
or a cheaper approximation $\widetilde {\fP}$ thereof. 
While similar to fixed-point iteration, 
this choice is less restrictive because the rest of the recurrence also aids 
the approximation. As is well known for Krylov subspace solvers, 
the preconditioner remains effective without strict spectral constraints. 
At each iteration, its inverse acts as $\widetilde {\fP}^{-1}(R)$, 
with $R$ always stored in low-rank format.
A key question is thus what types of preconditioners 
are feasible for the problem in \eqref{eqn:main} having more than two terms $(\ell>2)$.  
While the identified splitting should lead to an effective preconditioner,
applying the action of ${\fP}^{-1}$ (or of $\widetilde {\fP}^{-1}$) should 
incur an acceptable computational cost. This standard cost-benefit argument is particularly
compelling when the 
designated leading part of the operator contains more than one term. In 
the recent literature, see, e.g.,
\cite{Biolietal2024,Kressner.Plesinger.Tobler.14,Powelletal.26}, 
 two settings have been considered:
\vskip 0.1in
\begin{itemize}
\item[(i)] {\it One-term preconditioning}. In this case, a pair $({A}_i, {B}_i)$ is identified as a preconditioner, so that ${\cal P}^{-1}({R}) = {A}_i^{-1}{R}{B}_i^{-1}$. In the event that computing the action of the inverse of 
${A}_i$ or ${B}_i$ is too expensive, these matrices may be replaced with suitable approximations.

\item[(ii)] {\it Two-term preconditioning}. Here, we assume that 
there exist two pairs of coefficient matrices 
$({A}_i, {B}_i)$ and $({A}_j, {B}_j)$ such that
${\fP}({R})={A}_i {R} {B}_i + {A}_j {R} {B}_j$ denotes the leading part of ${\mathcal L}$ applied to ${R}$. 
Inverting ${\fP}$ corresponds to solving a Sylvester equation at each iteration, 
which is very expensive. In this case, 
one can replace ${\fP}^{-1}$ with the operator 
$\widetilde{\fP}^{-1}$ that corresponds, for instance, to applying a few 
ADI iterations, see section~\ref{sec:lowrank}. 
ADI Preconditioning was already used
for instance for $\ell=2$ in \cite{Jbilou.10}; 
see also the discussion in section~\ref{sec:solvers_as_prec}.
\end{itemize}

\vskip 0.1in

A major problem arises if the leading term contains more than two addends, since
the action of ${\fP}^{-1}$ may then be as computationally expensive
 as solving the original problem. In this case, an inner-outer procedure seems to be feasible. Here, one identifies $\widetilde{\fP}^{-1}$ with a few iterations of another iterative method, or the same one, applied to the designated leading operator, or to the whole operator \cite[section 9.4.1]{Saad2003}. 
An interesting preconditioning alternative was recently proposed in \cite{Voet.25},
where the possibility of an approximate inverse with a Kronecker structure is explored.
In fact, preconditioning functions associated with Kronecker sums are also natural when
approximating elliptic operators; a typical setting is given by a truncated 
matrix exponential sum for the Laplace operator, see Proposition~\ref{prop:BB}
and \cite{Hackbusch2006}.

The action of the chosen preconditioner can be included in the main recurrence as follows
$$
{Z}_{k+1} =\widetilde{\fP}^{-1}({R}_{k+1}).
$$
Then, for instance in Algorithm~\ref{alg:tcg} the update of the direction should be replaced by
$$
8. \hskip 0.5in {P}_{k+1} = {Z}_{k+1}  + \beta_k P_k
$$
where ${\beta}_k$ is computed accordingly.  Analogously, in the {\sc ss-cg} method
the update reads 
${P}_{k+1} = {Z}_{k+1}  + P_k^{(l)} {\bbeta}_k (P_k^{(r)})^\top$, with ${\bbeta}_k$ computed taking
into account the term ${Z}_{k+1}=Z_{k+1}^{(l)} (Z_{k+1}^{(r)})^\top$.
In other words, the sequence $\{{P}_{k} \}_{k\ge 0}$ generates a 
recurrence of preconditioned spaces.

Concerning the memory requirements of preconditioning, 
the one-term strategy in (i) above does not require additional memory.
If two-term preconditioning is used, more memory may need to be allocated, depending
on the strategy used; see, e.g.,~\cite[Section 2]{BENNER_SylvADI2014} for 
more details on ADI memory costs.

Finally, regarding discretization parameters such as meshsize, 
matrix-oriented discretization makes it easier to identify terms 
corresponding to operators of different orders. 
When a preconditioner is built around these terms, its meshsize 
dependence can be readily inferred from the continuous and discretized problems, 
much like in operator preconditioning.

We next illustrate the behavior of the preconditioned subspace-enriched short 
recurrences discussed in section~\ref{sec:multi_shorterm}
when applied to a discretized PDE, leading
to a symmetric or a nonsymmetric problem.
These methods show promising performance compared with the few available
competitors.

\begin{example}\label{ex:ultraweak}
We consider an ultra-weak discretization of a 
three-dimensional wave equation 
with wave-speed $c^2=1$.
The problem is discretized by finite elements using
B-splines bases in each direction for the test functions \footnote{The whole code can be 
found under {\tt https://github.com/j-henning/waveRB}.} \cite{Henningetal.22}.
A Petrov-Galerkin strategy with
specifically chosen trial and test spaces gives rise to a normal 
equation, corresponding to the algebraic equation
$$
M_h \bU Q_t^\top + N_h^\top \bU N_t^\top + N_h \bU N_t + Q_h \bU M_t
= F ,
$$
where $Q_t$ ($Q_h$) contains the quadrature coefficients
of the inner product of the second 
order derivative in time (space), $M_t, M_h$ the mass matrices
and $N_t, N_h$ the stiffness matrices.
Table~\ref{tab:ultraweak} reports the performance of the subspace
minimum residual method with 8 ADI iterations with the
operator $\bU \mapsto Q_h \bU + \bU Q_t^\top$.
Results for time dimension $2^k$ and spatial dimension 
$(2^k)^3$ are considered, with refinements
$k=3,4,5$. 
Since the time variable has small dimension,
{\rmax} is set to the time matrix dimension, and the iteration
is stopped when the true relative residual norm falls below $10^{-6}$.
The method requires only about 125 seconds for the finest discretization, 
which corresponds to quite dense three-dimensional problems involving 
space matrices with approximately 112 nonzero entries per row. 
These results illustrate the potential of the method for high-order operators.
\end{example}

\begin{table}
\centering
\begin{tabular}{|c|c|c|c|}
Refin & Spatial dim & Time dim & $\#$ iter \\
\hline
3 & 515 & 8 &  15 \\
4 & 4096 & 16  &  10 \\
5 &  32768 & 32  &  9 \\
\hline
\end{tabular}
\caption{Example~\ref{ex:ultraweak}. 
Number of {\sc ss-mr} iterations as
the discretization is refined.  Stopping residual tolerance $10^{-6}$.
\label{tab:ultraweak}}
\end{table}

The following experiment illustrates a typical situation when
dealing with convection-diffusion equations.

\begin{example}\label{ex:convdiff}
We report on the performance of the preconditioned
subspace Conjugate residual method ({\sc ss-gcr}) applied to the  finite-difference
discretization of the convection-diffusion problem
$$
-(e^{-x} u_x)_x 
-(e^{-y} u_y)_y + 2 x y u_x = 1 ,
$$
with zero Dirichlet boundary conditions. The algebraic
problem takes the form
$$
T_1 \bU + \bU T_1 + D_1 B_1 \bU D_2 = F,
$$
where $T_1$ discretizes the one-dimensional second-order operator
and $B_1$ the first-order operator; here $F={\bm 1} {\bm 1}^\top$,
see (\ref{eqn:multiFD}). 
The iteration is preconditioned by
8 iterations of ADI applied to the Laplace operator. The solution of
a coarse discretization was used to select {\rmax}=40 and
{\tt rmaxR}={\rmax}.
The performance of the matrix oriented method is compared with
that of GMRES(20), with ILU('ilutp',1e-1) preconditioning.
For $n_x=n_y=2^k$, $k=7, 8, 9$, Table~\ref{tab:convdiff} reports the 
number of iterations to reach a relative residual norm below
$10^{-6}$, the rank of the final solution, and the
CPU time (in seconds). For {\sc ss-gcr} the estimate of the residual norm
stemming from the bound (\ref{eqn:res_bound}) with the sketched residual is used
in the stopping criterion. The results with {\sc ss-mr} were very similar. 
The reported times exclude the construction of the preconditioner. While better 
preconditioners exist for this problem, we use standard settings for easy replicability.

Figure~\ref{fig:singval_convdiff} reports
the singular values of the algebraic solution $\bU$
for $n_x = 2^k$, with $k=7, 8, 9$.
The number of singular values above $10^{-15}$
 varies between  slightly fewer than 40 and 50 as $n_x$ increases, 
demonstrating
that employing a low-rank approximation within a matrix formulation is
particularly well-suited to this problem.
\end{example}

\begin{table}
\centering
\begin{tabular}{|c|ccc|cc|}
\hline
 & \multicolumn{3}{|c|}{{\sc ss-gcr}} & \multicolumn{2}{|c|}{GMRES(20)} \\
\hline
$n_x$ & $\#$ iter & soln rank & Time & $\#$ iter & Time \\
\hline
128 & 3 & 34 & 0.17 & 10 & 0.49 \\
256 & 4 & 40 & 0.24 & 25 & 3.76 \\
512 & 4 & 40 & 0.26 & 87 & 46.59 \\
\hline
\end{tabular}
\caption{Example~\ref{ex:convdiff}. 
Performance of {\tt ss-gcr} and GMRES(20). Residual
tolerance $10^{-6}$. \label{tab:convdiff}}
\end{table}

\begin{figure}[htbp]
 \centering
\includegraphics[height=.40\textwidth,width=0.50\textwidth]{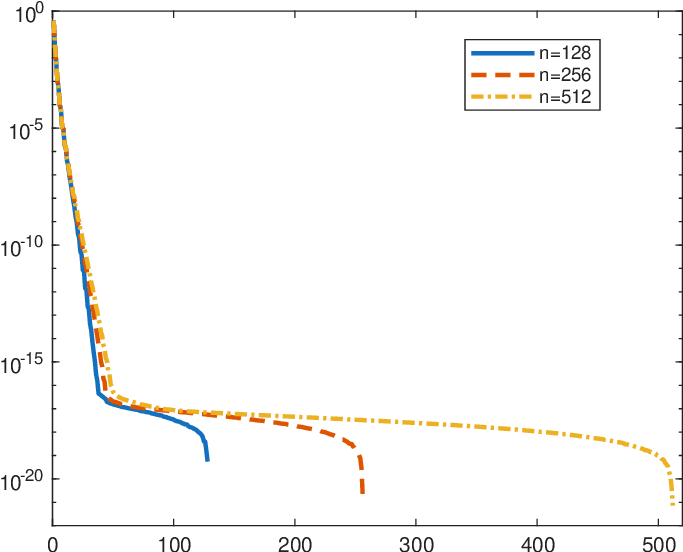}
  \caption{Example~\ref{ex:convdiff}. 
Singular value distribution of the solution matrix to
the multiterm equation, for $n_x = 2^k$, $k=7, 8, 9$.
\label{fig:singval_convdiff}}
\end{figure}

\section{Reconsidering accuracy assurances}
Over the past few decades, the notion of accuracy when computing approximate 
solutions has been fundamentally reconsidered. Several new strategies have 
been devised to reduce the computational cost of the most expensive stages 
of the underlying algorithms without compromising the quality of the final solution.

In our context, the operator \(\mathcal{L}\) itself may not 
be explicitly available, but rather accessible only through evaluations 
with tunable accuracy. Other typical examples include core building-block 
operations—such as the linear system solves required within ADI or rational 
Krylov iterations—that must be performed inexactly, as well as inner 
solves involving preconditioning or reduced-order equations. 
Even more fundamental tasks, such as computing orthogonal bases, have 
seen their accuracy requirements relaxed to enable efficient multiprocessor implementations.

The strategies currently adopted include:

\begin{enumerate}

\item \emph{``Supervised'' inexact computations.} 
In this setting, variable tolerances are employed for certain 
computationally demanding operations, with their accuracy being progressively 
relaxed as the outer iteration converges. This seemingly counterintuitive phenomenon 
has been extensively studied across various contexts, including the solution 
of Lyapunov equations, see~\cite{Kuerschner.Freitag.20} and the references therein;

\item \emph{``Machine-driven'' inexact computations.} Certain 
operations can be safely performed at a lower precision than others.
This observation has led to the adoption of mixed-precision arithmetic, where
different machine precisions---such as single or half precision---are used
at different stages or for specific parts of the 
algorithm~\cite{Benneretal.11,Schulze.Saak.26,benner2026mixed,Iannacitoetal.26}.
Codes are available as open 
source in Julia\footnote{Resources in Julia for various methods
can be found at {\tt https://zenodo.org/records/15808083}.} and 
Matlab\footnote{The Matlab code for tensor equations using mixed-precision for selected operations 
can be found at {\tt https://github.com/Lorenzo-Piccinini/TuckerSsCG}.}.

\item \emph{Randomization strategies.}
Randomized methods have become widespread in numerical linear algebra 
as a means to substantially reduce computational costs while maintaining 
acceptable accuracy with high probability. We defer this topic 
to the next section, where we review various strategies 
and discuss their application to matrix equations.

\end{enumerate}

When using these tools to solve PDEs numerically, it is reassuring 
that a highly accurate solution to the linear algebra problem is usually unnecessary.
Indeed, it is sufficient to ensure that the algebraic error falls well below
the \emph{discretization} error in order to preserve the overall accuracy of the
approximation to the true sought-after function $u$. This feature has
been extensively analyzed in the linear system setting \cite[Ch.2]{ElmanetalbookIIed.2014}, and
\cite[section~2.5.2]{Liesen.Strakos.book.12},
and it can also be exploited in this framework
to minimize computational costs and memory allocations.

\section{Randomized NLA for matrix equation solvers}\label{sec:RandNLA}
Both projection strategies and short recurrences 
generate bases for subspaces of $\RR^n$, where \(n\) is the size of 
the left or right matrices. 
When \(n\) is very large — such as in fine discretizations of 3D 
differential equations — storing a sufficiently large basis for 
polynomial Krylov methods becomes memory-prohibitive. 
As noted, this motivated the use of rational Krylov spaces, 
though they require solving a different shifted linear system at each iteration. 
Conversely, short recurrences face memory bottlenecks when the multiterm equation 
has many terms, making factored residual computation 
unfeasible (see section~\ref{sec:multi_shorterm}).

If memory requirements are an important constraint, a possible remedy is to rely on
recently developed randomized strategies. More precisely, among the various explored tools,
two have emerged as particularly appropriate to this context. We first very briefly recall
their main properties, and refer to proper references for a more precise description.

\vskip 0.1in
\emph{ i) Sketching strategies.} Spectral information is obtained not from the considered approximation
space, but from its projection onto a smaller space.
{We start by recalling
 a founding definition for uniform embeddings, in our notation; see, e.g.,
\cite[Def. 2.1]{woodruff2014sketching}. }

\begin{definition}\label{def:embedding}
A $(1\pm \varepsilon)$ $\ell_2$-subspace embedding for the column space
of $U\in\RR^{n\times k}$ is an operator ${\cal S}: \RR^{n}\to \RR^{s}$
such that\footnote{The notation
$\|{\cal S}(Ux)\|_2^2 = (1\pm \varepsilon) \|Ux\|_2^2$ is equivalent
to
$(1-\varepsilon) \|Ux\|_2^2 \le \|{\cal S}(Ux)\|_2^2\le
(1+\varepsilon) \|Ux\|_2^2$, see \cite{woodruff2014sketching}.},
for all $x\in\RR^k$
$$
\|{\cal S}(Ux)\|_2^2 = (1\pm \varepsilon) \|Ux\|_2^2.
$$
\end{definition}

This definition
was also employed in \cite[def.1]{sarlos2006improved} and
recalled in \cite[(9.1)]{MartinssonTropp2020} for 
Johnson-Lindenstrauss\footnote{This embedding operator is given
by the composition of a diagonal matrix $D$ of $\pm 1$ with probability $1/2$, 
then a Hadamard or Fourier-type transform $H$, and then a row sampling operator $J$,
that is $S U = \frac 1 {\sqrt{kn}} J H D U$.
Then $S$ samples $s$ rows with 
$s=\Omega(\varepsilon^{-2}(\log k)(\sqrt{k}+\sqrt{\log n})^2)$ and with
probability at least $.99$ for a fixed $U$, such that the bound (\ref{eqn:orth_sketch}) holds.%
}
and uniform embeddings, respectively,
whereas for Gaussian embeddings  the relation
$\|{\cal S}(Ux)\|_2 = (1\pm \varepsilon) \|Ux\|_2$
is used, for instance, in \cite[(8.1)]{MartinssonTropp2020}.

The linear operator $\cal S$ can be identified with a matrix $S\in\RR^{s\times n}$,
with $s\le n$, so that we can also write ${\cal S}(Ux)=S U x$ for any $x$.
The definition does not depend on the specific basis used for spanning the
space. In particular, this implies that $U$ could be taken to have orthonormal
columns, so that it holds that
$\|{\cal S}(Ux)\|_2^2 = (1\pm \varepsilon) \|x\|_2^2$, from which it also follows
\begin{equation}\label{eqn:orth_sketch}
\|I_k -  (SU)^\top SU \|_2 \le \varepsilon.
\end{equation}
\emph{Oblivious} embeddings are defined as distributions over 
$s \times n$ matrices, where $s$ depends on $n$, $k$, $\varepsilon$, and 
a failure probability $\delta$. Specifically, for 
any fixed $n \times k$ matrix $U$, a matrix drawn from this 
distribution is a $(1 \pm \varepsilon)$ $\ell_2$-subspace embedding 
for $U$ with probability at least $1 - \delta$.
Hence, oblivious subspace embeddings reduce the ambient 
dimension of a subspace while approximately preserving pairwise distances.

\vskip 0.1in
\emph{ii) Range finders.} In this case, the goal is to find a 
low-dimensional orthonormal basis that approximates the range of a 
numerically low-rank matrix $W\in\RR^{n\times m_W}$; 
see, e.g., \cite[Algorithm 4.1]{Halko2010}. Specifically, 
we compute a tall matrix $Q\in\RR^{n\times m_Q}$ with orthonormal 
columns such that $\operatorname{range}(Q) \approx \operatorname{range}(W)$, while 
having significantly fewer columns than $W$ ($m_Q < m_W$). 
The matrix $Q$ can be constructed by first drawing a Gaussian random 
matrix $G\in\RR^{m_W\times m_Q}$ to form the 
sketch $\widehat{W} = WG$, and then taking $Q$ as the orthogonal 
factor of the reduced QR decomposition of $\widehat{W}$. 
Although other random distributions—such as those used in 
sketching—could be employed, Gaussian matrices are generally preferred for range finders.

These two strategies have found wide applicability in memory-intensive 
linear algebra tasks, such as solving linear systems and matrix
equations, as illustrated in the following examples.

\subsection{Non-orthogonal bases}\label{sec:nonorth}
In nonsymmetric linear system solvers, one way to reduce the memory and 
computational demands of methods such as GMRES or FOM is to use a 
non-orthogonal basis. This can be achieved, for instance, by orthogonalizing 
each new basis vector only against a selected subset of previous vectors---typically 
the most recently computed ones \cite[Sections~6.4.2 and~6.5.6]{Saad2003}. 
In our context, this approach avoids storing the entire basis and can 
be combined with a two-pass strategy to recover the desired approximate solution upon convergence.
Unfortunately, the performance of the resulting methods 
sometimes falls short of expectations due to a potential complete loss 
of linear independence in the underlying basis. In the past, these difficulties 
hindered the adoption of non-orthogonal bases in the context of 
matrix equations. Nonetheless, such procedures have recently been 
reconsidered thanks to the ability to orthogonalize a (randomly) sketched portion of the rows.
Given a basis $V_m \in \RR^{n \times m}$ of $m$ locally orthogonal 
vectors, let $S \in \RR^{s \times n}$ ($s \ll n$) be a subspace 
embedding for $V_m$, and form the sketched matrix $W = S V_m$. 
An economy-size QR factorization $W = Q R_m$ is then computed, 
from which a new basis $\widehat{V}_m = V_m R_m^{-1}$ is derived. 
Although $\widehat{V}_m$ is not orthogonal with respect to the standard Euclidean inner 
product, it is $S^\top S$-orthogonal with high probability, thanks to 
(\ref{eqn:orth_sketch}).
%
Consequently, $\widehat{V}_m$ is close to an orthonormal basis 
provided that the distortion parameter $\varepsilon$ is 
sufficiently small (see, e.g., \cite{burke2023gmres,RandGSreorth}). 
In practice, this corresponds to choosing $s$ sufficiently large, 
which typically amounts to setting $s \approx 2m$.
From \cite{balabanov2022randomized} it follows that 
$$
\left(\frac{1-\varepsilon}{1+\varepsilon}\right)^{\frac 1 2} {\rm cond}(SV_m) 
\le {\rm cond}(V_m) \le
\left(\frac{1+\varepsilon}{1-\varepsilon}\right)^{\frac 1 2} {\rm cond}(SV_m)  .
$$
Notably, this sketching procedure reliably surrogates an orthogonal Krylov 
basis as long as $V_m$ retains full column rank, exhibiting only a mild convergence delay 
compared to a fully orthogonal basis; 
see the analysis in \cite{Guettel.Schweitzer.23,Simoncini.Wang.25}.
We also refer to \cite{Palittaetal.23b} for the development of
a method\footnote{The Matlab code is available at\\
{\tt https://github.com/palittaUniBO/Sketched-and-truncated-Krylov4MatrixEqs}.}
 implementing and analyzing this sketching procedure
for polynomial Krylov subspace methods for the Sylvester equation.

A sketch-and-select Arnoldi process was proposed in \cite{doi:10.1137/23M1588007} 
to generate a well-conditioned Krylov basis at low cost. 
It significantly reduces computational complexity by extracting only 
a few columns from the sketched matrix $W$ above.

\subsection{Residual approximation in multiterm equations}\label{sec:sketch_res}
When solving \eqref{eqn:main} with a large number $\ell$ of terms, 
evaluating the residual matrix and its norm becomes prohibitively 
expensive in terms of both computational cost and memory.
Indeed, the operation in (\ref{eqn:res_full}) requires
storing the whole matrix $[F^{(l)}, A_\star \bullet \bU_{k+1}^{(l)}]$, and similarly for
the right term involving $B_\star$. Performing a dynamic QR decomposition using the
terms $A_i \bU_{k+1}^{(l)}$ one at the time is too sequential and time consuming. 

A possible solution consists of using a range finder as described in
\cite[Algorithm 4.1]{Halko2010}: given a target rank {\tt rmaxR},
a Gaussian $n_B\times {\tt rmaxR}$ matrix $G^{(l)}$ is computed and applied to $R_{k+1}$ as
$$
R_{k+1}G^{(l)} = F^{(l)} ((F^{(r)})^\top G^{(l)}) -
\sum_{i=1}^\ell A_i \bU_{k+1}^{(l)} \left ( (\bU_{k+1}^{(r)})^\top (B_i G^{(l)})\right ),
$$
which represents an approximation of the range of $R_{k+1}$. We
let $Q^{(l)}$ contain an orthonormal basis of $R_{k+1}G^{(l)}$ via a 
reduced QR decomposition of $R_{k+1}G^{(l)}$.
We proceed similarly with $(G^{(r)})^\top R_{k+1}$ for the row space and obtain
$Q^{(r)}$. To recover an approximation to $R_{k+1}$,
 the SVD of $(Q^{(l)})^\top R_{k+1} Q^{(r)}$  is computed and truncated to the first
{\tt rmaxR} singular triplets  $(U, \Sigma, V)$ that are above \rtol, so that
$R_{k+1} \approx (Q^{(l)}U) \Sigma (Q^{(r)}V)^\top$ \cite{Palittaetal2025}.

An alternative that also allows one to estimate the Frobenius norm of the residual matrix
uses sketching. More precisely,
without storing them, both matrices $[F^{(l)}, A_\star \bullet U_{k+1}^{(l)}]$ and
$[F^{(r)}, B_\star^\top \bullet U_{k+1}^{(r)}]$ are sketched from the left via 
sketching matrices $S_A, S_B$ with parameters $\varepsilon_A, \varepsilon_B$, respectively.
Then, the
reduced QR decompositions are performed; we denote them $Q_AR_A$ and $Q_BR_B$. This gives
$$
R_{k+1} = [F^{(l)}, A_\star \bullet U_{k+1}^{(l)}] R_A^{-1} \bm\rho 
([F^{(r)}, B_\star^\top \bullet U_{k+1}^{(r)}]R_B^{-1})^\top =: K_l \bm\rho K_r^\top,
$$
with obvious notation for $\bm\rho$.  As in the previous strategy, the truncated
SVD of $\bm\rho$ gives the first
{\tt rmaxR} singular triplets  $(U, \Sigma, V)$ that are above \rtol, so that
$R_{k+1} \approx (K_l U) \Sigma (K_r V)^\top$.
The norm can be estimated as
\begin{equation}\label{eqn:res_bound}
 \|R_{k+1}\|_F \le \gamma \|S_A R_{k+1} S_B^\top\|_F  = \gamma \|\Sigma\|_F, \qquad
\gamma = (1-\varepsilon_A)^{-1/2}(1-\varepsilon_B)^{-1/2}.
\end{equation}
We refer to \cite{Powelletal.26} for a more detailed derivation and for the 
probabilistic justification of some of the steps.

\section{Solvers as preconditioner}\label{sec:solvers_as_prec}
In section \ref{sec:Multi_Precond} we have discussed how to precondition matrix iterations
for multiterm equations, by judiciously picking up some of the equation terms.
This strategy can be made more general. 

As an example,
assume the 2D elliptic operator $\nabla \cdot (a(x,y) \nabla u)$ is 
defined on a rectangle, and that it
does not have separable coefficients, but nonetheless, $a(x,y) \approx a_1(x)a_2(y)$ for some $a_1, a_2$.
The finite difference
discretization of the problem operator will lead to a standard linear system
${\cal A} u = f$, while the discretization of the separable operator 
${\cal P}(v) = (a_1 v_x)_x + (a_2 v_y)_y$ can be employed as preconditioner. This preconditioning
step corresponds to solving a matrix equation in the form 
\begin{equation}\label{eqn:prec}
A_1 V B_1 + A_2V B_2 = R.
\end{equation}
where $A_i$ and $B_i$, $i=1,2$
 encode the discretization of $(a_1 v_x)_x$ and $(a_2 v_y)_y$, respectively.
This idea is not new, having been widely employed not 
only in operator preconditioning strategies for the vector 
case (see the discussion at the beginning of section~\ref{sec:multiterm}), but 
also in the context of tensor-product 
discretizations and matrix-oriented formulations. 
In particular, when nonseparability is confined to a lower-order (nonleading) 
part of the operator, the separable-coefficient part can 
be effectively used as a preconditioner  \cite{Chinetal.84,Gao.PhDthesis,Ringhetal.18,Sangalli.Tani.16}.

The novelty of our setting lies in the fact that inverting 
the preconditioning operator \(\mathcal{P}\) can be carried out 
using the matrix-oriented methods introduced in the previous sections—namely, 
a Sylvester solver or a multiterm solver. When the coefficient 
matrices admit a cheap spectral decomposition, as is the case 
for circulant matrices, preconditioning via the Sylvester equation 
can be performed using a fast direct solver; see, e.g.,
\cite{doi:10.1137/16M1062016}.
As noted in~\cite{Kressner.Plesinger.Tobler.14}, a few iterations 
of the sign function method in \eqref{eqn:sign_fun} can also be 
applied directly to a low-rank factorized matrix as a 
preconditioner—an approach that has been successfully 
implemented on high-performance computing architectures~\cite{Benneretal.11}.
 
While other potential strategies for this step 
have already been discussed in Section~\ref{sec:Multi_Precond} for $\ell>2$, 
here we highlight a few key caveats that must be taken into account 
when applying this preconditioning approach to a general 
linear system to ensure both computational efficiency and effectiveness.

i) To remain computationally attractive, $\mathcal{P}^{-1}$ should be 
applied to a low-rank matrix. In the context 
of~\eqref{eqn:prec}, this requires two steps: first, reshaping 
the vector iterate $r^{(k)}$ into a matrix $R^{(k)}$ of dimensions 
compatible with the matrix operator, and second, 
truncating $R^{(k)}$ to a low-rank approximation $R$ in factored form. 
However, this truncation may degrade the effectiveness of the 
preconditioner if $R$ does not accurately approximate $R^{(k)}$.

ii) A linear preconditioning operator is obtained 
when $\mathcal{P}$ remains fixed across all iterations---for instance, 
when a predetermined number of ADI iterations is used 
to approximate $\mathcal{P}^{-1}$ \cite{Biolietal2024}. Conversely, 
employing inner solvers with a dynamic stopping criterion or a 
varying number of iterations results in a \emph{nonlinear} 
preconditioner that changes at every step. The same occurs 
with Galerkin methods, whose approximation space depends 
on the input low-rank matrix, thereby defining a different 
preconditioning operator at each application. To preserve 
robustness in this setting, a flexible method in the same spirit  
as Flexible GMRES (FGMRES) can be considered, though we are 
not aware of any such construction in the context of matrix equation solvers.

\section{More general matrix equations}
Applications arising from PDEs and dynamical systems often 
lead to matrix equations that depart from the standard linear structure. 
In many such cases, directly applying the methods discussed above 
fails to yield satisfactory results, necessitating the development 
of ad-hoc computational strategies. Below, we highlight a few 
representative examples, noting that new variants continue to emerge in the literature.

\subsection{Systems of linear matrix equations}\label{sec:systems}
Coupled systems of linear matrix equations present additional challenges 
due to the presence of multiple unknowns. In its most general form, 
a $k$-by-$k$ system reads
\begin{equation}\label{eqn:LL}
\begin{aligned}
\mathcal{L}_{1,1}(\bU_1) + \ldots + \mathcal{L}_{1,k}(\bU_k) &= F_1, \\
&\;\;\vdots \\
\mathcal{L}_{k,1}(\bU_1) + \ldots + \mathcal{L}_{k,k}(\bU_k) &= F_k,
\end{aligned}
\end{equation}
where $\mathcal{L}_{i,j}$ ($i,j=1,\ldots,k$) are linear matrix operators 
of compatible dimensions. For instance, the discretized problems 
in~\eqref{eqn:main3} and~\eqref{eqn:all-at-once} correspond 
to~\eqref{eqn:LL} with $k=3$. When $\mathcal{L}_{i,j}(\bU)=A_{i,j} \bU B_{i,j}$ 
and $k=2$, existence and uniqueness of the solution are 
guaranteed by a generalization of Roth's 
theorem~\cite{Dmytryshyn.Kagstrom.15}. The general multi-term 
case, however, requires stronger assumptions, typically formulated in terms 
of the associated Kronecker form.

Developing computational strategies for such coupled equations has 
recently gained considerable attention. Because this setting encompasses 
a wide variety of cases that resist a unified treatment, the generality of 
the formulation makes it tempting to resort to the Kronecker form and apply 
standard solvers in a matrix-oriented fashion, as described in 
Section~\ref{sec:Kron}. This avenue has been extensively explored in 
the literature during the past decades; 
see~\cite{DEHGHAN20113285,Ding.Chen.06,WuFengetal.10b,Zhou.Duan.Li.09} 
and the references therein.
Note that the underdetermined case of a single matrix equation in two 
unknowns is fundamentally different, as it generally admits 
a family of solutions. We do not consider this setting here, 
and instead refer the reader 
to~\cite{XU199893,Zhou.Duan.09} for an analysis of its 
solution properties, and to~\cite{Wua2008,WuDuanetal.08} 
for representative solution methods.

For $k=2$, a systematic analysis of various coupled equation 
pairs was presented in~\cite{Jonsson.Kagstrom.02a}. There, coupled 
problems arise as a special case of an advanced implementation for 
block triangular Sylvester equations, although the proposed 
framework is valuable in more general settings as well. Nevertheless, 
addressing all possible instances of~\eqref{eqn:LL} is clearly 
unfeasible; here, we briefly focus on two representative examples. 
Specifically, we consider problems in two unknowns that pose 
distinct computational challenges: one involving square matrices, and another 
featuring a Lyapunov operator together with rectangular matrices.
The simplest system formulation may be written as
\begin{eqnarray}\label{eqn:2x2square_system}
\begin{aligned}
A_1\bU_1B_1 + A_2\bU_2 B_2 &= F_1 \\
G_1\bU_1 H_1 + G_2\bU_2 H_2 &= F_2 ,
\end{aligned}
\end{eqnarray}
with all square coefficient matrices.
Assuming for instance that $A_2, G_2, B_1$ and $H_1$ are nonsingular, we can invert them
and get the simplified version
\begin{eqnarray}\label{eqn:2x2square_system1}
\begin{aligned}
A\bU_1 + \bU_2 B &= \widetilde F_1 \\
G\bU_1 + \bU_2 H &= \widetilde F_2 ,
\end{aligned}
\end{eqnarray}
with obvious meaning of all matrices. Assuming, e.g., that $G$ is nonsingular,
then $\bU_1$ can be obtained from the second equation and substituted into the
first one to get the single matrix equation
\begin{eqnarray}\label{eqn:2x2square_system2}
- A G^{-1} \bU_2 H + \bU_2 B = \widetilde F_1 - A G^{-1} \widetilde F_2 .
\end{eqnarray}
The methods introduced in the previous sections can then be employed 
to compute or approximate $\bU_2$, and subsequently recover 
$\bU_1$ from the second equation. If, for instance, 
the term $G\bU_1$ in (\ref{eqn:2x2square_system1}) is replaced by a Sylvester operator 
$\mathcal{L}(\bU_1)$, then the term 
$G^{-1}\bU_2$ in (\ref{eqn:2x2square_system2})  will instead involve the inverse of 
this operator; handling this setting computationally requires a few additional 
technical steps.

In the second case, we consider the following coupled system 
in the unknown matrices $\bU_1$ and $\bU_2$:
\begin{equation}\label{eqn:2x2rect_system}
\begin{aligned}
A_1 \bU_1 + \bU_1 B_2 + G^\top \bU_2 &= F_1, \\
G \bU_1 &= F_2,
\end{aligned}
\end{equation}
where $A_1 \in \RR^{n_A \times n_A}$, $B_2 \in \RR^{n_B \times n_B}$, 
$G^\top$ is tall and rectangular, and all remaining matrices have 
compatible dimensions. All coefficient matrices are assumed to have maximum rank.
 In Kronecker form, \eqref{eqn:2x2rect_system} corresponds 
to a saddle-point linear system with $(1,1)$-block 
$B_2^\top \otimes I_{n_A} + I_{n_B} \otimes A_1$ and $(1,2)$-block 
$I \otimes G^\top$. This connection naturally suggests the choice of 
solution strategies. For instance, when $n_A$ and $n_B$ are of small 
to moderate size, a null-space method for~\eqref{eqn:2x2rect_system} is computationally 
feasible, as it only requires a QR factorization of~$G$.
In the large-scale case, the problem can be rewritten as
$$
\begin{bmatrix}
A_1  & G^\top \\ G & 0 
\end{bmatrix}
\begin{bmatrix}
\bU_1 \\ \bU_2
\end{bmatrix}
+
\begin{bmatrix}
I_{n_A}  & 0 \\ 0 & 0
\end{bmatrix}
\begin{bmatrix}
\bU_1 \\ \bU_2
\end{bmatrix}
B_2 =
\begin{bmatrix}
F_1 \\ F_2
\end{bmatrix} , 
$$
which corresponds to a Sylvester equation (that is, (\ref{eqn:main}) with $\ell=2$)
with one singular left term. 
This convenient formulation is remarkably general, as it applies 
whenever the left and right coefficients can be cleanly separated. 
Rearranging the terms into a standard Sylvester equation then allows 
the methods discussed in Section~\ref{sec:largedim} to 
be directly applied; see~\cite{Simoncini.20a} for further details on both approaches.
A similar reformulation of the problem can be adopted for multiterm saddle point problems,
such as those stemming from mixed formulations of diffusion problems
 with random data \cite{Ernstetal.09,Powelletal.26}.
A large variety of generalizations, for instance
 to systems of {\it tensor} equations have been considered,
using standard coupled Kronecker formulations, see, e.g., \cite{Lv.Ma.20}.

\subsection{Nonlinear and other matrix equations}\label{sec:nonlinear}
The algebraic Riccati equation is a {\it quadratic} matrix equation, 
whose symmetric form can be written as
\begin{equation}\label{eqn:Riccati}
	A^\top \bU + \bU A - \bU BB^\top \bU + C = 0,
\end{equation}
with $C$ symmetric; we explicitly observe that in the control literature the unknown
matrix is usually denoted with $\bP$.
Given its major role in control analysis, over the years
this equation has been largely studied
both for its rich theoretical properties, and for its significant algorithmic challenges. 
We refrain from deepening the analysis, and refer instead to some classical matrix analysis
references \cite{Bittanti.Laub.Willems.91,Gahinet.Laub.90,Lancaster.Rodman.95}
 as well as to established and to
more recent computational advances, especially in the large-scale case
\cite{Benner.Bujanovic.16,Roberts.80,Kenney.Laub.Wette.90,Laub.79,%
Laub1991,Binietal.book.12,Benner.Saak.survey13}.
In addition to more standard methods for nonlinear equations 
such as Newton and fixed-point iterations,
we like to mention the exploration of
methods highly related to recurrences and projection methods for the linear equations
discussed in the previous sections, that exploit the presence of the possibly
dominant linear terms in (\ref{eqn:Riccati})
\cite{Benner.Li.Penzl.08,FHS.09,Grasedyck.Hackbusch.Khoromskij.03,Heyouni.Jbilou.09,Simoncini.16b,Schmidt.Haasdonk.18,Jbilou_03}.

The Riccati equation is a popular case of matrix equation that combines
a linear part with a nonlinear term, here quadratic. In general we can
write the problem as
\begin{equation}\label{eqn:quasi_linear}
{\cal L}(\bU) + \Phi(\bU) + C = 0,
\end{equation}
where $\cal L$ is typically the Sylvester linear operator, 
${\cal L}(\bU) = A_1 \bU B_1 + A_2 \bU B_2$ and $\bU$ is the unknown $n\times m$ solution.
Different choices of $\Phi$ give rise to distinct nonlinear 
settings and computational challenges. For instance, the 
following cases lead to markedly different numerical difficulties:

\begin{description}

\item \emph{Mildly nonlinear term.} $\Phi(\bU) = f(\bU) H$, where the real valued function 
$f$ can be either a linear or a nonlinear function of $\bU$;
a typical {\it linear} example is $f (\bU) = {\rm trace}(G\bU)$ for some matrix $G$. 
In this linear case, a closed form solution for (\ref{eqn:quasi_linear}) can be
derived \cite{Porcelli.Simoncini.23}. 
The multiterm sum $\Phi(\bU) = f_1(\bU) H_1 + \ldots + f_k(\bU) H_k$
can be treated in a similar way.
More generally, $f$ can be the composition of linear/nonlinear functions.
For instance, $f(\bU)=\phi(\psi(\bU))$, where $\phi\,:\, \RR^{n\times n} \to \RR$
and $\psi \,:\, \RR^{n\times n} \to \RR^{n\times n}$. One such case is given by
$f(\bU)= {\rm trace}(\exp(-\bU))$. The reverse composition,  nonlinear/linear functions,
 has also been analyzed in the same reference.

\item \emph{Element-wise terms.} In this case, $\Phi$ is a function applied to each
element of the matrix $\bU$. A simple instance is given by the
Hadamard product,  $\Phi(\bU) = \bU \circ G$, where $\circ$ stands for the 
element-wise product and $G$ is a matrix with the same dimensions as 
$\bU$. This type of term arises, for instance, in the 
matrix-oriented discretization of 2D PDEs on polygonal 
domains, see section~\ref{sec:2D_ell}. In case $G$ has rank $k$ with $G=Z W^\top$,
then the properties
of the Hadamard product allow for the following reformulation,
$$
\bU \circ G = \sum_{i=1}^k {\rm diag}(z_i) \bU {\rm diag}(w_i),
$$
where $Z=[z_1, \ldots, z_k]$,
and $W=[w_1, \ldots, w_k]$. As a consequence, the original problem can be treated as
a multiterm equation. For $k$ larger than a few units this procedure is not
affordable, and other strategies need to be adopted:
Projection techniques require some implementation efforts
\cite{Hao.Simoncini.21a},
while cheaper short recurrences derived for nonlinear iterations have been recently
applied \cite{Piazzi.26}. 

\item \emph{Quadratic-bilinear term.} $\Phi(\bU) = H (\bU \otimes \bU) H$, where here $\bU$ is 
$n\times n$ and $H$ is an $n^2\times n$ matrix. This operator arises in the
analysis of quadratic-bilinear dynamical systems, and it has been studied in
detail in \cite{Benner.Goyal.24}, where a fixed-point iteration for its solution
is proposed. Alternative methods include the algorithm in \cite{Simoncini.26}, which
operates in the case when $H$ has low rank.

\end{description}

Finally, we mention a
 particularly intriguing class of linear equations given by {\tt T}-Sylvester 
equations, that take  the form $A \bU + \bU^\top B = F$; see, e.g.,
\cite{DeTeran.Dopico.11,DeTeranetal.13,Dopicoetal.16}. These equations arise, for instance,
in the control of stochastic PDEs \cite{Gomes.Tate.17},
and they have also been used as preconditioners in delay differential
Lyapunov equations \cite{Jarlebring.Poloni.19}. 
The analysis of systems of Sylvester and {\tt T}-Sylvester equations has
generated significant interest due to the occurrence of several 
theoretical challenges related to the solution uniqueness \cite{DeTeranetal.19}.
Expanding on the discussion of section~\ref{sec:systems},
systems of Sylvester and {\tt T}-Sylvester equations have also been analyzed
\cite{Dmytryshyn.Kagstrom.15}.


\section{Matrix-oriented strategies for tensor equations}\label{sec:tensor_eqn}
The past decades have seen great activity in devising rigorous
yet computationally effective ways to deal with multi-dimensional
(or multiway)
arrays \cite{Kolda.Bader.09,Grasedyck.Kressner.Tobler.13,Lim.21}.
 While the development of new tensor approximation strategies
 by means of different representations continues to expand,
their use in solving matrix equations is proceeding at a lower pace.
In this section we review a variety of tensor equation solvers.
We principally focus on methods that extend or exploit
matrix schemes within the tensor setting; these are mostly applicable
when dealing with
a low number of modes $d$, say three or four.
A significantly larger number of modes, arising in
 so-called high-order dimensional problems require substantially
richer information on the PDE solution, see, e.g.,
\cite{Cohen.DeVore.15,Khoromskij.18,Nouy.inbook.17,Oseledets2009a},
and will not be discussed here.

The description of the tensor product discretization of 
section~\ref{sec:FD} for the two-dimensional case
carries over to the three-dimensional problem, as well as to higher
dimensions. 
The curse of dimensionality becomes evident: using $n$ degrees of 
freedom in each of the $d$ dimensions yields a discretized 
coefficient matrix of size $n^d \times n^d$.
The general Kronecker formulation is notationally heavy and impractical,
\begin{equation}\label{eqn:tensor_eq}
\left (\sum_{i=1}^\ell {\bigotimes}_{j=1}^d A_i^{(j)}\right ) {\bf u} = f ,
\end{equation}
where $A_i^{(j)} \in \RR^{n_j\times n_j}$ and
$f\in \RR^N$, $N=\prod_{i=1}^d n_i$.
In 3D, this takes the more readable form
\begin{equation}\label{eqn:3terms}
\left (C_1\otimes B_1 \otimes A_1 +
\ldots +
C_\ell\otimes B_\ell \otimes A_\ell\right ) \bu = f,
\end{equation}
with obvious change of notation.

While the multiterm matrix equation in Section~\ref{sec:multiterm} is 
already difficult to solve numerically, adding even one 
dimension (mode) makes the direct solution of the resulting linear system computationally
infeasible.
Iterative methods also struggle because every vector has 
length $N$, making even their storage prohibitive. 
In this case, randomization and other structure-oriented reduction 
strategies can help reduce these computational costs, see, e.g.,
\cite{doi:10.1137/24M1694999,Dol13,Tangetal.23}.
Preconditioning operators can also be designed to take into account
the tensor structure of the problem, extending the idea developed
for the multiterm matrix equations. The occurrence of many modes
makes the task particularly hard, both from a theoretical point of
view - to justify its effectiveness - and from a computational 
point of view, to maintain the costs acceptable, see, e.g.,
\cite{Giraldi.Nouy.Legrain.14}.
A computationally more treatable
setting is when all Kronecker terms are the identity except
for one matrix, which is in a different position in each addend, as illustrated
in (\ref{eqn:3D}) for $\ell=d=3$.
Inspired by the continuous form of the problem,
specifically designed existence results for the solution 
 were established in \cite{Grasedyck.2004b}; inthere, 
the solution is expressed in closed integral form and then 
approximated via quadrature formulas. Different hypotheses are
explored for the right-hand side $f$. This is a very relevant
contribution in the theoretical analysis of the solution properties,
but also in the derivation of results requiring low-rank hypotheses.
If the dimensions of each term are moderate,
the Schur decomposition can be employed separately on each term,
thus generalizing the Bartels-Stewart method
to the multiple mode setting. For large dimensions, the structure 
in (\ref{eqn:3D}) for general $\ell$ can still be exploited:
generalizations of matrix projection methods in 
tensor-product polynomial, extended or
 rational Krylov subspaces can be devised with a careful 
implementation \cite{Kressner.Tobler.10,Casulli.26}. 
With this well separated matrix formulation
it becomes natural to 
generalize other procedures from matrix to tensors that exploit further
structure in the problem, such as hierarchical semiseparability of the
coefficients \cite{Massei.Robol.24}.

Another way to exploit the matrix setting when some of the modes have small
dimensions is to split the Kronecker product into two ``matrix'' terms
of smaller size. For instance, for $ d = 3$, if the dimensions of
$A_i$ and $B_i$ are moderate, then
equation (\ref{eqn:3terms}) can be written as
$$
 ( B_1 \otimes A_1)\bU C_1^\top +
\ldots +
( B_\ell \otimes A_\ell)\bU C_\ell^\top 
= F ,
$$
where $\bU$ has conforming dimensions and
$F$ is an appropriate reshape of $f$.
This Kronecker product ``splitting'' can also be adopted when all 
matrices are large, allowing the application of any of the methods 
discussed in the previous sections, which require only matrix-matrix 
products with the given coefficient matrices. For 
this adaptation to be feasible, however, the right-hand side matrix $F$ must have low rank.

We also mention that for $d=\ell=3$ and under 
somewhat mild restrictive hypotheses,
direct Schur-based methods can be devised
\cite{Simoncini.20}. A direct recursive method for Laplace-like operators in more than
two dimensions is proposed in \cite{Chen.Kressner.20}.

A number of fully tensorized methods have recently been developed. 
A primary distinction lies in how the problem data and the target 
quantities are stored or approximated. In particular, the 
Tucker and Tensor-Train formats are frequently adopted for these problems
\cite{Oseledets.11}, together with more problem-oriented
structures such as hierarchical tensors \cite{BSU.16}.
More recently, other tensor formulations equipped with 
different algebraic operators have been investigated
\cite{Huang.Xie.Ma.19,KILMER2011641}.

%

For fully tensorized methods,
both the number of terms $\ell$ and the number of modes $d$
play a role in deciding the most appropriate format and method.
For $\ell>2$ the difficulties of the
matrix setting are exacerbated by the presence of many more matrices in
each Kronecker term. In the case when the whole coefficient
matrix is symmetric positive definite, short tensor recurrences
in Tucker format have been derived in a way similar to those
developed in section~\ref{sec:multi_shorterm}
\cite{Iannacitoetal.26}. In there,  
data are stored using the original Kronecker format above,
though other tensor representations such as Tensor-Train, could be used.

A different perspective is given by methods that are designed specifically for the whole
equation ${\cal A} x = c$ in Tensor-Train format, giving rise to a rich
literature that goes beyond linear systems.
In this case, the problem is restated as the minimization of a
quadratic functional ${\cal J}(\bU)$ involving ${\cal A}$ and $c$, both represented in
(or approximated by) TT-format. Here $\bU$ is a TT tensor, which
is a combination of $d-2$ three-dimensional Tucker tensors and two
matrices, called cores\footnote{The TT Matlab toolbox is available at
{\tt https://github.com/oseledets/tt-toolbox}}. A particularly popular method is 
Alternating Least Squares (ALS) that minimizes ${\cal J}$ by alternating
along each core, and then repeating the process until convergence.
More advanced strategies, such as DMRG \cite{Oseledets.Dolgov.12}, aim
at accelerating the basic procedure via a number of structural 
enhancements. A successful realization is AMEn\footnote{AMEn in python: {\tt https://github.com/oseledets/ttpy/tree/master}, AMEn in Matlab is part of the TT-Toolbox.}
\cite{Dolgov.Savostyanov.14}, where
a significant improvement in the convergence is obtained
by expanding the search space with an inexact gradient direction during
each alternating step.

The TT format is particularly effective when $d\gg 2$, and
it is a natural strategy when dealing with
multiparameter problems \cite{DKK.18,Dolgov.Khoromskij.Oseledets.13}.

\section{Further considerations and look a-head}\label{sec:lookahead}
The algorithmic development of solvers for matrix and tensor equations 
is continuously evolving, driven in part by expanding application 
domains that introduce new equation types, structures, and constraints. 
Looking ahead, we can examine what are currently considered ``open problems'', 
bearing in mind that novel challenges will undoubtedly emerge in the near 
future. Meanwhile, this survey has highlighted several open questions, 
listed below, that warrant further investigation.

\begin{enumerate}
\item {\it Structural properties.}
Theoretical results on the singular value decay or entrywise 
decay of solutions to multiterm linear equations remain quite limited. 
Broadening the classes of data for which such decay properties are 
rigorously understood would facilitate the design of efficient solvers for 
a much wider range of problems. Currently, for instance, 
low-rank approximability of the solution is often inferred 
solely from the underlying continuous problem.

\item {\it Parametric Sylvester equations.} 
In the current literature, these problems are typically addressed 
via sampling, which imposes significant constraints on both the 
applicable methods and the classes of problems that can be 
tackled—unless the parameter itself is treated as an additional variable, 
such as a random variable. Developing alternative formulations that 
circumvent sampling (see, e.g.,~\cite{Ruymbeeketal.19} in the context of eigenvalue 
problems) could offer a promising new perspective.

\item {\it Solvers coping with lack of low-rank properties.} 
Addressing this setting poses a significant computational challenge at 
large scale, even for two-term 
matrix equations ($\ell=2$). The task is particularly demanding because 
the full solution cannot be stored explicitly.

\item {\it Preconditioning for multiterm equations}.
The preconditioners discussed in Section~\ref{sec:Multi_Precond} for 
$\ell>2$ require prior knowledge of the underlying operators that 
define the coefficient matrices. This stands in contrast 
to black-box preconditioning strategies for standard linear systems, 
such as incomplete factorizations and algebraic multigrid. 
Devising purely algebraic, black-box preconditioners in the 
same spirit would greatly enhance the usability and generality of the overall framework.


\item {\it Structured preconditioners for unstructured problems.}
Using matrix 
equation solvers as preconditioners for other matrix equations 
is quite natural, whereas doing so becomes far less straightforward 
when the target problem is not formulated in matrix-oriented form. 
This paradigm is reminiscent of established techniques such as 
preconditioning via algebraic multigrid, the fast Fourier transform, or 
other structured operators. Developing tensor-product-type 
preconditioners of this kind for more general discretizations 
would dramatically expand the applicability of these modern classes of solvers.

\item {\it Convergence theory.} 
Recently developed short recurrences for multiterm equations appear 
to yield competitive numerical
results compared to existing methods. However, a rigorous convergence 
analysis supporting their effectiveness remains a largely unexplored area of research.

\item {\it Systems of matrix equations.}
Solving \emph{systems} of matrix equations is far more challenging 
than it might appear at first glance. Aside from special cases 
where the unknowns can be aggregated into a single, 
larger matrix equation, dedicated solution methods remain in 
their infancy, even at small scale. Most 
existing approaches rely on iterative procedures derived from 
the Kronecker form, whereas native matrix-oriented techniques—now 
standard for single matrix equations—remain largely unexplored.

\item {\it Matrix-oriented nonlinear equations.}
We have briefly discussed the solution of nonlinear matrix 
equations in Section~\ref{sec:nonlinear}. This area is 
a veritable Pandora's box, requiring a fundamental distinction 
between problems involving matrix functions, entrywise functions, 
or a combination of both—each of which likely demands tailored, ad-hoc solution methods.

\item {\it Methods for tensor equations.}
Although tensor approximation has grown into a broad research area 
in its own right, dedicated solvers for linear tensor equations 
remain quite limited. Moreover, the necessity of choosing a specific 
tensor representation format creates a branching point among 
competing strategies, inherently restricting most methods to specialized settings.

\item {\it Adaptive discretizations.}
Adaptive grid refinement and time-dependent domains are common features 
in numerical modeling. How to account for these evolving settings 
directly at the matrix equation level, without solving the algebraic problem 
from scratch, remains a completely open question.

\end{enumerate}

\section*{Acknowledgements}
I would like to thank all my scientific collaborators over the past 
several years, whose insights and contributions have enabled 
me to advance in this exciting and largely unexplored field.
In particular, I wish to thank Davide Palitta for providing 
insightful comments on parts of this manuscript.
 
I am a member of the Indam group GNCS, its support is fully acknowledged.

\addcontentsline{toc}{section}{References}
\bibliography{/home/valeria/Bibl/Biblioteca}
\label{lastpage}
\end{document}